\documentclass[11pt,reqno]{amsart}
\usepackage[utf8]{inputenc}

\usepackage[dvipsnames]{xcolor}
\usepackage{amsmath,amsfonts,amsthm,amscd,amssymb,mathabx}
\usepackage{mathrsfs}
\usepackage{bm}
\usepackage{cases}

\usepackage{enumitem}
\usepackage{graphicx}
\usepackage{etoolbox}

\usepackage[hypertexnames=false,hyperfootnotes=false]{hyperref}

\numberwithin{equation}{section}

\usepackage[letterpaper, margin=1in]{geometry}

\newtheorem{theorem}{Theorem}[section]
\newtheorem{lemma}[theorem]{Lemma}
\newtheorem{proposition}[theorem]{Proposition}
\newtheorem{corollary}[theorem]{Corollary}

\newtheorem{definition}[theorem]{Definition}

\newtheorem{remark}[theorem]{Remark}

\makeatletter
\renewcommand{\paragraph}{\@startsection{paragraph}{4}%
	\z@{.3\linespacing\@plus.1\linespacing}{-\fontdimen2\font}%
	{\normalfont\itshape}}
\makeatother

\newcommand{\RR}{\mathbb{R}}

\newcommand{\dd}{\, d}

\newcommand{\ff}{\mathfrak{f}}
\newcommand{\fm}{\mathfrak{m}}

\newcommand{\abs}[1]{\left|#1\right|}
\newcommand{\norm}[2]{\left\|#1\right\|_{#2}}

\begin{document}
	
	\title[Schr\"odinger--Poisson at positive density]{Scattering for the repulsive Schr\"odinger--Poisson system at positive density}

	\author{Chanjin You}
	\address{
		Department of Mathematics,
		Yale University,
		219 Prospect Street, New Haven, CT 06511, USA
	}
	\email{\href{mailto:chanjin.you@yale.edu}{chanjin.you@yale.edu}}
	
	
	\begin{abstract}
		We study the three-dimensional repulsive Schr\"odinger--Poisson system at positive density. The model describes a charged Bose--Einstein condensate at zero temperature in a fixed, uniform neutralizing background. We prove global existence and scattering to the linearized flow for a class of small, localized perturbations of the constant equilibrium. Using the Madelung transform, we rewrite the Schr\"odinger--Poisson system as a quasilinear Euler--Poisson--Korteweg system. The main difficulties are the slow decay of the linear flow at low frequencies and a two-dimensional sphere of space--time resonances on which the quadratic multiplier does not vanish. We control the quasilinear terms by a weighted high-order energy estimate and the resonant interactions by bilinear estimates in a profile norm adapted to the resonance geometry.
	\end{abstract}
	
	\maketitle

	\setcounter{tocdepth}{1}
	\tableofcontents

	\section{Introduction}
	\label{sec:introduction}
	In a charged gas, the charge density generates a self-consistent electric field that acts back on the particles. This coupling can produce collective oscillations of the charge density, called plasma oscillations. A natural question is whether localized perturbations disperse and whether the linearized equations describe their asymptotic evolution.
	
	In this paper, we study this question for a homogeneous charged Bose--Einstein condensate at zero temperature. In the completely condensed regime, the fraction of particles occupying a single quantum state tends to one as the total particle number tends to infinity. We describe the condensate by a wave function $\psi(t,x)$. We normalize the equilibrium density to one and take $\psi\equiv1$ as the homogeneous equilibrium.
	
	\begingroup
	\emergencystretch=2em
	The wave function $\psi$ and the electrostatic potential $\phi$ satisfy the repulsive Schr\"odinger--Poisson system on $\RR^3$,
	\begin{equation}
		\begin{cases}
			i\partial_t\psi=-\Delta\psi+\phi\psi,\\
			-\Delta\phi=|\psi|^2-1,\\
			\psi(0,x)=\psi_0(x),\\
			(\psi(t,x),\phi(t,x))\to(1,0)\quad\text{as }|x|\to\infty.
		\end{cases}
		\label{eq:main-cauchy-problem}
	\end{equation}
	\endgroup
	As in~\cite{Foldy1961,LiebSolovej2001}, we assume a fixed, uniform background of opposite charge. In our units, the condensate has charge density $|\psi|^2$ and the background has charge density $-1$. At $\psi\equiv1$, the two charges balance, so $\phi=0$. Solving the Poisson equation gives
	\[
	\phi=\frac{1}{4\pi|\cdot|}*(|\psi|^2-1).
	\]
	Substituting this expression into the Schr\"odinger equation shows that \eqref{eq:main-cauchy-problem} reduces to the following Hartree equation with $V(x)=(4\pi|x|)^{-1}$
	\[
	i\partial_t\psi=-\Delta\psi+\bigl[V*(|\psi|^2-1)\bigr]\psi,
	\]
	where $V$ is a real-valued even interaction potential.
	
	For factorized initial data, the Hartree equation with Coulomb interaction and zero background density arises in the mean-field limit of the many-body Schr\"odinger dynamics of bosons~\cite{ChenLeeSchlein2011,ErdoesYau2001,FroehlichKnowlesSchwarz2009,RodnianskiSchlein2009}. For smooth, compactly supported repulsive interactions, the Hartree equation also describes the evolution of a nearly homogeneous condensate with an initially localized excitation~\cite{DeckertFroehlichPicklPizzo2016,PetratPicklSoffer2020}.
	
	For the local Gross--Pitaevskii equation ($V=\delta_0$), G\'erard~\cite{Gerard2006} proved global well-posedness in the energy space in dimensions two and three. In three dimensions, Gustafson, Nakanishi, and Tsai~\cite{GustafsonNakanishiTsai2009} proved scattering for small localized perturbations of $\psi=1$. Guo, Hani, and Nakanishi~\cite{GuoHaniNakanishi2018} subsequently proved scattering for small data in the energy space with additional angular regularity, without assuming spatial localization.
	
	For a class of nonlocal interactions, de Laire~\cite{Laire2010} proved global well-posedness in the energy space with nonzero boundary conditions at infinity. The Coulomb potential in \eqref{eq:main-cauchy-problem} falls outside the class of interactions treated in that work. Alazard and Carles~\cite{AlazardCarles2007} constructed local solutions of the Schr\"odinger--Poisson system with possibly nondecaying background densities on a time interval uniform in the semiclassical parameter.
	
	Writing $\psi=1+g$ and linearizing \eqref{eq:main-cauchy-problem} about $\psi=1$, we obtain
	\[
	i\partial_t g=-\Delta g+2(-\Delta)^{-1}\operatorname{Re}g.
	\]
	The conserved Hamiltonian for \eqref{eq:main-cauchy-problem} is
	\[
	\|\nabla\psi\|_{L^2}^2+\frac12\big\||\nabla|^{-1}(|\psi|^2-1)\big\|_{L^2}^2.
	\]
	The linearized flow preserves the quadratic energy
	\[
	\|\nabla g\|_{L^2}^2+2\big\||\nabla|^{-1}\operatorname{Re}g\big\|_{L^2}^2.
	\]
	
	To study perturbations of the constant state, we use the density perturbation and the phase gradient of $\psi$. For $\psi(t,x)\neq0$, the Madelung variables are
	\begin{equation}
		a=|\psi|^2-1,\qquad u=2\operatorname{Im}\left(\frac{\nabla\psi}{\psi}\right)=2\nabla\arg\psi.
		\label{eq:condensate-madelung-transform}
	\end{equation}
	The variables $a$ and $u$ satisfy the Euler--Poisson--Korteweg system with quantum capillarity and zero barotropic pressure (see~\cite{DonatelliFeireislMarcati2015} for the general formulation)
	\begin{equation}
		\begin{cases}
			\partial_ta+\operatorname{div}((1+a)u)=0,\\[2pt]
			\partial_tu+(u\cdot\nabla)u+2\nabla(-\Delta)^{-1}a =\displaystyle\nabla\left( \frac{\Delta a}{1+a} -\frac{|\nabla a|^2}{2(1+a)^2}\right),\\[2pt]
			\nabla\times u=0,\\[2pt]
			a(0)=a_0,\qquad u(0)=u_0.
		\end{cases}
		\label{eq:condensate-madelung-system}
	\end{equation}
	For initial data $\psi_0$ in \eqref{eq:main-cauchy-problem}, we take $a_0=|\psi_0|^2-1$ and $u_0=2\operatorname{Im}(\nabla\psi_0/\psi_0)$.
	
	For a general interaction potential $V$, linearizing at $(a,u)=(0,0)$ gives
	\[
	\partial_t a=-\operatorname{div}u,\qquad \partial_t u=\nabla\Delta a-2\nabla(V*a).
	\]
	Since $\partial_t^2a=-\operatorname{div}(\partial_tu)$, we get
	\[
	\partial_t^2a+\Delta^2a-2\Delta(V*a)=0.
	\]
	For $V=\delta_0$, the interaction term is $-2\Delta(V*a)=-2\Delta a$. The Gross--Pitaevskii dispersion relation $|\xi|\sqrt{2+|\xi|^2}$ is wave-like at low frequencies. For the Coulomb potential $V(x)=(4\pi|x|)^{-1}$, the interaction term is $-2\Delta(V*a)=2a$, so the density perturbation satisfies $\partial_t^2a+\Delta^2a+2a=0$. Thus $H(\xi)=\sqrt{2+|\xi|^4}$ is the dispersion relation for the linearized Coulomb system.\footnote{For $\psi=1$, the one-particle density matrix has kernel $\psi(x)\overline{\psi(y)}=1$. Its momentum distribution is $\delta_0$, since $1=\int_{\RR^3}e^{i\xi\cdot(x-y)}\dd\delta_0(\xi)$. Formally substituting this Dirac mass into the dielectric function recovers the same dispersion relation (see~\cite{DavoudiTosi2005,NguyenYou2025a} for the linear response formulas).} In particular,
	\[
	H(\xi)=\sqrt2+\frac{|\xi|^4}{2\sqrt2}+O(|\xi|^8) \quad\text{for }|\xi|\ll1, \qquad H(\xi)\approx|\xi|^2\quad\text{for }|\xi|\gtrsim1.
	\]
	This dispersion relation has the same form as the one obtained in the Bogoliubov approximation for the one-component charged Bose gas~\cite{Foldy1961}.
	
	For Euler--Poisson--Korteweg systems with a barotropic pressure term, small-data scattering was proved in three dimensions by Song~\cite{Song2025a} and in two dimensions by Cui and Shi~\cite{CuiShi2026}. In both works, the pressure contributes the $|\xi|^2$ term in the dispersion relation $\sqrt{1+|\xi|^2+\kappa|\xi|^4}$ with $\kappa>0$. In our system \eqref{eq:condensate-madelung-system}, the barotropic pressure term is absent, so $H(\xi)-H(0)\approx|\xi|^4$ for $|\xi|\ll1$. For localized $h$, the low-frequency part of $e^{-itH}h$ therefore decays like $t^{-3/4}$ in $L^\infty$.
	
	For the linearized Coulomb system, we write $H$ for the corresponding Fourier multiplier and observe that
	\[
	(i\partial_t-H)(Ha+i\partial_t a)=-(\partial_t^2+H^2)a=0.
	\]
	Since $\partial_t a=-\operatorname{div}u$, we introduce
	\[
	z:=|\nabla|^{-1}(Ha-i\operatorname{div}u),\qquad f(t):=e^{itH}z(t).
	\]
	The profile $f$ is constant under the linearized flow.
	
	For the Hartree equation with Coulomb interaction and zero background density on $\RR^3$, solutions with small localized initial data exhibit modified scattering with a logarithmic phase correction~\mbox{\cite{HayashiNaumkin1998,KatoPusateri2011,Hoose2025}}. For a class of small, localized perturbations of $\psi=1$, we prove scattering to the linearized flow without a time-dependent phase correction.
	
	\subsection{Main results}
	Fix $\delta=10^{-2}$. Let $N_0\geq10^3\delta^{-1}$ be an even integer and set $N_1=N_0/2+2$. We write $\langle x\rangle:=(1+|x|^2)^{1/2}$.
	
	\begin{theorem}[Global existence and scattering]
		\label{thm:main}
		There exist constants $\varepsilon_*>0$ and $C\geq1$, depending only on the fixed parameters, such that if $\psi_0\colon\RR^3\to\mathbb C$ satisfies
		\begin{equation}
			\|\psi_0-1\|_{H^{N_0+1}}+\big\||x|^3(\psi_0-1)\big\|_{L^2}
			+\big\|(-\Delta)^{-1}(|\psi_0|^2-1)\big\|_{L^2}\leq\varepsilon_0\leq\varepsilon_*,
			\label{eq:physical-initial-data}
		\end{equation}
		then the Cauchy problem \eqref{eq:main-cauchy-problem} has a unique global solution $\psi$ in the class
		\[
		\psi-1\in C([0,\infty);L^6),\qquad \nabla\psi,\,|\nabla|^{-1}(|\psi|^2-1)\in C([0,\infty);H^{N_0}).
		\]
		For every $t\geq0$, we have
		\[
		\begin{aligned}
			\langle t\rangle^{-C\varepsilon_0}\Bigl(\|\psi(t)-1\|_{H^{N_0+1}}+\big\||\nabla|^{-1}(|\psi(t)|^2-1)\big\|_{H^{N_0}}\Bigr) &\leq C\varepsilon_0,\\
			\langle t\rangle\|\operatorname{Re}\psi(t)-1\|_{L^\infty} +\langle t\rangle^{1/2}\|\operatorname{Im}\psi(t)\|_{L^\infty} +\langle t\rangle^{3/4}\|\nabla\psi(t)\|_{L^\infty} &\leq C\varepsilon_0 .
		\end{aligned}
		\]
		Moreover, there exists a solution $g\in C([0,\infty);H^{N_1+3}(\RR^3))$ of the linearized equation $i\partial_t g=-\Delta g+2(-\Delta)^{-1}\operatorname{Re}g$ such that, for all $t\geq0$,
		\[
		\begin{aligned}
			\|g(t)\|_{H^{N_1+3}} &\leq C\varepsilon_0,\\
			\|\nabla(\psi(t)-1-g(t))\|_{H^{N_1+2}}+\big\||\nabla|^{-1}\operatorname{Re}(\psi(t)-1-g(t))\big\|_{H^{N_1+2}} &\leq C\varepsilon_0^2\langle t\rangle^{-3/8},\\
			\|\psi(t)-1-g(t)\|_{H^{N_1+3}} &\leq C\varepsilon_0^2\langle t\rangle^{-1/8}.
		\end{aligned}
		\]
	\end{theorem}
	
	To prove Theorem~\ref{thm:main}, we first establish the following result for the Euler--Poisson--Korteweg system \eqref{eq:condensate-madelung-system}. Let $Z$ be as in Definition~\ref{def:profile-norm}.
	
	\begin{theorem}[Global existence and scattering in the Madelung variables]
		\label{thm:madelung}
		Let $a_0\in L^2(\RR^3;\RR)$ and $u_0\in L^2(\RR^3;\RR^3)$ satisfy $\nabla\times u_0=0$, and set $z_0:=H|\nabla|^{-1}a_0-i|\nabla|^{-1}\operatorname{div}u_0$. There exist constants $\varepsilon_*>0$ and $C\geq1$, depending only on the fixed parameters, such that if
		\[
		\varepsilon_0:=\|z_0\|_{H^{N_0}\cap Z}\leq\varepsilon_*,
		\]
		then \eqref{eq:condensate-madelung-system} has a unique global solution $(a,u)$ with $1+a\geq1/2$ and
		\[
		z=|\nabla|^{-1}(Ha-i\operatorname{div}u)\in C([0,\infty);H^{N_0}),\qquad f=e^{itH}z\in C([0,\infty);Z).
		\]
		For every $t\geq0$, we have
		\[
		\begin{aligned}
			\langle t\rangle^{-C\varepsilon_0}\|z(t)\|_{H^{N_0}} &\leq C\varepsilon_0,\\
			\|f(t)\|_Z &\leq C\varepsilon_0,\\
			\langle t\rangle^{3/4}\|z(t)\|_{L^\infty} +\langle t\rangle\|\nabla z(t)\|_{W^{N_1,\infty}} &\leq C\varepsilon_0.
		\end{aligned}
		\]
		Moreover, there exists $f_{\infty}\in H^{N_1+2}\cap Z$ such that, for every $t\geq0$,
		\[
		\|f(t)-f_{\infty}\|_Z\leq C\varepsilon_0^2,\qquad \|z(t)-e^{-itH}f_{\infty}\|_{H^{N_1+2}}\leq C\varepsilon_0^2\langle t\rangle^{-3/8}.
		\]
	\end{theorem}
	
	\begin{remark}[A weaker localization assumption]\label{rem:weaker-localization}
		Let $\psi_0\colon\RR^3\to\mathbb C$ be continuous and nonvanishing, with $\psi_0(x)\to1$ as $|x|\to\infty$. Assume that $\nabla\psi_0,\,|\psi_0|^2-1\in L^2(\RR^3)$. Let $\arg\psi_0$ denote the unique continuous real-valued function satisfying
		\[
		e^{i\arg\psi_0}=\frac{\psi_0}{|\psi_0|},\qquad \lim_{|x|\to\infty}\arg\psi_0(x)=0.
		\]
		The conclusions of Theorem~\ref{thm:main} hold if we replace \eqref{eq:physical-initial-data} by
		\begin{equation}
			\big\|H|\nabla|^{-1}(|\psi_0|^2-1)+2i|\nabla|\arg\psi_0\big\|_{H^{N_0}\cap Z}\leq\varepsilon_0\leq\varepsilon_*.
			\label{eq:profile-initial-data}
		\end{equation}
	\end{remark}
	
	\begin{remark}[Neutrality]
		\label{rem:neutrality}
		Under the regularity and localization assumptions on $\psi_0-1$ in \eqref{eq:physical-initial-data}, we have
		\[
		(-\Delta)^{-1}(|\psi_0|^2-1)\in L^2(\RR^3)
		\quad\Longleftrightarrow\quad
		\int_{\RR^3}(|\psi_0|^2-1)\dd x=0.
		\]
		If $|\psi_0|^2-1\in L^1(\RR^3)$, then \eqref{eq:profile-initial-data} also implies neutrality (see Section~\ref{subsec:hartree-scattering}).
	\end{remark}
	
	\subsection{Overview of the proof}
	The Schr\"odinger equation in \eqref{eq:main-cauchy-problem} is semilinear, and its quadratic terms include $(-\Delta)^{-1}|\psi-1|^2$, whose multiplier is singular at zero output frequency. We use the Madelung transform to remove the inverse Laplacian from the nonlinear terms. The quadratic symbols defined in \eqref{eq:condensate-total-symbol} satisfy
	\[
	|\fm_{\mu\nu}(\xi,\eta)|\lesssim|\eta|+|\xi|,\qquad |\xi|,|\xi-\eta|,|\eta|\leq1.
	\]
	The transformed system is quasilinear, and we control its highest-order terms through cancellations in the energy weighted by $1+a$.
	
	We prove Theorem~\ref{thm:madelung} by bootstrapping the $H^{N_0}$-norm of $z$, together with the $Z$-norm of its profile $f$. We choose $Z$ with a low-frequency weight strong enough to give the $t^{-1}$ decay required for the coefficients in the high-order energy estimate. The quadratic $++$ interaction has no null structure on its space--time resonant set, which is a two-dimensional sphere. Near the resonant output sphere, we use a spatial exponent below $1$ in $Z$.
	
	\subsubsection*{Space--time resonance}
	We analyze the quadratic terms in Duhamel's formula using the space--time resonance method of Germain--Masmoudi--Shatah~\cite{GermainMasmoudiShatah2009} and Gustafson--Nakanishi--Tsai~\cite{GustafsonNakanishiTsai2009}. Following~\cite{IonescuPausader2014}, we decompose the profile in space and frequency. For $f(t)=e^{itH}z(t)$, with $f^+=f$ and $f^-=\overline f$, the quadratic terms contain the oscillatory factor $e^{is\Phi_{\mu\nu}}$, where
	\[
	\Phi_{\mu\nu}(\xi,\eta)=H(\xi)-\mu H(\xi-\eta)-\nu H(\eta),\qquad \mu,\nu=\pm.
	\]
	Here $\xi$ is the output frequency, and $\xi-\eta$ and $\eta$ are the input frequencies. Away from the time-resonant set $\{\Phi_{\mu\nu}=0\}$, we integrate by parts in $s$. This introduces a factor $1/\Phi_{\mu\nu}$ and produces quadratic boundary terms and time integrals containing $\partial_s f$.
	
	Away from the space-resonant set, we integrate by parts in $\eta$, using a lower bound on $|\nabla_\eta\Phi_{\mu\nu}|$ to gain a factor $s^{-1}$. When the $\eta$-derivative falls on an input profile, we control the resulting spatial moment using the physical-space localization of that input. The difficulty arises when both $|\Phi_{\mu\nu}|$ and $|\nabla_\eta\Phi_{\mu\nu}|$ are small.
	
	\subsubsection*{Energy estimate}
	The quantum capillarity term in \eqref{eq:condensate-madelung-system} leads to an apparent loss of two derivatives of $a$. To avoid this loss, we follow~\cite{BenzoniGavageDanchinDescombes2007,Song2025a} and estimate the complex vector field $u+i\nabla\log(1+a)$ with the weight $1+a$. With this choice of weight, the highest-order terms cancel after integration by parts.
	
	The coefficients in the energy estimate involve derivatives of $u$ and the density perturbation $a$. Since $u=R\operatorname{Im}z$ and $a=|\nabla|H^{-1}\operatorname{Re}z$, these terms carry at least one derivative of $z$ at low frequencies. At the quartic scale $2^k\approx t^{-1/4}$, one derivative improves the linear decay from~$t^{-3/4}$~to~$t^{-1}$.
	
	We choose the low-frequency weight in $Z$ so that the linear estimates under the bootstrap assumption yield
	\[
	\sum_{|\alpha|\leq N_1}\sum_{k\in\mathbb Z}2^k\|P_k\partial^\alpha z(t)\|_{L^\infty} \lesssim \varepsilon_1\langle t\rangle^{-1}.
	\]
	Using this decay bound in the weighted energy estimate, we obtain
	\[
	\mathcal E_{N_0}(t)\lesssim\mathcal E_{N_0}(0)+\varepsilon_1\int_0^t\langle s\rangle^{-1}\mathcal E_{N_0}(s)\dd s.
	\]
	Gronwall's inequality then implies $\mathcal E_{N_0}(t)\lesssim\mathcal E_{N_0}(0)\langle t\rangle^{C\varepsilon_1}$.
	
	\subsubsection*{Resonance geometry and the $Z$-norm}
	The space--time resonant set is nonempty only for the $++$ interaction. In this case, space resonance forces $\eta=\xi/2$, and time resonance then requires $H(\xi)=2H(\xi/2)$. This gives
	\[
	\mathcal R_{++}=\{(\xi,\eta):|\xi|=2^{3/4},\ \eta=\xi/2\}.
	\]
	The input frequencies have magnitude $2^{-1/4}$, and the output frequency has magnitude $2^{3/4}$. For related space--time resonant geometries, see~\cite{Germain2011,IonescuPausader2014,GuoIonescuPausader2016,IonescuLie2018,You2026,DengIonescuPausaderPusateri2017,Zhu2025}.
	
	On $\mathcal R_{++}$, both $\fm_{++}$ and $\nabla_\xi\Phi_{++}$ are nonzero. For $\omega\in S^2$, we have
	\[
	\fm_{++}(2^{3/4}\omega,2^{-1/4}\omega)=\frac35\,2^{-1/4},\qquad \nabla_\xi\Phi_{++}(2^{3/4}\omega,2^{-1/4}\omega)=3\sqrt{\frac25}\,2^{1/4}\omega.
	\]
	By Plancherel's theorem, we have $\|xf\|_{L^2}\approx\|\nabla_\xi\widehat f\|_{L^2}$. At resonance, differentiating $e^{is\Phi_{++}}$ in $\xi$ costs a factor of $s$ because $\nabla_\xi\Phi_{++}\ne0$. To see the effect on spatial localization, we consider a bilinear interaction of linear solutions, as in~\cite{BernicotGermain2014}.
	
	Let $\fm$ be smooth, supported in a small neighborhood of $\mathcal R_{++}$, with $\fm(\xi,\xi/2)\neq0$ at some point of the output sphere. The corresponding integral is
	\[
	I(t,\xi):=\int_1^t\int e^{is\Phi_{++}(\xi,\eta)}\fm(\xi,\eta)\dd\eta\dd s.
	\]
	The critical point in $\eta$ is $\xi/2$, and the Hessian $D_\eta^2\Phi_{++}(\xi,\xi/2)=-2D^2H(\xi/2)$ is negative definite there. Stationary phase in $\eta$ gives the leading term
	\[
	b(\xi)\int_1^t s^{-3/2}e^{isp(\xi)}\dd s,\qquad p(\xi):=H(\xi)-2H(\xi/2),
	\]
	with $b$ smooth and nonzero wherever $\fm(\xi,\xi/2)\neq0$. The stationary phase remainder and its first $\xi$ derivative are integrable in $s$. For $p\ne0$, we set $r=s|p|$ in $\int_1^\infty s^{-3/2}(e^{isp}-1)\dd s$ to obtain
	\[
	\int_1^\infty \frac{e^{isp}}{s^{3/2}}\dd s =2+|p|^{1/2}\int_0^\infty \frac{e^{i\,\operatorname{sgn}(p)r}-1}{r^{3/2}}\dd r -\int_0^1\frac{e^{isp}-1}{s^{3/2}}\dd s.
	\]
	The coefficient of $|p|^{1/2}$ is nonzero for either sign of $p$, since its real part is $\int_0^\infty r^{-3/2}(\cos r-1)\dd r<0$. The last term is smooth in $p$.
	
	Since $p$ has a simple radial zero at $|\xi|=2^{3/4}$, the gradient of $\lim_{t\to\infty}I(t,\xi)$ has size $\bigl||\xi|-2^{3/4}\bigr|^{-1/2}$ near each point of the sphere where $b\neq0$. The gradient is not locally in $L^2$ there, so the inverse Fourier transform of the limit has no finite first spatial moment in $L^2$. We therefore use a spatial exponent below $1$ on the shells closest to the resonant output sphere.
	
	We adapt the localized norms in~\cite{DengIonescuPausaderPusateri2017,IonescuLie2018,IonescuPausader2014} to the present dispersion relation and resonant geometry. The $Z$-norm in Definition~\ref{def:profile-norm} measures the spatial localization of $\partial^\alpha f$ for $|\alpha|\leq N_1$. The operator $Q_{jk}$ localizes first to frequency $2^k$ and then to spatial scale $2^j$. The multipliers $A_n^{(j)}$ further localize according to the distance from the output sphere. We measure each spatial piece by
	\[
	\|g\|_{B_j}=\sup_{0\leq n\leq j+1}2^{(1+\delta)j-2\delta n}\|A_n^{(j)}g\|_{L^2}.
	\]
	The weight is $2^{(1+\delta)j}$ away from the sphere and of order $2^{(1-\delta)j}$ on the closest shell, at distance $\lesssim2^{-j}$ from the sphere.
	
	The $Z_1$-norm is
	\[
	\|g\|_{Z_1}=\sup_{(k,j)\in\mathcal J} 2^{2k_+-(1/2-\delta)k_-}\|Q_{jk}g\|_{B_j}.
	\]
	The $Z$-norm sums $\|\partial^\alpha f\|_{Z_1}$ over $|\alpha|\leq N_1$.
	
	At low frequencies $2^k\ll1$, the weight in $Z_1$ gives a uniform $L^1$ bound for the atom at the smallest spatial scale $j=-k$. Indeed, by the $L^1$ boundedness of $P_{[k-2,k+2]}$, Cauchy--Schwarz on the support of $Q_{-k,k}f$, and \eqref{eq:atom-moments}, we obtain
	\[
	\|f_{-k,k}\|_{L^1}\lesssim 2^{-3k/2}\|Q_{-k,k}f\|_{L^2} \lesssim 2^{-3k/2}2^{(1/2-\delta)k}2^{(1+\delta)k}\|f\|_{Z_1}=\|f\|_{Z_1}.
	\]
	When $t2^{4k}\approx1$, the $L^1\to L^\infty$ estimate \eqref{eq:dyadic-L1-Linfty} gives $\|e^{-itH}f_{-k,k}\|_{L^\infty}\lesssim 2^{3k}\|f\|_{Z_1}$, where $2^{3k}\approx t^{-3/4}$. In Proposition~\ref{prop:linear-decay}, we sum the atom estimates over all $j\geq-k$ and split the low-frequency sum at $2^k\approx t^{-1/4}$ to obtain $t^{-3/4}$ decay in $L^\infty$. One spatial derivative contributes a factor $2^k$ and gives $t^{-1}$ decay.
	
	\subsubsection*{Bilinear estimates in the $Z$-norm}
	At large modulation, we integrate by parts in time. When the derivative falls on an input, we combine the $L^2$ decay of $\partial_s f$ with the $L^\infty$ and $L^4$ bounds on the other input. In the $L^4$ estimate, Bernstein's inequality on the output annulus contributes a factor $2^{3k/4}$, which absorbs the low-frequency weight in $Z$.
	
	Since $\Phi_{--}\geq3\sqrt2$, only $+-$, $-+$, and $++$ contribute at small modulation. We use the high-order Sobolev bound to restrict the input frequencies. For all three interactions, when one input is localized at a large spatial scale, we combine its spatial decay in $L^{24/11}$ with the time decay of the other input in $L^{24}$.
	
	At smaller spatial scales, we integrate by parts in $\eta$ away from space resonance. For $+-$ and $-+$, we have $|\nabla_\eta\Phi_{\mu\nu}|\approx|\xi|$ at small modulation. In view of the frequency restrictions, $s|\xi|$ is much larger than the spatial scales of both inputs. Thus it remains to consider the $++$ interaction near $\mathcal R_{++}$, where both input frequencies lie away from the resonant output sphere. The stronger spatial weight therefore applies to both inputs. For related uses of this separation, see~\cite{Germain2011,GermainMasmoudi2014,DengIonescuPausader2017,DengIonescuPausaderPusateri2017,You2026}.
	
	At the lowest modulations, we use almost orthogonality in time~\cite{IonescuPausader2014,CuiShi2026}. Writing $e^{is\Phi_{++}}=e^{isp(\xi)}e^{is(\Phi_{++}-p(\xi))}$, we view the time integral as a Fourier transform evaluated at $-p(\xi)$. Since $p$ has a nonzero radial derivative near the sphere, we may change variables from $|\xi|$ to $-p(\xi)$. By the one-dimensional Sobolev inequality and Plancherel in time, it suffices to estimate the remaining amplitude and its first radial derivative.
	
	For the remaining modulation scales near $\mathcal R_{++}$, we integrate by parts in time. In this range, $|\Phi_{++}|\approx2^l$ and $|\eta-\xi/2|^2\lesssim2^l$, so the output is confined to a shell of radial width $O(2^l)$. For the boundary term and the term with the derivative on the time cutoff, we bound the amplitude in $L^\infty_r L^2_\omega$, where $\xi=r\omega$. Integrating in $r$ over the shell then gives a factor $2^{l/2}$ in $L^2_\xi$. For the terms in which the time derivative falls on an input profile, we again use almost orthogonality in time.
	
	Low output frequencies require a separate estimate when $j$ is close to $-k$. In this range, the bounds for the boundary terms on individual time slabs need not be summable in $m$. When $|\xi|\max(|\xi-\eta|,|\eta|)\ll1$, the phase is bounded away from zero, so we integrate by parts over $[0,t]$. For the remaining frequencies, the input frequency weight in \eqref{eq:weighted-quadratic-source} controls the output weight in $Z$, and we integrate directly in time.
	
	Once the bootstrap closes, $\partial_t f$ is integrable in time in $H^{N_1+2}$, so $f(t)$ converges in that space. We then recover scattering for $\psi-1$ from the Madelung variables.
	
	\subsection*{Organization}
	Section~\ref{sec:setup} defines the phases, the space and frequency cutoffs, and the bootstrap norms. Section~\ref{sec:linear-sources} establishes the linear decay and bilinear estimates, and Section~\ref{sec:energy} proves the high-order energy estimate. In Section~\ref{sec:nonlinear-setup}, we reduce the quadratic profile estimate to two bounds on localized outputs and estimate $\partial_s f$. After the reductions in Section~\ref{sec:common-estimates}, we consider large and small modulations in Sections~\ref{sec:large-modulation} and~\ref{sec:resonant-estimates}, respectively. In Section~\ref{sec:higher-order-terms}, we treat the remaining quadratic terms near $j=-k$ for $k\leq0$, as well as the cubic and higher-order terms. In Section~\ref{sec:closure}, we prove local existence, establish Theorem~\ref{thm:madelung} in the Madelung variables, and deduce Theorem~\ref{thm:main}.
	
	\section{Notation and bootstrap assumptions}
	\label{sec:setup}
	
	\paragraph{Notation.}
	The Fourier transform and its inverse are
	\[
	\widehat g(\xi)=(2\pi)^{-d}\int_{\RR^d}e^{-i x\cdot\xi}g(x)\dd x, \qquad g(x)=\int_{\RR^d}e^{i x\cdot\xi}\widehat g(\xi)\dd\xi.
	\]
	Thus $\widehat{gh}=\widehat g*\widehat h$. We also write $\mathcal F g:=\widehat g$. We use $\langle F,G\rangle:=\int_{\RR^3}F\overline G\dd x$.
	
	For a symbol $\fm$ and Schwartz inputs $F_1,F_2$, define
	\[
	\mathcal F\{\mathcal B_{\fm}[F_1,F_2]\}(\xi):=\int_{\RR^3}\fm(\xi,\eta)\widehat F_1(\xi-\eta)\widehat F_2(\eta)\dd\eta.
	\]
	
	We write $D=-i\nabla$. The operators $|\nabla|=(-\Delta)^{1/2}$ and $\langle\nabla\rangle=(1-\Delta)^{1/2}$ have symbols $|\xi|$ and $\langle\xi\rangle$, respectively. We use the Einstein summation convention for repeated spatial indices in $\{1,2,3\}$. The Riesz transforms are $R_j:=\partial_j|\nabla|^{-1}$ and $R:=\nabla|\nabla|^{-1}=(R_1,R_2,R_3)$. We have $R\cdot u=R_j u_j=|\nabla|^{-1}\operatorname{div}u$ and $R\cdot R=-I$.
	
	For $r\in\RR$, write $r_+:=\max(r,0)$ and $r_-:=\min(r,0)$. We write $\mu,\nu=\pm$ for $\mu,\nu\in\{+,-\}$ and identify $+$ and $-$ with $+1$ and $-1$, respectively.
	
	For nonnegative $A,B$, we write $A\lesssim B$ if $A\leq CB$ for some $C>0$, and $A\approx B$ if both $A\lesssim B$ and $B\lesssim A$. Implicit constants may depend on the fixed parameters and cutoff bounds. Unless otherwise indicated, they are uniform in $T$, the signs, and the dyadic indices. A subscript, as in $A\lesssim_M B$, records additional dependence. Constants may change from line to line.
	
	\subsection{Equation and resonance geometry}
	\label{sec:basic}
	
	\subsubsection{Equation, profile, and phases}
	
	Let $H(\xi):=\sqrt{2+|\xi|^4}$. Since $R\cdot u=|\nabla|^{-1}\operatorname{div}u$, we can write $z$ as
	\begin{equation}
		z=H|\nabla|^{-1}a-iR\cdot u.
		\label{eq:condensate-diagonal-variable}
	\end{equation}
	We assume $u(t)\in L^2(\RR^3;\RR^3)$ and $\nabla\times u(t)=0$. By \eqref{eq:condensate-diagonal-variable}, we have
	\begin{equation}
		a=\frac{|\nabla|}{2H}(z+\overline z), \qquad u=\frac{1}{2i}R(z-\overline z).
		\label{eq:condensate-physical-recovery}
	\end{equation}
	
	Using $(u\cdot\nabla)u=\nabla(|u|^2/2)$ in \eqref{eq:condensate-madelung-system} and differentiating \eqref{eq:condensate-diagonal-variable}, we obtain
	\begin{equation}
		(i\partial_t-H)z=-iH R\cdot(au)+\frac12|\nabla||u|^2 +|\nabla|\left(\frac{a}{1+a}\Delta a+\frac{|\nabla a|^2}{2(1+a)^2}\right).
		\label{eq:equation}
	\end{equation}
	
	Write $z^+=z$ and $z^-=\overline z$. By \eqref{eq:condensate-physical-recovery}, the quadratic part of \eqref{eq:equation} is
	\begin{equation}
		\mathcal F\!\left[-iH R\cdot(au)+|\nabla|\left(a\Delta a+\frac{1}{2}\bigl(|u|^2+|\nabla a|^2\bigr)\right)\right](\xi) =\sum_{\mu,\nu}\int_{\RR^3}\fm_{\mu\nu}(\xi,\eta)\widehat z^{\mu}(\xi-\eta)\widehat z^{\nu}(\eta)\dd\eta,
		\label{eq:condensate-quadratic-fourier}
	\end{equation}
	where
	\begin{equation}
		\begin{aligned}
			\fm_{\mu\nu}(\xi,\eta) &=\frac{\mu}{4}\frac{H(\xi)|\eta|}{H(\eta)} \frac{\xi\cdot(\xi-\eta)}{|\xi|\,|\xi-\eta|} +\frac{\mu\nu}{8}|\xi| \frac{\eta\cdot(\xi-\eta)}{|\eta|\,|\xi-\eta|}\\
			&\quad-\frac14\frac{|\xi|\,|\eta|\,|\xi-\eta|}{H(\eta)H(\xi-\eta)} \left(|\xi-\eta|^2+\frac12\eta\cdot(\xi-\eta)\right).
		\end{aligned}
		\label{eq:condensate-total-symbol}
	\end{equation}
	
	Define the profile by
	\begin{equation}
		f(t):=e^{itH}z(t).
		\label{eq:signed-profiles}
	\end{equation}
	We write $f^+=f$ and $f^-=\overline f$. Then $z^\pm(t)=e^{\mp itH}f^\pm(t)$. For $\mu,\nu=\pm$, the phases are
	\[
	\Phi_{\mu\nu}(\xi,\eta) :=H(\xi)-\mu H(\xi-\eta)-\nu H(\eta).
	\]
	The cubic and higher-order part of \eqref{eq:equation} is $-|\nabla|\mathcal N_{\geq3}(a)$, where
	\[
	\mathcal N_{\geq3}(a):=\frac{a^2}{1+a}\Delta a+\frac{a(2+a)}{2(1+a)^2}|\nabla a|^2.
	\]
	By \eqref{eq:condensate-quadratic-fourier} and the definition \eqref{eq:signed-profiles}, the profile satisfies
	\begin{equation}
		\partial_t\widehat f(t,\xi) =-i\sum_{\mu,\nu}\int_{\RR^3} e^{it\Phi_{\mu\nu}(\xi,\eta)}\fm_{\mu\nu}(\xi,\eta) \widehat f^{\mu}(t,\xi-\eta) \widehat f^{\nu}(t,\eta)\dd\eta +ie^{itH(\xi)}|\xi|\,\widehat{\mathcal N_{\geq3}(a(t))}(\xi).
		\label{eq:profile-equation}
	\end{equation}
	In bilinear expressions, the frequency indices $k,k_1,k_2$ correspond to $\xi,\xi-\eta,\eta$, respectively. Whenever we exchange the inputs, we also exchange their signs, differential operators, and localization indices.
	
	\subsubsection{Derivatives of the dispersion relation}
	
	For $h(r):=\sqrt{2+r^4}$,
	\begin{equation}
		h'(r)=\frac{2r^3}{\sqrt{2+r^4}}, \qquad \nabla H(\zeta) =\frac{2|\zeta|^2\zeta}{\sqrt{2+|\zeta|^4}}.
		\label{eq:group-velocity}
	\end{equation}
	For $r=|\zeta|>0$, we have
	\[
	D^2H(\zeta)=h''(r)\frac{\zeta\otimes\zeta}{r^2} +\frac{h'(r)}{r}\left(I-\frac{\zeta\otimes\zeta}{r^2}\right).
	\]
	The radial eigenvalue and the tangential eigenvalue (of multiplicity two) of $D^2H(\zeta)$ are
	\begin{equation}
		h''(r) =\frac{2r^2(6+r^4)}{(2+r^4)^{3/2}}, \qquad \frac{h'(r)}r =\frac{2r^2}{\sqrt{2+r^4}}.
		\label{eq:hessian-eigenvalues}
	\end{equation}
	The Hessian is positive definite away from the origin, and
	\begin{equation}
		\abs{\nabla H(\zeta)} \approx
		\begin{cases}
			|\zeta|^3,&|\zeta|\leq1,\\
			|\zeta|,&|\zeta|\geq1,
		\end{cases}
		\qquad \norm{D^2H(\zeta)}{\mathrm{op}} \approx \frac{|\zeta|^2}{\sqrt{2+|\zeta|^4}}.
		\label{eq:velocity-hessian-sizes}
	\end{equation}
	
	\subsubsection{Time, space, and space--time resonant sets}
	\label{subsec:resonance-geometry}
	
	We define the time, space, and space--time resonant sets by
	\[
	\mathcal T_{\mu\nu} :=\{\Phi_{\mu\nu}=0\}, \qquad \mathcal S_{\mu\nu} :=\{\nabla_\eta\Phi_{\mu\nu}=0\}, \qquad \mathcal R_{\mu\nu} :=\mathcal T_{\mu\nu}\cap\mathcal S_{\mu\nu}.
	\]
	The phase derivatives are
	\begin{align}
		\nabla_\xi\Phi_{\mu\nu} &=\nabla H(\xi) -\mu\nabla H(\xi-\eta),                       \label{eq:xi-phase-gradient}\\
		\nabla_\eta\Phi_{\mu\nu} &=\mu\nabla H(\xi-\eta) -\nu\nabla H(\eta).                             \label{eq:eta-phase-gradient}
	\end{align}
	
	Since $\nabla H$ is odd and injective,
	\begin{align*}
		\mathcal S_{++} =\mathcal S_{--} &=\{(\xi,\eta):\eta=\xi/2\},\\
		\mathcal S_{+-}=\mathcal S_{-+} &=\{(\xi,\eta):\xi=0\}.
	\end{align*}
	The $--$ phase is at least $3\sqrt2$, so $\mathcal T_{--}=\varnothing$.  On $\mathcal S_{+-}$, $\Phi_{+-}(0,\eta)=\sqrt2$.  Hence $\mathcal R_{+-}=\varnothing$, even though $\mathcal T_{+-}$ is nonempty.  The $-+$ case follows by exchanging the inputs.
	
	On $\mathcal S_{++}$, the time-resonance equation is $H(\xi)=2H(\xi/2)$, which gives $\abs\xi^4=8$. Hence
	\begin{equation}
		\mathcal R_{++} =\{(\xi,\eta):\abs\xi=2^{3/4},\ \eta=\xi/2\}.
		\label{eq:resonant-set}
	\end{equation}
	The output and input projections of the resonant set are
	\begin{equation}
		\pi_\xi\mathcal R_{++} =\{\abs\xi=2^{3/4}\}, \qquad \pi_\eta\mathcal R_{++} =\pi_{\xi-\eta}\mathcal R_{++} =\{\abs\eta=2^{-1/4}\}.
		\label{eq:resonant-projections}
	\end{equation}
	On $\mathcal R_{++}$, the Hessian $D_\eta^2\Phi_{++}(\xi,\xi/2)=-2D^2H(\xi/2)$ is negative definite by \eqref{eq:hessian-eigenvalues}.
	
	Write $\xi=r\omega$, $|\omega|=1$. Then $p(r\omega):=\Phi_{++}(r\omega,r\omega/2)=h(r)-2h(r/2)$, and
	\[
	\left.\frac{d}{dr}p(r\omega)\right|_{r=2^{3/4}} =h'(2^{3/4})-h'(2^{-1/4})=\frac{3\cdot 2^{3/4}}{\sqrt{5}}>0.
	\]
	Thus $p$ has a simple radial zero on $\abs\xi=2^{3/4}$.
	
	Evaluating \eqref{eq:condensate-total-symbol} on $\mathcal R_{++}$ gives
	\begin{equation}
		\fm_{++}(2^{3/4}\omega,2^{-1/4}\omega)=\frac35\,2^{-1/4}>0,\qquad |\omega|=1.
		\label{eq:condensate-nonnull-resonance}
	\end{equation}
	Thus the $++$ interaction has no null-form cancellation on $\mathcal R_{++}$.
	
	We next record a restriction on the frequencies near time resonance. Since $H(0)=\sqrt2$, we have $|\Phi_{\mu\nu}|\geq\sqrt2$ whenever one of the three frequencies vanishes. The following lemma quantifies this observation. See also Song~\cite{Song2025} for a related observation on the quadratic beam equation.
	
	\begin{lemma}[A lower bound for the interaction phase]
		\label{lem:phase-gap}
		Let $\mu,\nu=\pm$, and order $|\xi|,|\eta|,|\xi-\eta|$ as $r_1\leq r_2\leq r_3$.  Then
		\[
		\abs{\Phi_{\mu\nu}(\xi,\eta)}\geq\sqrt2-2r_1r_3.
		\]
		In particular, $r_1r_3\leq1/4$ implies $|\Phi_{\mu\nu}|\geq1/2$, and $\Phi_{\mu\nu}=0$ implies $r_1r_3\geq1/\sqrt2$.
	\end{lemma}
	
	\begin{proof}
		By the triangle inequality, $r_3\leq r_2+r_1$. Since $h'(s)\leq2s$ for $s\geq0$, we have
		\[
		h(r_3)-h(r_2)\leq2r_3(r_3-r_2)\leq2r_1r_3.
		\]
		If the coefficients of $h(r_3)$ and $h(r_2)$ in $\Phi_{\mu\nu}$ have opposite signs, the reverse triangle inequality gives
		\[
		|\Phi_{\mu\nu}|\geq h(r_1)-[h(r_3)-h(r_2)]\geq\sqrt2-2r_1r_3.
		\]
		If these coefficients have the same sign, then $|\Phi_{\mu\nu}|\geq h(r_3)+h(r_2)-h(r_1)\geq h(r_3)\geq\sqrt2$.
	\end{proof}
	
	\subsection{Dyadic frequency and spatial localization}
	\label{subsec:dyadic-localization}
	
	\subsubsection{Littlewood--Paley projections}
	
	Let $\varphi:\RR\to[0,1]$ be smooth and even, equal to one on $[-1,1]$, supported in $[-2,2]$, and nonincreasing on $[0,\infty)$.  We use the same notation for its radial extension. For $k\in\mathbb Z$, set
	\[
	\varphi_{\leq k}(x):=\varphi(2^{-k}|x|), \qquad \varphi_k:=\varphi_{\leq k}-\varphi_{\leq k-1}.
	\]
	For an interval $I\subseteq\RR$, let
	\[
	\varphi_I(x):=\sum_{k\in I\cap\mathbb Z}\varphi_k(x),\qquad x\neq0,
	\]
	and extend $\varphi_I$ continuously to $x=0$. For $c\in\RR$, we use $\varphi_{\leq c}=\varphi_{(-\infty,c]}$ and $\varphi_{\geq c}=\varphi_{[c,\infty)}$. We write $P_k:=\varphi_k(D)$ and $P_I:=\varphi_I(D)$ for the corresponding Fourier multipliers.
	
	If $\varphi_{[k-4,k+4]}(\xi)\varphi_{[k_1-4,k_1+4]}(\xi-\eta) \varphi_{[k_2-4,k_2+4]}(\eta)\neq0$, then
	\begin{equation}
		k\leq\max(k_1,k_2)+10,\qquad |k_1-k_2|>10 \ \Rightarrow\ |k-\max(k_1,k_2)|\leq 10.
		\label{eq:dyadic-support-relations}
	\end{equation}
	
	For a symbol $\fm$ on $\RR^3$ or $\RR^3\times\RR^3$, set $\|\fm\|_{\mathcal S^\infty}:=\|\mathcal F^{-1}\fm\|_{L^1}$, with the inverse Fourier transform taken in all frequency variables. For $k,k_1,k_2\in\mathbb Z$, write
	\[
	\norm{\fm}{\mathcal S^\infty_{k,k_1,k_2}} :=\big\|\varphi_k(\xi)\varphi_{k_1}(\xi-\eta)\varphi_{k_2}(\eta)\fm(\xi,\eta)\big\|_{\mathcal S^\infty}.
	\]
	
	Choose integers $k_{\mathrm{lo}}\ll-1$ and $k_{\mathrm{hi}}\gg1$ with $k_{\mathrm{lo}}+10<0$. For any $g$, write $g=g^{\mathrm{lo}}+g^{\mathrm{med}}+g^{\mathrm{hi}}$, where
	\begin{equation}
		g^{\mathrm{lo}}:=P_{\leq k_{\mathrm{lo}}}g,\qquad g^{\mathrm{med}}:=(P_{\leq k_{\mathrm{hi}}}-P_{\leq k_{\mathrm{lo}}})g,\qquad g^{\mathrm{hi}}:=(I-P_{\leq k_{\mathrm{hi}}})g.
		\label{eq:fixed-low-high-split}
	\end{equation}
	
	\subsubsection{Spatial localization}
	
	For integers $a<b$ and $j\in[a,b]\cap\mathbb Z$, define
	\[
	\varphi_j^{[a,b]}(x):=
	\begin{cases}
		\varphi_j(x),&a<j<b,\\
		\varphi_{\leq a}(x),&j=a,\\
		\varphi_{\geq b}(x),&j=b.
	\end{cases}
	\]
	Let
	\[
	\mathcal J :=\{(k,j)\in\mathbb Z\times\mathbb Z_{\geq0}:k+j\geq0\} =\{(k,j)\in\mathbb Z^2:j\geq(-k)_+\}.
	\]
	For $(k,j)\in\mathcal J$, set
	\[
	\widetilde\varphi_j^{(k)}(x):=
	\begin{cases}
		\varphi_{\leq (-k)_+}(x),&j=(-k)_+,\\
		\varphi_j(x),&j>(-k)_+.
	\end{cases}
	\]
	For $j=(-k)_+$, the cutoff is supported in $|x|\lesssim2^j$; for $j>(-k)_+$, it is supported in the annulus $|x|\approx2^j$. These cutoffs form a spatial partition of unity:
	\[
	\sum_{j\geq(-k)_+}\widetilde\varphi_j^{(k)}(x)=1, \qquad k\in\mathbb Z.
	\]
	For $(k,j)\in\mathcal J$, define
	\begin{equation}
		Q_{jk}g:=\widetilde\varphi_j^{(k)}P_kg,\qquad g_{j,k}:=P_{[k-2,k+2]}Q_{jk}g.
		\label{eq:reprojected-atom}
	\end{equation}
	We have $\norm{Q_{jk}g}{L^2}\leq\norm g{L^2}$. The atom $Q_{jk}g$ is supported in $|x|\lesssim2^j$, while $g_{j,k}$ has Fourier support in $|\xi|\approx2^k$. For a profile $f$, we have
	\[
	\sum_{j\geq (-k)_+}Q_{jk}f=P_kf, \qquad \sum_{j\geq (-k)_+}f_{j,k}=P_kf.
	\]
	By convention, for fixed $k$, a sum over $j$ is restricted to indices with $(k,j)\in\mathcal J$.
	
	For every integer $q\geq0$, we have
	\begin{equation}
		\norm{\nabla_\xi^q\widehat{Q_{jk}g}}{L^2} +\norm{\nabla_\xi^q\widehat g_{j,k}}{L^2} \lesssim_q2^{qj}\norm{Q_{jk}g}{L^2}.
		\label{eq:reprojected-atom-bounds}
	\end{equation}
	Each $\xi$-derivative of the frequency cutoff costs at most $C2^{-k}\leq C2^j$.
	
	\subsection{The profile norm}
	\label{subsec:profile-bootstrap-norms}
	
	By \eqref{eq:resonant-projections}, the distance to the resonant output sphere is $\bigl|\abs\xi-2^{3/4}\bigr|$.  The small neighborhood $\bigl|\abs\xi-2^{3/4}\bigr|\leq2^{-9}$ of this sphere is disjoint from the origin and from the resonant input sphere $\{\abs\xi=2^{-1/4}\}$.  For $n\in\mathbb Z$, define
	\[
	\widehat{A_{n}g}(\xi) :=\varphi_{-n}\!\left( 2^{10}(\abs\xi-2^{3/4})\right)\widehat g(\xi).
	\]
	For an interval $I\subseteq\RR$ and $B\in\RR$, write
	\[
	A_{I}:=\sum_{n\in I\cap\mathbb Z}A_{n},\qquad A_{\leq B}:=A_{(-\infty,B]},\qquad A_{\geq B}:=A_{[B,\infty)}.
	\]
	For $n\in\mathbb Z$, the multiplier $A_{\geq n}$ localizes to frequencies within distance $\lesssim 2^{-n-10}$ of the resonant sphere and has symbol $\varphi\!\left(2^{n+10}(\abs\xi-2^{3/4})\right)$.
	
	For $j\in\mathbb Z_{\geq0}$, set
	\[
	A_0^{(j)}:=A_{\leq0},\qquad A_n^{(j)}:=A_n\quad(1\leq n\leq j),\qquad A_{j+1}^{(j)}:=A_{\geq j+1}.
	\]
	Then $A_{\leq0}=I-A_{\geq1}$ and $\sum_{n=0}^{j+1}A_n^{(j)}=I$. For $1\leq n\leq j$, $A_n^{(j)}$ localizes to $\bigl|\abs\xi-2^{3/4}\bigr|\approx2^{-n-10}$, while $A_{j+1}^{(j)}$ localizes to $\bigl|\abs\xi-2^{3/4}\bigr|\lesssim2^{-j-10}$.
	
	\begin{definition}[The $Z$-norm]
		\label{def:profile-norm}
		For $j\in\mathbb Z_{\geq0}$, define
		\begin{equation}
			\norm g{B_j} :=\sup_{0\leq n\leq j+1} 2^{(1+\delta)j-2\delta n} \norm{A_{n}^{(j)}g}{L^2}.
			\label{eq:distance-Bj}
		\end{equation}
		Then define
		\begin{equation}
			\norm g{Z_1} :=\sup_{(k,j)\in\mathcal J}2^{2k_+-(1/2-\delta)k_-}\norm{Q_{jk}g}{B_j}.
			\label{eq:distance-Z}
		\end{equation}
		
		Finally, define
		\begin{equation}
			\norm{g}{Z}:=\sum_{|\alpha|\leq N_1}\norm{\partial^\alpha g}{Z_1}.
			\label{eq:Z-norm}
		\end{equation}
		The corresponding spaces are
		\[
		Z_1:=\{g\in L^2(\RR^3):\norm g{Z_1}<\infty\},\qquad Z:=\{g\in L^2(\RR^3):\norm g{Z}<\infty\}.
		\]
	\end{definition}
	
	For every $g$ and $(k,j)\in\mathcal J$, we have
	\begin{equation}
		2^{2k_+-(1/2-\delta)k_-}\norm{Q_{jk}g}{B_j} \lesssim 2^{2k_+-(1/2-\delta)k_-+(1+\delta)j}\norm{Q_{jk}g}{L^2}.
		\label{eq:strong-output-bound}
	\end{equation}
	
	\paragraph{Parameters.}
	
	With $\delta=10^{-2}$, set
	\begin{equation}
		N:=4\delta^{-2},\qquad N_\xi:=10\delta^{-2}.
		\label{eq:output-parameters}
	\end{equation}
	Since $N_0\geq10^3\delta^{-1}$ and $N_1=N_0/2+2$, we have
	\begin{equation}
		N+4\leq N_0-N_1,\qquad \frac{\delta(N_0-N_1)}{2(1+\delta)}\geq 10.
		\label{eq:derivative-orders}
	\end{equation}
	For the dyadic decay estimates, set $\gamma:=\delta^3$. We choose a sufficiently large integer $C_2$ and then take $M_0\geq 2C_2$ sufficiently large.
	
	\subsection{Local existence and bootstrap improvement}
	\label{subsec:bootstrap-proposition}
	
	\begin{proposition}[Local existence]
		\label{prop:condensate-local-theory}
		Let $z_0\in H^{N_0}\cap Z$, define $a_0,u_0$ by \eqref{eq:condensate-physical-recovery}, and assume $\inf_x(1+a_0(x))>0$. For some $T_0>0$, there is a unique solution $(a,u)$ of \eqref{eq:condensate-madelung-system} with initial data $(a_0,u_0)$ and $\inf_{[0,T_0]\times\RR^3}(1+a)>0$ such that the corresponding $z$ defined by \eqref{eq:condensate-diagonal-variable} satisfies
		\[
		z\in C([0,T_0];H^{N_0}),\qquad f=e^{itH}z\in C([0,T_0];Z).
		\]
	\end{proposition}
	
	\begin{proposition}[Bootstrap improvement]
		\label{prop:bootstrap}
		Let $N_0,N_1$ be as in Theorem~\ref{thm:main}. There are constants $C\geq1$ and $0<\varepsilon_*\leq1$, depending only on the parameters, with the following property. Let $z\in C([0,T];H^{N_0})$ and $f=e^{itH}z\in C([0,T];Z)$. Assume that $(a,u)$ given by \eqref{eq:condensate-physical-recovery} solves \eqref{eq:condensate-madelung-system} and satisfies $\|a(t)\|_{L^\infty}\leq1/2$ on $[0,T]$. Write $z_0=z(0)$. Suppose
		\begin{equation}
			\norm{z_0}{H^{N_0}}+\norm{z_0}{Z}\leq\varepsilon_0,
			\label{eq:initial-data}
		\end{equation}
		and, for every $t\in[0,T]$,
		\begin{equation}
			\langle t\rangle^{-\delta^4}\norm{z(t)}{H^{N_0}} +\norm{f(t)}{Z} \leq\varepsilon_1\leq\varepsilon_*.
			\label{eq:bootstrap-assumption}
		\end{equation}
		Then, for every $t\in[0,T]$,
		\begin{equation}
			\langle t\rangle^{-\delta^4}\norm{z(t)}{H^{N_0}} +\norm{f(t)}{Z} \leq C\varepsilon_0+C\varepsilon_1^2.
			\label{eq:bootstrap-improvement}
		\end{equation}
	\end{proposition}
	We prove Proposition~\ref{prop:condensate-local-theory} in Section~\ref{subsec:local-existence} and Proposition~\ref{prop:bootstrap} at the end of Section~\ref{sec:higher-order-terms}.
	
	\section{Linear and bilinear estimates}
	\label{sec:linear-sources}
	
	In this section, we collect some lemmas that are used in the remainder of the paper.
	\subsection{Nonstationary phase}
	
	For the following oscillatory integral estimate, see~\cite[Lemma~5.4]{IonescuPausader2014}.
	
	\begin{lemma}
		\label{lem:scalar-nonstationary-phase}
		Let $N\geq1$ be an integer, $\Lambda,\epsilon>0$, $g\in C_c^N(\RR^3)$, and $\phi\in C^{N+1}(\RR^3;\RR)$. Suppose the bounds
		\[
		|\nabla\phi|\geq1,\qquad |\partial^\alpha\phi|\leq C_\alpha\epsilon^{1-|\alpha|}, \qquad 2\leq|\alpha|\leq N+1
		\]
		hold on a neighborhood of $\operatorname{supp}g$. Then
		\[
		\left|\int_{\RR^3}e^{i\Lambda\phi(\zeta)}g(\zeta)\dd\zeta\right| \leq C(\Lambda\epsilon)^{-N} \sum_{|\alpha|\leq N}\epsilon^{|\alpha|} \|\partial^\alpha g\|_{L^1},
		\]
		where $C$ depends only on $N$ and the constants $C_\alpha$ for $2\leq|\alpha|\leq N+1$.
	\end{lemma}
	
	\subsection{Bilinear estimates}
	\label{subsec:basic-bilinear-bounds}
	\begin{lemma}[Schur's test]
		\label{lem:schur-test}
		Let $K$ be a measurable kernel on $\RR^3\times\RR^3$ satisfying
		\[
		\sup_x\int_{\RR^3}|K(x,y)|\dd y<\infty, \qquad \sup_y\int_{\RR^3}|K(x,y)|\dd x<\infty.
		\]
		Then $Tf(x):=\int_{\RR^3}K(x,y)f(y)\dd y$ satisfies
		\begin{equation}
			\norm{T}{L^2\to L^2} \leq \left(\sup_x\int|K(x,y)|\dd y\right)^{1/2} \left(\sup_y\int|K(x,y)|\dd x\right)^{1/2}.
			\label{eq:schur-test}
		\end{equation}
	\end{lemma}
	
	For the following standard bilinear estimate, see the proof of~\cite[Lemma~5.3]{IonescuPausader2014}.
	
	\begin{lemma}
		\label{lem:bilinear-kernel}
		Let $\fm\in\mathcal S^\infty$ and $1\leq p,q,r\leq\infty$ with $1/p+1/q=1/r$. Then
		\begin{equation}
			\bigl\|\mathcal B_{\fm}[F_1,F_2]\bigr\|_{L^r}\lesssim\norm{\fm}{\mathcal S^\infty}\norm{F_1}{L^p}\norm{F_2}{L^q}.
			\label{eq:bilinear-kernel-bound}
		\end{equation}
	\end{lemma}
	
	For a related bilinear $L^2$ estimate, see~\cite[Proposition~2.6(2)]{Deng2018}.
	
	\begin{lemma}
		\label{lem:bilinear-L2}
		Let $\fm(\xi,\eta)$ be a measurable symbol and let $F_1,F_2\in L^2(\RR^3)$.
		
		\textup{(i)} If either of the bounds
		\[
		\sup_\xi\int_{\RR^3}|\fm(\xi,\eta)|^2\dd\eta\lesssim1 \quad\text{or}\quad \sup_\eta\int_{\RR^3}|\fm(\xi,\eta)|^2\dd\xi\lesssim1
		\]
		holds, then
		\[
		\|\mathcal B_{\fm}[F_1,F_2]\|_{L^2} \lesssim\|F_1\|_{L^2}\|F_2\|_{L^2}.
		\]
		
		\textup{(ii)} Suppose that $\widehat F_i$ is supported where $\abs\zeta\approx2^{k_i}$ for $i=1,2$ and that $\fm$ is bounded and supported where $\abs\xi\approx2^k$, $\abs{\xi-\eta}\approx2^{k_1}$, and $\abs\eta\approx2^{k_2}$.  Then
		\begin{equation}
			\norm{\mathcal B_{\fm}[F_1,F_2]}{L^2} \lesssim 2^{\frac32\min(k,k_1,k_2)} \norm{\fm}{L^\infty} \norm{F_1}{L^2}\norm{F_2}{L^2}.
			\label{eq:fourier-volume}
		\end{equation}
	\end{lemma}
	
	\begin{proof}
		Part (i) follows from Cauchy--Schwarz and Plancherel, using duality for the second bound. Part (ii) follows from (i) and the support assumptions.
	\end{proof}
	
	\begin{lemma}
		\label{lem:bilinear-output-bernstein}
		Let $\fm\in\mathcal S^\infty$ be supported where $|\xi|\approx 2^k$. For $t'\in\RR$, $\mu,\nu=\pm$, $F,G\in L^2$, and $2\leq p,q\leq\infty$ with $1/p+1/q\geq1/2$, we have
		\begin{equation}
			\|\mathcal B_{e^{it'\Phi_{\mu\nu}}\fm}[F,G]\|_{L^2}
			\lesssim 2^{3k(1/p+1/q-1/2)}\|\fm\|_{\mathcal S^\infty}
			\|e^{-\mu it'H}F\|_{L^p}\|e^{-\nu it'H}G\|_{L^q}.
			\label{eq:bilinear-output-bernstein}
		\end{equation}
	\end{lemma}
	
	\begin{proof}
		By unitarity of $e^{it'H}$ on $L^2$, the left-hand side of \eqref{eq:bilinear-output-bernstein} equals
		\[
		\|\mathcal B_{\fm}[e^{-\mu it'H}F,e^{-\nu it'H}G]\|_{L^2}.
		\]
		We apply Bernstein's inequality on $|\xi|\approx2^k$ and then \eqref{eq:bilinear-kernel-bound} with $1/r=1/p+1/q$.
	\end{proof}
	
	To apply \eqref{eq:bilinear-output-bernstein} with a modulation cutoff $\chi\in\mathcal S(\RR)$, we follow the proof of~\cite[Lemma~7.4]{DengIonescuPausaderPusateri2017} and use Fourier inversion to write
	\begin{equation}
		\chi(2^{-l}\Phi_{\mu\nu})e^{is\Phi_{\mu\nu}}=\int_{\RR}\widehat\chi(\rho)e^{i(s+2^{-l}\rho)\Phi_{\mu\nu}}\dd\rho.
		\label{eq:scalar-modulation-average-identity}
	\end{equation}
	
	\subsection{Linear estimates}
	\label{subsec:linear-decay}
	
	For the profile estimates in this subsection, fix $f\in L^2(\RR^3)$ and assume
	\begin{equation}
		\|f\|_{Z_1}\leq1.
		\label{eq:bootstrap}
	\end{equation}
	By \eqref{eq:Z-norm} and \eqref{eq:bootstrap-assumption}, we have $\|\partial^\alpha f^\pm(s)\|_{Z_1}\leq\varepsilon_1$ for $|\alpha|\leq N_1$ and $0\leq s\leq T$. For $(k,j)\in\mathcal J$ and $0\leq n\leq j+1$, write
	\begin{equation}
		f_{j,k,n}:=A_n^{(j)}f_{j,k} =P_{[k-2,k+2]}A_n^{(j)}Q_{jk}f, \qquad f_{j,k}=\sum_{n=0}^{j+1}f_{j,k,n}.
		\label{eq:reprojected-distance-atom}
	\end{equation}
	
	Define the finite set
	\[
	\mathcal K_{\mathrm O} :=\{k:\operatorname{supp}\varphi_{[k-4,k+4]} \cap\operatorname{supp}A_{\geq1}\neq\varnothing\}.
	\]
	For every $k\in\mathcal K_{\mathrm O}$, the medium-frequency cutoff in \eqref{eq:fixed-low-high-split} equals one on $\operatorname{supp}\varphi_{[k-4,k+4]}$.
	
	\begin{lemma}
		\label{lem:atomic-bounds}
		Assume \eqref{eq:bootstrap}. For $(k,j)\in\mathcal J$ and $0\leq n\leq j+1$, we have
		\begin{equation}
			\|f_{j,k,n}\|_{L^2} \lesssim 2^{-2k_++(1/2-\delta)k_-}2^{-(1+\delta)j+2\delta n}.
			\label{eq:distance-atom-L2}
		\end{equation}
		For $k\in\mathcal K_{\mathrm O}$, $2\leq p\leq\infty$, and $t'\in\RR$, we have
		\begin{equation}
			\|e^{-i t'H}f_{j,k,n}\|_{L^p} \lesssim_p 2^{-2k_++(1/2-\delta)k_-}2^{-(1+\delta)j} 2^{-(1/2-1/p-2\delta)n}.
			\label{eq:distance-atom-Lp}
		\end{equation}
		The dyadic $L^2$ bound is
		\begin{equation}
			\|P_kf\|_{L^2}\lesssim \mathfrak{a}_{k}, \qquad \mathfrak{a}_{k}=2^{3k_-/2}2^{-2k_+}.
			\label{eq:dyadic-L2}
		\end{equation}
		For every integer $q\geq0$,
		\begin{equation}
			\begin{split}
				&\|Q_{jk}f\|_{L^2} +2^{-qj}\left(\|\nabla_\xi^q\widehat{Q_{jk}f}\|_{L^2} +\|\nabla_\xi^q\widehat f_{j,k}\|_{L^2}\right) \lesssim_{q}2^{-2k_++(1/2-\delta)k_-}
				\begin{cases}
					2^{-(1+\delta)j},&k\notin\mathcal K_{\mathrm O},\\
					2^{-(1-\delta)j},&k\in\mathcal K_{\mathrm O}.
				\end{cases}
			\end{split}
			\label{eq:atom-moments}
		\end{equation}
		For every $(k,j)\in\mathcal J$ and integer $q\geq0$,
		\begin{equation}
			\|\nabla_\xi^q\widehat{A_{\leq0}f_{j,k}}\|_{L^2} \lesssim_{q} 2^{-2k_++(1/2-\delta)k_-}2^{qj-(1+\delta)j}.
			\label{eq:FG-atom-moments}
		\end{equation}
		The same bound holds with $\chi(D)$ in place of $A_{\leq0}$ when $\chi$ is smooth and supported in a compact annulus disjoint from $\operatorname{supp}A_{\geq1}$. The constant may then depend on $\chi$. For every $(k,j)\in\mathcal J$, we also have
		\begin{equation}
			\|\widehat f_{j,k}\|_{L^{3/2}} \lesssim 2^{-2k_++(1/2-\delta)k_-} 2^{k/2}2^{-(1+\delta)j}.
			\label{eq:atom-fourier-three-halves}
		\end{equation}
		For $k\notin\mathcal K_{\mathrm O}$, we also have
		\[
		\|f_{j,k}\|_{L^1} \lesssim 2^{-2k_++(1/2-\delta)k_-}2^{(1/2-\delta)j}.
		\]
	\end{lemma}
	
	\begin{proof}
		\eqref{eq:distance-atom-L2} follows from \eqref{eq:reprojected-distance-atom} and the $Z_1$ bound. For $k\in\mathcal K_{\mathrm O}$, the Fourier support of $f_{j,k,n}$ has volume $O(2^{-n})$, so \eqref{eq:distance-atom-Lp} follows from Hausdorff--Young, H\"older, and \eqref{eq:distance-atom-L2}.
		
		We prove \eqref{eq:dyadic-L2} and \eqref{eq:atom-moments} first for $k\in\mathcal K_{\mathrm O}$. Summing the $Z_1$ bounds over $0\leq n\leq j+1$, we obtain
		\[
		\|Q_{jk}f\|_{L^2} \lesssim 2^{-2k_++(1/2-\delta)k_-}2^{-(1+\delta)j} \sum_{n=0}^{j+1}2^{2\delta n} \lesssim 2^{-2k_++(1/2-\delta)k_-}2^{-(1-\delta)j}.
		\]
		By \eqref{eq:reprojected-atom-bounds}, this proves \eqref{eq:atom-moments} for $k\in\mathcal K_{\mathrm O}$. Since $\mathfrak a_k\approx1$ on the finite set $\mathcal K_{\mathrm O}$, summing over $j\geq(-k)_+$ proves \eqref{eq:dyadic-L2} in this case.
		
		We next prove \eqref{eq:dyadic-L2} and \eqref{eq:atom-moments} for $k\notin\mathcal K_{\mathrm O}$. Since $f_{j,k}=f_{j,k,0}$, summing \eqref{eq:distance-atom-L2} with $n=0$ over $j\geq(-k)_+$ proves \eqref{eq:dyadic-L2}. To prove \eqref{eq:atom-moments}, we apply Schur's test~\eqref{eq:schur-test}. Since the frequency supports of $P_k$ and $A_{\geq1}$ are separated by $\gtrsim2^{k_+}$, for every $M\geq1$, we obtain
		\[
		\|A_{\geq1}Q_{jk}f\|_{L^2} \lesssim_M(1+2^{j+k_+})^{-M}\|P_kf\|_{L^2}.
		\]
		Taking $M=2$ and using the $Z_1$ bound and \eqref{eq:dyadic-L2}, we get
		\[
		\begin{aligned}
			\|Q_{jk}f\|_{L^2} &\leq \|A_0^{(j)}Q_{jk}f\|_{L^2}+\|A_{\geq1}Q_{jk}f\|_{L^2}\\
			&\lesssim 2^{-2k_++(1/2-\delta)k_-}\bigl(2^{-(1+\delta)j}+2^{-2j}\bigr) \lesssim 2^{-2k_++(1/2-\delta)k_-}2^{-(1+\delta)j}.
		\end{aligned}
		\]
		The derivative bounds follow from \eqref{eq:reprojected-atom-bounds}.
		
		To prove \eqref{eq:FG-atom-moments}, first suppose $k\in\mathcal K_{\mathrm O}$. The $Z_1$ bound implies
		\[
		\|A_{\leq0}f_{j,k}\|_{L^2}\lesssim\|A_0^{(j)}Q_{jk}f\|_{L^2}\lesssim2^{-(1+\delta)j}.
		\]
		The multiplier $A_{\leq0}P_{[k-2,k+2]}$ has a Schwartz kernel, and $Q_{jk}f$ is supported in $|x|\lesssim2^j$. Splitting at $|x|=C2^j$ and applying \eqref{eq:schur-test} outside this ball, we obtain, for $M>2\delta$,
		\[
		\||x|^qA_{\leq0}f_{j,k}\|_{L^2} \lesssim_{q,M}2^{qj}\|A_{\leq0}f_{j,k}\|_{L^2}+2^{(q-M)j}\|Q_{jk}f\|_{L^2} \lesssim_{q,M}2^{qj-(1+\delta)j}.
		\]
		Plancherel proves \eqref{eq:FG-atom-moments}. For $k\notin\mathcal K_{\mathrm O}$, $A_{\leq0}f_{j,k}=f_{j,k}$, so the estimate follows from \eqref{eq:atom-moments}. The assertion for $\chi(D)$ follows from $\chi(D)f_{j,k}=\chi(D)A_{\leq0}f_{j,k}$ and the product rule in $\xi$.
		
		For $k\notin\mathcal K_{\mathrm O}$, \eqref{eq:atom-fourier-three-halves} follows from \eqref{eq:atom-moments} and H\"older on the Fourier support. For $k\in\mathcal K_{\mathrm O}$, we apply H\"older to each $\widehat f_{j,k,n}$ and sum \eqref{eq:distance-atom-L2} in $n$, using $1/6-2\delta>0$.
		
		For $k\notin\mathcal K_{\mathrm O}$, weighted Cauchy--Schwarz and \eqref{eq:atom-moments} with $q=0,2$ imply
		\[
		\|f_{j,k}\|_{L^1} \lesssim2^{3j/2}\|(1+2^{-j}|x|)^2f_{j,k}\|_{L^2} \lesssim 2^{-2k_++(1/2-\delta)k_-}2^{(1/2-\delta)j}.\qedhere
		\]
	\end{proof}
	
	\begin{lemma}
		\label{lem:distance-weighted-localization}
		For $(k,j)\in\mathcal J$, suppose $\bigl(\bigl|\abs\xi-2^{3/4}\bigr|+2^{-j}\bigr)^{2\delta}h(\xi)\in L^2_\xi$.  Then
		\begin{equation}
			\sup_{0\leq n\leq j+1}2^{-2\delta n} \|A_n^{(j)}Q_{jk}\mathcal F^{-1}h\|_{L^2} \lesssim \|\bigl(\bigl|\abs\xi-2^{3/4}\bigr|+2^{-j}\bigr)^{2\delta}h(\xi)\|_{L^2_\xi}.
			\label{eq:weighted-convolution}
		\end{equation}
		Let $D\geq0$ and suppose that $h\in L^2_\xi$ is supported where $\bigl||\xi|-2^{3/4}\bigr|\leq D$. Then
		\begin{equation}
			\|Q_{jk}\mathcal F^{-1}h\|_{B_j} \lesssim 2^{(1+\delta)j}(D+2^{-j})^{2\delta}\|h\|_{L^2_\xi}.
			\label{eq:shell-output-L2}
		\end{equation}
	\end{lemma}
	
	\begin{proof}
		Put $w_j(\xi)=\bigl(\bigl|\abs\xi-2^{3/4}\bigr|+2^{-j}\bigr)^{2\delta}$. Since $\bigl|\abs\xi-2^{3/4}\bigr|$ is Lipschitz, we have
		\[
		w_j(\xi)\lesssim  w_j(\zeta)(1+2^j|\xi-\zeta|)^{2\delta}.
		\]
		Since $Q_{jk}=\widetilde\varphi_j^{(k)}P_k$, the decay of $\mathcal F\widetilde\varphi_j^{(k)}$ and Young's inequality imply
		\[
		\|w_j\mathcal F\{Q_{jk}\mathcal F^{-1}h\}\|_{L^2} \lesssim \|w_jh\|_{L^2}.
		\]
		On the support of the multiplier $A_n^{(j)}$, we have $2^{-2\delta n}\lesssim_\delta w_j(\xi)$ for $0\leq n\leq j+1$. For $n=j+1$, this follows from $w_j(\xi)\geq2^{-2\delta j}$. Plancherel and the preceding estimate now give \eqref{eq:weighted-convolution}.
		
		On $\operatorname{supp}h$, $w_j(\xi)\leq(D+2^{-j})^{2\delta}$, so \eqref{eq:distance-Bj} and \eqref{eq:weighted-convolution} imply \eqref{eq:shell-output-L2}.
	\end{proof}
	
	The estimates below follow from~\cite[Theorem~1(a),(b)]{GuoPengWang2008} and interpolation.
	
	\begin{lemma}
		\label{lem:dyadic-dispersive-estimates}
		Let $k\in\mathbb Z$ and $t\in\RR$.  For any $g$, the linear flow satisfies
		\begin{equation}
			\|e^{-i tH}P_kg\|_{L^\infty} \lesssim 2^{3k}\left(1+\abs t\frac{2^{4k}}{1+2^{2k}}\right)^{-3/2} \|P_kg\|_{L^1}.
			\label{eq:dyadic-L1-Linfty}
		\end{equation}
		Moreover, for $2\leq p\leq\infty$,
		\begin{equation}
			\|e^{-i tH}P_kg\|_{L^p} \lesssim_p 2^{(3-6/p)k} \left(1+\abs t\frac{2^{4k}}{1+2^{2k}}\right)^{-3/2+3/p} \|P_kg\|_{L^{p'}}.
			\label{eq:dyadic-Lp}
		\end{equation}
	\end{lemma}
	
	For $t\in\RR$, set $z(t)=e^{-i tH}f$. The support of $A_{\geq1}$ lies in the medium-frequency region, so we use the decomposition
	\[
	z=z^{\mathrm{lo}}+A_{\geq1}z^{\mathrm{med}} +A_{\leq0}z^{\mathrm{med}}+z^{\mathrm{hi}}.
	\]
	The weaker spatial weight occurs only in $A_{\geq1}z^{\mathrm{med}}$.
	
	\begin{proposition}
		\label{prop:linear-decay}
		Assume \eqref{eq:bootstrap}. For $t\geq0$, the linear flow $z(t)=e^{-itH}f$ satisfies the following.
		
		\textup{(i)} Let $2\leq p\leq6$ and set $a_p:=3/2-3/p$. Then, for every $k\in\mathbb Z$, we have
		\begin{equation}
			\sum_{j\geq(-k)_+}\|e^{-i tH}f_{j,k}\|_{L^p} \lesssim_{p}
			\begin{cases}
				2^{(3-3/p)k}(1+t2^{4k})^{-a_p}, &k\leq0,\ k\notin\mathcal K_{\mathrm O},\\
				2^{(1-6/p)k}(1+t2^{2k})^{-a_p}, &k>0,\ k\notin\mathcal K_{\mathrm O},\\
				\langle t\rangle^{-a_p},&k\in\mathcal K_{\mathrm O},\quad 2\leq p<6/(1+2\delta),\\
				\langle t\rangle^{-a_p+\delta(3-12/p)},&k\in\mathcal K_{\mathrm O},\quad 6/(1+2\delta)\leq p\leq6.
			\end{cases}
			\label{eq:profile-Lp}
		\end{equation}
		The $L^\infty$ estimate is
		\begin{equation}
			\sum_{j\geq(-k)_+}\|e^{-i tH}f_{j,k}\|_{L^\infty} \lesssim
			\begin{cases}
				2^{3k}(1+t2^{4k})^{-1-\delta},&k\leq0,\\[1mm]
				\min\{2^{-k/2},\, 2^{(1/2+\delta)k}(1+t2^{2k})^{-1-\delta}\},&k>0.
			\end{cases}
			\label{eq:dyadic-Linfty}
		\end{equation}
		
		\textup{(ii)} For $2\leq p\leq6$, we have
		\begin{equation}
			\begin{aligned}
				&\sum_{(k,j)\in\mathcal J}\|e^{-itH}(f_{j,k})^{\mathrm{lo}}\|_{L^p} \lesssim_p \langle t\rangle^{-\min\{a_p,\,3/4-3/(4p)\}}\bigl(1+\mathbf1_{\{p=3\}}\log\langle t\rangle\bigr),\\
				&\sum_{(k,j)\in\mathcal J}\|A_{\geq1}e^{-itH}(f_{j,k})^{\mathrm{med}}\|_{L^p}\lesssim_p \langle t\rangle^{-a_p+\delta(3-12/p)_+},\\
				&\sum_{(k,j)\in\mathcal J}\Bigl[\|A_{\leq0}e^{-itH}(f_{j,k})^{\mathrm{med}}\|_{L^p} +\|e^{-itH}(f_{j,k})^{\mathrm{hi}}\|_{L^p}\Bigr]\lesssim_p \langle t\rangle^{-a_p}.
			\end{aligned}
			\label{eq:sector-decay}
		\end{equation}
		The $L^\infty$ bounds are
		\begin{equation}
			\begin{aligned}
				&\sum_{(k,j)\in\mathcal J}\|e^{-itH}(f_{j,k})^{\mathrm{lo}}\|_{L^\infty}\lesssim \langle t\rangle^{-3/4},\\
				&\sum_{(k,j)\in\mathcal J}\Bigl(\|e^{-itH}(f_{j,k})^{\mathrm{med}}\|_{L^\infty} +\|e^{-itH}(f_{j,k})^{\mathrm{hi}}\|_{L^\infty}\Bigr)\lesssim \langle t\rangle^{-1-\delta}.
			\end{aligned}
			\label{eq:sector-decay-Linfty}
		\end{equation}
		
		\textup{(iii)} For the low-frequency part, we have
		\[
		\|\nabla z^{\mathrm{lo}}(t)\|_{L^\infty} \lesssim\sum_{k\leq k_{\mathrm{lo}}+10}2^k\sum_{j\geq(-k)_+}\|e^{-itH}f_{j,k}\|_{L^\infty} \lesssim\langle t\rangle^{-1}.
		\]
	\end{proposition}
	
	\begin{proof}
		We first prove \textup{(i)} for $k\notin\mathcal K_{\mathrm O}$. By Bernstein's inequality and Lemmas~\ref{lem:atomic-bounds} and~\ref{lem:dyadic-dispersive-estimates}, we obtain
		\begin{equation}
			\|e^{-i tH}f_{j,k}\|_{L^\infty} \lesssim 2^{-2k_++(1/2-\delta)k_-} \min\left\{2^{3k/2-(1+\delta)j},\, 2^{3k}\left(1+t\frac{2^{4k}}{1+2^{2k}}\right)^{-3/2} 2^{(1/2-\delta)j}\right\}.
			\label{eq:atom-Linfty}
		\end{equation}
		For the time-dependent bounds in \eqref{eq:dyadic-Linfty}, we sum \eqref{eq:atom-Linfty} over $j$, splitting at $2^j\approx2^{-k}(1+t\tfrac{2^{4k}}{1+2^{2k}})$. For $k>0$, summing the Bernstein bound alone gives $2^{-k/2}$.
		
		For $2\leq p\leq6$, we interpolate \eqref{eq:atom-moments} with the dispersive bound in \eqref{eq:atom-Linfty} to obtain
		\begin{equation}
			\|e^{-i tH}f_{j,k}\|_{L^p} \lesssim_{p}2^{-2k_++(1/2-\delta)k_-}2^{(3-6/p)k} \left(1+t\frac{2^{4k}}{1+2^{2k}}\right)^{-a_p}2^{-(3/p-1/2+\delta)j}.
			\label{eq:atom-Lp}
		\end{equation}
		Since $3/p-1/2+\delta\geq\delta$, summing \eqref{eq:atom-Lp} over $j\geq(-k)_+$ gives
		\[
		\sum_j\|e^{-itH}f_{j,k}\|_{L^p} \lesssim_p \left(1+t\frac{2^{4k}}{1+2^{2k}}\right)^{-a_p}
		\begin{cases}
			2^{(3-3/p)k},&k\leq0,\\
			2^{(1-6/p)k},&k>0.
		\end{cases}
		\]
		This proves \eqref{eq:profile-Lp} for $k\notin\mathcal K_{\mathrm O}$.
		
		To finish \textup{(i)}, suppose $k\in\mathcal K_{\mathrm O}$. By H\"older and \eqref{eq:atom-moments}, we get $\|Q_{jk}f\|_{L^{p'}}\lesssim 2^{(1/2+\delta-3/p)j}$ for $2\leq p\leq\infty$. Then \eqref{eq:dyadic-Lp} implies
		\[
		\|e^{-i tH}f_{j,k}\|_{L^p} \lesssim_{p}\langle t\rangle^{-3/2+3/p} 2^{-(3/p-1/2-\delta)j}.
		\]
		For $2\leq p<6/(1+2\delta)$, we have $3/p-1/2-\delta>0$. Summing in $j$, we obtain the bound $\lesssim_p\langle t\rangle^{-a_p}$ in \eqref{eq:profile-Lp}.
		
		For $p=6$, summing \eqref{eq:distance-atom-Lp} over $0\leq n\leq j+1$, we get $\|e^{-itH}f_{j,k}\|_{L^6}\lesssim2^{-(1+\delta)j}$. Combining this with the dispersive bound above, we have
		\[
		\sum_j\|e^{-itH}f_{j,k}\|_{L^6}
		\lesssim\langle t\rangle^{-1}\sum_{2^j\leq\langle t\rangle}2^{\delta j}
		+\sum_{2^j>\langle t\rangle}2^{-(1+\delta)j}
		\lesssim\langle t\rangle^{-1+\delta}.
		\]
		For $6/(1+2\delta)\leq p\leq6$, we interpolate between the $L^4$ and $L^6$ bounds for each atom and sum in $j$ by H\"older to obtain the last line of \eqref{eq:profile-Lp}.
		
		To prove \eqref{eq:dyadic-Linfty} for $k\in\mathcal K_{\mathrm O}$, we sum in $j$ before summing in $n$. We first claim that for $0\leq n\leq j+1$,
		\[
		\|f_{j,k,n}\|_{L^1}\lesssim 2^{(1/2-\delta)j+(7\delta/2)n}.
		\]
		On $|x|\leq C2^{j+\delta n}$, this follows from Cauchy--Schwarz and \eqref{eq:distance-atom-L2}. For $|x|>C2^{j+\delta n}$, we use \eqref{eq:reprojected-distance-atom}. Each derivative of the symbol of $A_n^{(j)}P_{[k-2,k+2]}$ costs at most $C2^n$, even when $n=j+1$. Integrating by parts $M$ times, we bound the kernel by $C_M2^{Mn}|x|^{-M}$. Since $Q_{jk}f$ is supported in $|x|\lesssim2^j$, for $C$ sufficiently large and $M\geq5/\delta$ we obtain
		\[
		\|\mathbf1_{\{|x|>C2^{j+\delta n}\}}f_{j,k,n}\|_{L^1}
		\lesssim_M 2^{3(j+\delta n)-M(j-(1-\delta)n)}\|Q_{jk}f\|_{L^1}
		\lesssim_M 2^{-j}2^{(1/2+\delta)j}.
		\]
		In the last inequality, we used $j-(1-\delta)n\geq\delta j-1$ and \eqref{eq:atom-moments}. This proves the claim.
		
		By \eqref{eq:distance-atom-Lp} and \eqref{eq:dyadic-L1-Linfty}, we now have
		\[
		\|e^{-itH}f_{j,k,n}\|_{L^\infty}
		\lesssim\min\big\{2^{-(1+\delta)j-(1/2-2\delta)n},\,
		\langle t\rangle^{-3/2}2^{(1/2-\delta)j+(7\delta/2)n}\big\}.
		\]
		For fixed $n$, we split the sum over $j$ at $2^j\approx\langle t\rangle 2^{-(1/3+\delta)n}$ and obtain
		\[
		\sum_{j\geq\max(-k,0,n-1)}\|e^{-itH}f_{j,k,n}\|_{L^\infty}
		\lesssim\langle t\rangle^{-1-\delta}2^{(-1/6+10\delta/3+\delta^2)n}.
		\]
		Summing over $n\geq0$, we obtain \eqref{eq:dyadic-Linfty} for $k\in\mathcal K_{\mathrm O}$.
		
		For \textup{(ii)} and \textup{(iii)}, we sum over $k$. For $0\leq t\leq1$ and $2\leq p\leq\infty$, we apply Bernstein and sum \eqref{eq:atom-moments} with $q=0$ to obtain
		\[
		\sum_{k,j}\|e^{-itH}f_{j,k}\|_{L^p} \lesssim_p\sum_k 2^{(3/2-3/p)k}\mathfrak a_k\lesssim_p1.
		\]
		The four cutoffs in \textup{(ii)} are bounded on $L^p$ for $2\leq p\leq\infty$. Applying them to the preceding estimate proves \textup{(ii)} for $0\leq t\leq1$. For \textup{(iii)}, we use Bernstein and \eqref{eq:dyadic-Linfty} to bound the low-frequency sum by $C\sum_{k\leq0}2^{4k}\lesssim1$.
		
		It remains to consider $t\geq1$. For $2\leq p\leq6$, \eqref{eq:profile-Lp} gives
		\[
		\sum_{k\leq k_{\mathrm{lo}}+10}\sum_j\|e^{-itH}f_{j,k}\|_{L^p} \lesssim_p\sum_{2^k\leq t^{-1/4}}2^{(3-3/p)k} +t^{-a_p}\sum_{t^{-1/4}<2^k\leq1}2^{(9/p-3)k}.
		\]
		Summing in $k$ proves the low-frequency bound in \eqref{eq:sector-decay}, with a logarithmic loss at $p=3$. For $p=\infty$, \eqref{eq:dyadic-Linfty} gives
		\[
		\sum_{(k,j)\in\mathcal J}\|e^{-itH}(f_{j,k})^{\mathrm{lo}}\|_{L^\infty} \lesssim\sum_{2^k\leq t^{-1/4}}2^{3k} +t^{-1-\delta}\sum_{2^k>t^{-1/4}}2^{-(1+4\delta)k} \lesssim t^{-3/4}.
		\]
		
		For the third line of \eqref{eq:sector-decay}, we first consider $A_{\leq0}z^{\mathrm{med}}$. By \eqref{eq:FG-atom-moments} and weighted Cauchy--Schwarz, the proof of \eqref{eq:atom-Lp} applies to $A_{\leq0}f_{j,k}$. Summing over the finitely many medium frequencies, we obtain
		\[
		\sum_{(k,j)\in\mathcal J}\big\|A_{\leq0}e^{-itH}(f_{j,k})^{\mathrm{med}}\big\|_{L^p}
		\lesssim_p t^{-a_p}\sum_{j\geq0}2^{-(3/p-1/2+\delta)j}\lesssim_p t^{-a_p}.
		\]
		
		For $z^{\mathrm{hi}}$, only the indices $k>0$ with $k\notin\mathcal K_{\mathrm O}$ contribute. By \eqref{eq:profile-Lp} and $1-6/p-2a_p=-2$, we have
		\[
		\sum_{(k,j)\in\mathcal J}\|e^{-itH}(f_{j,k})^{\mathrm{hi}}\|_{L^p} \lesssim_p t^{-a_p}\sum_{k>0}2^{-2k}\lesssim t^{-a_p}.
		\]
		Since $A_{\geq1}f_{j,k}=0$ for $k\notin\mathcal K_{\mathrm O}$ and the kernel of $A_{\geq1}$ is in $L^1$, summing \eqref{eq:profile-Lp} over the finite set $\mathcal K_{\mathrm O}$ proves the $A_{\geq1}$ estimate in \eqref{eq:sector-decay}. For the medium and high components, summing \eqref{eq:dyadic-Linfty} over $k$ proves the second bound in \eqref{eq:sector-decay-Linfty}.
		
		For \textup{(iii)}, we use Bernstein and \eqref{eq:dyadic-Linfty} to obtain
		\[
		\sum_{k\leq k_{\mathrm{lo}}+10}2^{4k}(1+t2^{4k})^{-1-\delta} \lesssim\sum_{2^k\leq t^{-1/4}}2^{4k}+t^{-1-\delta}\sum_{t^{-1/4}<2^k\leq1}2^{-4\delta k} \lesssim t^{-1}.\qedhere
		\]
	\end{proof}
	
	We collect some consequences of Lemma~\ref{lem:atomic-bounds} and Proposition~\ref{prop:linear-decay}.
	
	\begin{corollary}
		\label{cor:summed-atom-bounds}
		Assume \eqref{eq:bootstrap}.
		
		\textup{(i)} For $t'\geq0$ and $(k,j)\in\mathcal J$,
		\begin{equation}
			\|e^{-i t'H}f_{j,k}\|_{L^{24/11}} \lesssim 2^{-15k_+/8+(5/8-\delta)k_--(1+\delta)j}.
			\label{eq:large-J-strong-Lp}
		\end{equation}
		We also have
		\begin{equation}
			\sum_j\|f_{j,k}\|_{L^2}\lesssim\mathfrak a_k,\qquad k\in\mathbb Z.
			\label{eq:summed-atom-bounds}
		\end{equation}
		
		\textup{(ii)} Let $m\geq0$ and $t'\approx2^m$. For $k\in\mathbb Z$,
		\begin{equation}
			\sum_{j} \|e^{-i t'H}f_{j,k}\|_{L^{24}} \lesssim 2^{-(9/8+3\delta)k_--(13/8+3\delta/4)k_+-(1+\delta/2)m},
			\label{eq:large-J-summed-L24}
		\end{equation}
		and
		\begin{equation}
			\sum_{j}\|e^{-i t'H}f_{j,k}\|_{L^\infty} \lesssim \mathcal D_\infty(m,k):=
			\begin{cases}
				2^{3k}(1+2^{m+4k})^{-1-\delta},&k\leq0,\\
				2^{-(1+\delta)m-(3/2+\delta)k},&k>0.
			\end{cases}
			\label{eq:direct-Linfty-envelope}
		\end{equation}
		In particular,
		\[
		\sum_{k>k_{\mathrm{lo}}}2^{k_+}\sum_{j\geq(-k)_+}\|e^{-it'H}f_{j,k}\|_{L^\infty} \lesssim_{k_{\mathrm{lo}}} 2^{-(1+\delta)m}.
		\]
	\end{corollary}
	
	\begin{proof}
		The $L^2$ bound in \eqref{eq:summed-atom-bounds} follows by summing \eqref{eq:atom-moments} with $q=0$ over $j$. When $k\notin\mathcal K_{\mathrm O}$, \eqref{eq:large-J-strong-Lp} follows from Bernstein and \eqref{eq:atom-moments}. For $k\in\mathcal K_{\mathrm O}$, we sum \eqref{eq:distance-atom-Lp} with $p=24/11$, using $1/24-2\delta>0$ and $2^k\approx1$. Interpolating each atom between $L^6$ and $L^\infty$ and applying H\"older in $j$, we obtain \eqref{eq:large-J-summed-L24}. By \eqref{eq:profile-Lp} with $p=6$ and \eqref{eq:dyadic-Linfty}, the decay exponent is $1+3\delta/4$ for $k\notin\mathcal K_{\mathrm O}$ and $(1-\delta)/4+3(1+\delta)/4=1+\delta/2$ for $k\in\mathcal K_{\mathrm O}$.
		
		The $L^\infty$ bound \eqref{eq:direct-Linfty-envelope} follows from \eqref{eq:dyadic-Linfty} since $t'\approx2^m$. For the final sum,
		\[
		\sum_{k>k_{\mathrm{lo}}}2^{k_+}\mathcal D_\infty(m,k) \lesssim 2^{-(1+\delta)m}\left(\sum_{k_{\mathrm{lo}}<k\leq0}2^{-(1+4\delta)k} +\sum_{k>0}2^{-(1/2+\delta)k}\right) \lesssim_{k_{\mathrm{lo}}}2^{-(1+\delta)m}.\qedhere
		\]
	\end{proof}
	
	\section{Energy estimates}
	\label{sec:energy}
	
	In this section, we establish a high-order energy estimate under the bootstrap assumption \eqref{eq:bootstrap-assumption}. The conserved Hamiltonian in the Madelung variables $(a,u)$ is
	\[
	\frac14\int_{\RR^3}(1+a)\bigl(|u|^2+|\nabla\log(1+a)|^2\bigr)\dd x +\frac12\norm{|\nabla|^{-1}a}{L^2}^2.
	\]
	For the high-order energy estimate, we use
	\[
	\mathfrak u:=\operatorname{Im}z+i|\nabla|\log(1+a),\qquad R\mathfrak u=u+i\nabla\log(1+a).
	\]
	The second identity follows from \eqref{eq:condensate-physical-recovery}. Dividing the continuity equation in \eqref{eq:condensate-madelung-system} by $1+a$, we get
	\[
	\partial_t\log(1+a)+u\cdot\nabla\log(1+a)=-\operatorname{div}u.
	\]
	We apply $i\nabla$ to this equation and add the result to the velocity equation. Using $\nabla\times u=0$ and
	\[
	\frac{\Delta a}{1+a}-\frac{|\nabla a|^2}{2(1+a)^2}
	=\Delta\log(1+a)+\frac12|\nabla\log(1+a)|^2,
	\]
	we obtain
	\begin{equation}
		(\partial_t+i\Delta)R\mathfrak u+(R\mathfrak u\cdot\nabla)R\mathfrak u=-2\nabla\phi,\qquad -\Delta\phi=a.
		\label{eq:condensate-energy-system}
	\end{equation}
	Following~\cite{BenzoniGavageDanchinDescombes2007,Song2025a}, we use the weight $1+a$ and define
	\begin{equation}
		\mathcal E_{N_0}(a,u):=\frac12\sum_{|\alpha|\leq N_0}\int_{\RR^3}(1+a)|\partial^\alpha R\mathfrak u|^2\dd x
		+\sum_{|\alpha|\leq N_0}\big\||\nabla|^{-1}\partial^\alpha a\big\|_{L^2}^2.
		\label{eq:condensate-sobolev-energy}
	\end{equation}
	The zeroth-order part of \eqref{eq:condensate-sobolev-energy} is twice the conserved Hamiltonian.
	
	\begin{proposition}[High-order energy estimate]
		\label{prop:condensate-sobolev-energy}
		Let $(a,u)$ solve \eqref{eq:condensate-madelung-system} on $[0,T]$ with $\nabla\times u=0$, $\|a(t)\|_{L^\infty}\leq1/2$, and $z\in C([0,T];H^{N_0})$. Then $\mathcal E_{N_0}(t)\approx\|z(t)\|_{H^{N_0}}^2$. Under \eqref{eq:bootstrap-assumption}, we have
		\begin{equation}
			\mathcal E_{N_0}(t)\lesssim\mathcal E_{N_0}(0)\langle t\rangle^{C\varepsilon_1}, \qquad \|z(t)\|_{H^{N_0}}\lesssim\|z(0)\|_{H^{N_0}}\langle t\rangle^{C\varepsilon_1}.
			\label{eq:condensate-sobolev-growth}
		\end{equation}
	\end{proposition}
	
	\begin{proof}
		Since $|a|\leq1/2$, the composition estimate for $y\mapsto\log(1+y)$ and its inverse implies $\|\nabla\log(1+a)\|_{H^{N_0}}\approx\|\nabla a\|_{H^{N_0}}$. By $u=R\operatorname{Im}z$, Plancherel, and $H^2=2+|\nabla|^4$, we obtain
		\[
		\mathcal E_{N_0}\approx\|\operatorname{Im}z\|_{H^{N_0}}^2+\|\nabla a\|_{H^{N_0}}^2+2\||\nabla|^{-1}a\|_{H^{N_0}}^2=\|z\|_{H^{N_0}}^2.
		\]
		
		We first assume that the solution is smooth. Applying $\partial^\alpha$ to \eqref{eq:condensate-energy-system} for $|\alpha|\leq N_0$, we get
		\begin{equation}
			(\partial_t+i\Delta+R\mathfrak u\cdot\nabla)\partial^\alpha R\mathfrak u
			=-2\nabla\partial^\alpha\phi-\sum_{0\ne\beta\leq\alpha}\binom{\alpha}{\beta}
			(\partial^\beta R\mathfrak u\cdot\nabla)\partial^{\alpha-\beta}R\mathfrak u.
			\label{eq:condensate-complex-energy-system}
		\end{equation}
		We test \eqref{eq:condensate-complex-energy-system} against $(1+a)\partial^\alpha R\mathfrak u$ and take real parts. By the continuity equation,
		\[
		\operatorname{Re}\big\langle(\partial_t+u\cdot\nabla)\partial^\alpha R\mathfrak u,(1+a)\partial^\alpha R\mathfrak u\big\rangle
		=\frac12\frac{\dd}{\dd t}\int_{\RR^3}(1+a)|\partial^\alpha R\mathfrak u|^2\dd x.
		\]
		Since $(1+a)\nabla\log(1+a)=\nabla a$, integration by parts gives
		\begin{align*}
			&\operatorname{Re}\big\langle i(\Delta+\nabla\log(1+a)\cdot\nabla)\partial^\alpha R\mathfrak u,(1+a)\partial^\alpha R\mathfrak u\big\rangle\\
			&\quad=\operatorname{Re}\big\langle i\operatorname{div}\big((1+a)\nabla\partial^\alpha R\mathfrak u\big),\partial^\alpha R\mathfrak u\big\rangle
			=\operatorname{Re}\bigg(-i\int_{\RR^3}(1+a)|\nabla\partial^\alpha R\mathfrak u|^2\dd x\bigg)=0.
		\end{align*}
		By $-\Delta\phi=a$ and the continuity equation, we also have
		\begin{equation}
			\frac{\dd}{\dd t}\big\||\nabla|^{-1}\partial^\alpha a\big\|_{L^2}^2
			=2\big\langle\nabla\partial^\alpha\phi,\partial^\alpha\big((1+a)u\big)\big\rangle.
			\label{eq:condensate-coulomb-derivative}
		\end{equation}
		The term with $(1+a)\partial^\alpha u$ in \eqref{eq:condensate-coulomb-derivative} cancels the contribution of $-2\nabla\partial^\alpha\phi$ in \eqref{eq:condensate-complex-energy-system}. Summing over $\alpha$, we obtain
		\begin{equation}
			\begin{aligned}
				\frac{\dd}{\dd t}\mathcal E_{N_0}
				&=-\sum_{\substack{|\alpha|\leq N_0\\0\ne\beta\leq\alpha}}\binom{\alpha}{\beta}
				\operatorname{Re}\big\langle(\partial^\beta R\mathfrak u\cdot\nabla)\partial^{\alpha-\beta}R\mathfrak u,(1+a)\partial^\alpha R\mathfrak u\big\rangle\\
				&\quad+2\sum_{\substack{|\alpha|\leq N_0\\0\ne\beta\leq\alpha}}\binom{\alpha}{\beta}
				\big\langle\nabla\partial^\alpha\phi,\partial^\beta a\,\partial^{\alpha-\beta}u\big\rangle.
			\end{aligned}
			\label{eq:condensate-energy-derivative}
		\end{equation}
		
		By \eqref{eq:condensate-physical-recovery} and rescaling, we get
		\begin{equation}
			\sum_{\substack{|\alpha|\leq N_1\\ k\in\mathbb Z}} \left(2^{2k_+}\|P_k\partial^\alpha a(t)\|_{L^\infty}+2^k\|P_k\partial^\alpha\operatorname{Im}z(t)\|_{L^\infty}\right) \lesssim\sum_{\substack{|\alpha|\leq N_1\\ k\in\mathbb Z}}2^k\|P_k\partial^\alpha z(t)\|_{L^\infty} \lesssim\varepsilon_1\langle t\rangle^{-1}.
			\label{eq:condensate-coefficient-decay}
		\end{equation}
		The last bound follows from Proposition~\ref{prop:linear-decay}\textup{(iii)} and Corollary~\ref{cor:summed-atom-bounds}\textup{(ii)} for $t\geq1$, and from Bernstein and \eqref{eq:bootstrap-assumption} for $0\leq t\leq1$.
		
		For $1\leq|\beta|\leq N_0/2$, choose $j$ with $\beta_j>0$. Using $u=R\operatorname{Im}z$ and $\|RP_k g\|_{L^\infty}\lesssim\|P_k g\|_{L^\infty}$, we obtain by the chain rule and \eqref{eq:condensate-coefficient-decay}
		\[
		\|\partial^\beta R\mathfrak u\|_{L^\infty}+\|\partial^\beta a\|_{L^\infty} \lesssim \sum_k2^k\|P_k\partial^{\beta-e_j}\operatorname{Im}z\|_{L^\infty}+\|a\|_{W^{|\beta|+1,\infty}} \lesssim\varepsilon_1\langle t\rangle^{-1}.
		\]
		In the first pairing in \eqref{eq:condensate-energy-derivative}, we have $1\leq\min\{|\beta|,|\alpha-\beta|+1\}\leq N_0/2$. We put the factor with fewer derivatives in $L^\infty$ and the other in $L^2$. Since $\|(1+a)\partial^\alpha R\mathfrak u\|_{L^2}\lesssim\mathcal E_{N_0}^{1/2}$, the first pairing is bounded by $C\varepsilon_1\langle t\rangle^{-1}\mathcal E_{N_0}$. The same argument applies to the second pairing when $\beta\ne\alpha$, since $\|\nabla\partial^\alpha\phi\|_{L^2}=\||\nabla|^{-1}\partial^\alpha a\|_{L^2}$.
		
		For $\beta=\alpha\ne0$, we use $\partial^\alpha a=-\Delta\partial^\alpha\phi$ and integrate by parts to obtain
		\begin{align*}
			\int_{\RR^3}\partial^\alpha a\,u\cdot\nabla\partial^\alpha\phi\dd x
			&=\int_{\RR^3}\partial_i u_j\,\partial_i\partial^\alpha\phi\,\partial_j\partial^\alpha\phi\dd x
			-\frac12\int_{\RR^3}\operatorname{div}u\,|\nabla\partial^\alpha\phi|^2\dd x.
		\end{align*}
		Thus the integral on the left is bounded in absolute value by
		\[
		C\|\nabla u\|_{L^\infty}\|\nabla\partial^\alpha\phi\|_{L^2}^2
		\lesssim\varepsilon_1\langle t\rangle^{-1}\mathcal E_{N_0}.
		\]
		Integrating \eqref{eq:condensate-energy-derivative} from $0$ to $t$, we obtain
		\begin{equation}
			\mathcal E_{N_0}(t)\lesssim\mathcal E_{N_0}(0)+\varepsilon_1\int_0^t\langle s\rangle^{-1}\mathcal E_{N_0}(s)\dd s.
			\label{eq:condensate-energy-inequality}
		\end{equation}
		
		For $z\in C([0,T];H^{N_0})$, \eqref{eq:condensate-coulomb-derivative} follows from
		\[
		\partial_t|\nabla|^{-1}\partial^\alpha a=-R\cdot\partial^\alpha((1+a)u)\in C([0,T];L^2).
		\]
		Since $\nabla\partial^\alpha\phi\in C([0,T];H^1)$, the integration by parts for $\beta=\alpha\ne0$ is justified.
		
		To justify the integrations by parts in the transport and Laplacian terms, we apply $P_{\leq K}$ to \eqref{eq:condensate-complex-energy-system} and test against $(1+a)P_{\leq K}\partial^\alpha R\mathfrak u$. The cutoff commutes with $\Delta$, so only the transport term introduces a commutator. Since $R_j\mathfrak u\in C([0,T];W^{1,\infty})$ and $\partial^\alpha R\mathfrak u\in C([0,T];L^2)$, Friedrichs' commutator lemma implies that $[P_{\leq K},R_j\mathfrak u]\partial_j\partial^\alpha R\mathfrak u\to 0$ in $L^1([0,T];L^2)$.
		The right-hand side of \eqref{eq:condensate-complex-energy-system} belongs to $C([0,T];L^2)$. Integrating in time and letting $K\to\infty$, we obtain \eqref{eq:condensate-energy-derivative} in integral form and hence \eqref{eq:condensate-energy-inequality}. Gronwall's inequality and the energy equivalence imply \eqref{eq:condensate-sobolev-growth}.
	\end{proof}
	
	\section{Nonlinear setup and the main estimate}
	\label{sec:nonlinear-setup}
	
	We now turn to the $Z$-norm estimate in Proposition~\ref{prop:bootstrap}.
	
	\subsection{Time localization and bilinear operators}
	\label{subsec:quadratic-multipliers}
	
	Let $(a,u)$ solve \eqref{eq:condensate-madelung-system} on $[0,T]$, and let $z$ be the diagonal variable defined by \eqref{eq:condensate-diagonal-variable}. Assume \eqref{eq:bootstrap-assumption} and fix $t\in[0,T]$. For $t<4$, take $q_0=\mathbf1_{[0,t]}$ and $q_m=0$ for $m\geq1$.
	
	For $t\geq4$, let $L=\lfloor\log_2t\rfloor$ and choose $q_0,\ldots,q_{L+1}:\RR\to[0,1]$ such that
	\begin{equation}
		\begin{gathered}
			\sum_{m=0}^{L+1}q_m(s)=\mathbf1_{[0,t]}(s),\qquad \operatorname{supp}q_0\subset[0,2],\qquad \operatorname{supp}q_{L+1}\subset[t-2,t],\\
			\operatorname{supp}q_m\subset[2^{m-1},2^{m+1}] \quad(1\leq m\leq L),\qquad \int_0^t|q_m'(s)|\dd s\lesssim1 \quad(0\leq m\leq L+1).
		\end{gathered}
		\label{eq:time-cutoffs}
	\end{equation}
	Here $q_1,\ldots,q_L\in C_c^\infty(\RR)$, while $q_0,q_{L+1}$ are smooth on $[0,t]$. We take $q_m'$ on $(0,t)$ and extend it by zero. Set $q_m=0$ for $m\geq L+2$. For every nonzero $q_m$ with $m\geq1$, we have $q_m(0)=0$, $\operatorname{supp}q_m\subset[2^{m-2},2^{m+1}]$, and
	\[
	\|q_m\|_{L^1}\lesssim2^m,\qquad \int_0^t|q_m'(s)|\dd s+|q_m(t)|\lesssim1.
	\]
	For $t\geq4$, only $q_{L+1}$ is nonzero at $s=t$, with $q_{L+1}(t)=1$. These bounds are uniform in $t$ and the choice of cutoffs. Set $I_m:=\operatorname{supp}q_m\cap[0,t]$.
	
	Write $f_k^\mu=P_kf^\mu$. For time-dependent inputs $F,G$, define the time-localized bilinear operators
	\begin{equation}
		\begin{aligned}
			\mathcal F\{\mathcal T^{\mu\nu}_m[F,G]\}(\xi) &:=\int_0^t q_m(s)\int_{\RR^3} e^{i s\Phi_{\mu\nu}(\xi,\eta)}\fm_{\mu\nu}(\xi,\eta) \widehat F(s,\xi-\eta)\widehat G(s,\eta)\dd\eta\dd s,\\
			\mathcal T^{\mu\nu}_{m;k}[F,G] &:=\varphi_{[k-4,k+4]}(D)\mathcal T^{\mu\nu}_m[F,G].
		\end{aligned}
		\label{eq:slab-operator}
	\end{equation}
	For $(k,j)\in\mathcal J$, we have $Q_{jk}\mathcal T^{\mu\nu}_{m;k}=Q_{jk}\mathcal T^{\mu\nu}_m$.
	
	For $k,k_1,k_2\in\mathbb Z$, we have
	\[
	\mathcal F\{P_k\mathcal T_m^{\mu\nu}[f_{k_1}^\mu,f_{k_2}^\nu]\}(\xi) =\int_0^t q_m(s)\int_{\RR^3} e^{is\Phi_{\mu\nu}(\xi,\eta)}\fm(\xi,\eta) \widehat f_{k_1}^\mu(s,\xi-\eta)\widehat f_{k_2}^\nu(s,\eta)\dd\eta\dd s,
	\]
	where
	\[
	\fm(\xi,\eta)=\varphi_k(\xi)\varphi_{[k_1-4,k_1+4]}(\xi-\eta)\varphi_{[k_2-4,k_2+4]}(\eta)\fm_{\mu\nu}(\xi,\eta).
	\]
	By \eqref{eq:reprojected-atom}, $P_{[k-4,k+4]}f_{j,k}=f_{j,k}$.
	
	Expanding the scalar products in \eqref{eq:condensate-total-symbol} and rescaling each factor, we obtain
	\begin{equation}
		\norm{\fm_{\mu\nu}}{\mathcal S^\infty_{k,k_1,k_2}} \lesssim 2^{2k_++k_2-2(k_2)_+}+2^k+2^{k+3k_1+k_2-2(k_1)_+-2(k_2)_+}.
		\label{eq:condensate-quadratic-symbol-bound}
	\end{equation}
	The three terms bound the contributions of $-iHR\cdot(au)$, $\frac12|\nabla|\bigl(|u|^2+|\nabla a|^2\bigr)$, and $|\nabla|(a\Delta a)$ in \eqref{eq:condensate-quadratic-fourier}, respectively. For $k,k_1,k_2\leq0$, the right-hand side is $\lesssim2^{k_2}+2^k$. By Fourier inversion and the triangle inequality, we have
	\[
	\|\fm\|_{L^\infty}\lesssim\|\fm\|_{\mathcal S^\infty} \leq\sum_{|\ell_1-k_1|,\,|\ell_2-k_2|\leq4} \|\fm_{\mu\nu}\|_{\mathcal S^\infty_{k,\ell_1,\ell_2}}.
	\]
	
	In the formula for $\fm$, exchanging the inputs and relabeling the signs and frequency indices replaces $\fm_{\mu\nu}(\xi,\eta)$ by $\fm_{\nu\mu}(\xi,\xi-\eta)$. The bound \eqref{eq:condensate-quadratic-symbol-bound} then holds with $k_1,k_2$ interchanged on the right-hand side.
	
	\subsection{The main reduction}
	\label{subsec:main-reduction}
	
	The estimates are uniform in $t$ and in the choice of the time partition.
	
	For the solutions in Proposition~\ref{prop:bootstrap}, \eqref{eq:equation} and the Sobolev product estimates imply that $\partial_t f\in C([0,T];H^{N_0-2})$. In particular, the commuted profiles $\partial^\alpha f^\pm$ with $|\alpha|\leq N_1$ are $C^1$ in time with values in $L^2$. By \eqref{eq:profile-equation} and \eqref{eq:time-cutoffs}, Duhamel's formula reads
	\begin{equation}
		f(t)-f(0)=-i\sum_{\mu,\nu}\sum_{m\geq0}\mathcal T_m^{\mu\nu}[f^\mu,f^\nu] +i\sum_{m\geq0}\int_0^t q_m(s)e^{isH}|\nabla|\mathcal N_{\geq3}(a(s))\dd s.
		\label{eq:condensate-duhamel-formula}
	\end{equation}
	For the quadratic terms, the Leibniz rule distributes $\partial^\alpha$ between the two inputs with $\alpha_1+\alpha_2=\alpha$. By \eqref{eq:Z-norm}, the quadratic contribution to the $Z$-bound in Proposition~\ref{prop:bootstrap} reduces to the following $Z_1$ estimate.
	
	\begin{proposition}[Quadratic profile estimate]
		\label{prop:nonlinear-profile}
		Assume \eqref{eq:bootstrap-assumption} with $\varepsilon_*$ sufficiently small. Fix $t\in[0,T]$ and choose the time cutoffs $(q_m)_{m\geq0}$ as in Section~\ref{subsec:quadratic-multipliers}. For $\mu,\nu=\pm$ and multiindices $\alpha_1,\alpha_2$ with $|\alpha_1|+|\alpha_2|\leq N_1$, we have
		\begin{equation}
			\bigg\|\sum_{m\geq0} \mathcal T_m^{\mu\nu}[\partial^{\alpha_1}f^\mu,\partial^{\alpha_2}f^\nu]\bigg\|_{Z_1} \lesssim_{N}\varepsilon_1^2.
			\label{eq:nonlinear-Z1-target}
		\end{equation}
	\end{proposition}
	
	Proposition~\ref{prop:nonlinear-profile} follows from Propositions~\ref{prop:nonlinear-slab} and~\ref{prop:critical-output-normal-form}, which cover complementary ranges of $(k,j)$. Proposition~\ref{prop:nonlinear-slab} gives a bound summable over time slabs. At the smallest admissible spatial scale $j=-k$ for $k<0$, the bounds for the boundary terms on individual slabs need not be summable. Proposition~\ref{prop:critical-output-normal-form} treats the range near this scale by summing over the time slabs before taking the $B_j$ norm.
	
	\begin{proposition}[Dyadic bilinear estimate]
		\label{prop:nonlinear-slab}
		Under the assumptions of Proposition~\ref{prop:nonlinear-profile}, let $(k,j)\in\mathcal J$ satisfy
		\begin{equation}
			-k<(1-\delta^2)j.
			\label{eq:dyadic-output-range}
		\end{equation}
		Then for every $m\geq0$,
		\begin{equation}
			\sum_{k_1,k_2}2^{2k_+-(1/2-\delta)k_-} \left\|Q_{jk}\mathcal T^{\mu\nu}_{m;k} [P_{k_1}\partial^{\alpha_1}f^\mu,P_{k_2}\partial^{\alpha_2}f^\nu]\right\|_{B_j} \lesssim \varepsilon_1^2 2^{-\gamma m}.
			\label{eq:nonlinear-target}
		\end{equation}
	\end{proposition}
	
	\begin{proposition}[Low output near the uncertainty scale]
		\label{prop:critical-output-normal-form}
		Under the assumptions of Proposition~\ref{prop:nonlinear-profile}, let $(k,j)\in\mathcal J$ satisfy
		\begin{equation}
			-k\geq(1-\delta^2)j.
			\label{eq:critical-output-range}
		\end{equation}
		Then
		\begin{equation}
			\sum_{k_1,k_2}2^{-(1/2-\delta)k} \bigg\|Q_{jk}\sum_{m\geq0}\mathcal T^{\mu\nu}_{m;k} [P_{k_1}\partial^{\alpha_1}f^\mu,P_{k_2}\partial^{\alpha_2}f^\nu]\bigg\|_{B_j} \lesssim \varepsilon_1^2.
			\label{eq:critical-output-full-time}
		\end{equation}
	\end{proposition}
	
	\begin{proof}[Proof of Proposition~\ref{prop:nonlinear-profile}]
		For outputs satisfying \eqref{eq:dyadic-output-range}, we sum \eqref{eq:nonlinear-target} over $m$ using $\sum_{m\geq0}2^{-\gamma m}\lesssim_\gamma1$. The complementary range \eqref{eq:critical-output-range} is covered by \eqref{eq:critical-output-full-time}. Since $Q_{jk}\mathcal T_m^{\mu\nu}=Q_{jk}\mathcal T_{m;k}^{\mu\nu}$, taking the supremum over $(k,j)\in\mathcal J$ as in \eqref{eq:distance-Z} proves \eqref{eq:nonlinear-Z1-target}.
	\end{proof}
	
	For the cubic and higher-order terms in \eqref{eq:condensate-duhamel-formula}, a single dyadic estimate covers all outputs.
	
	\begin{proposition}[Dyadic estimate for the cubic and higher-order terms]
		\label{prop:condensate-higher-order}
		Assume \eqref{eq:bootstrap-assumption} with $\varepsilon_*$ sufficiently small. Let $0\leq t_1\leq t_2\leq T$ and choose the time cutoffs $(q_m)_{m\geq0}$ on $[0,t_2]$ as in Section~\ref{subsec:quadratic-multipliers}. Then for every $m\geq0$,
		\begin{equation}
			\bigg\|\int_{t_1}^{t_2}q_m(s)e^{isH}|\nabla|\mathcal N_{\geq3}(a(s))\dd s\bigg\|_Z \lesssim \varepsilon_1^3 2^{-\gamma m}.
			\label{eq:condensate-higher-order-slab-target}
		\end{equation}
	\end{proposition}
	Summing \eqref{eq:condensate-higher-order-slab-target} over $m$ bounds the higher-order contribution in $Z$ by $C\varepsilon_1^3$. Sections~\ref{sec:common-estimates}--\ref{sec:resonant-estimates} prove Proposition~\ref{prop:nonlinear-slab}, and Sections~\ref{subsec:critical-output} and~\ref{subsec:higher-order-profile} prove Propositions~\ref{prop:critical-output-normal-form} and~\ref{prop:condensate-higher-order}, respectively.
	
	\subsection{A bound for \texorpdfstring{$\partial_s f$}{the profile time derivative}}
	\label{sec:source-estimates}
	
	We use the following bound for $\partial_s f$ when integrating by parts in time. The proof also establishes the weighted estimate \eqref{eq:weighted-quadratic-source} used in Section~\ref{subsec:critical-output}.
	
	\begin{lemma}
		\label{lem:profile-derivative}
		Assume \eqref{eq:bootstrap-assumption}, with $\varepsilon_*$ sufficiently small, and let $|\alpha|\leq N_1$. For $0\leq s\leq T$, we have
		\begin{equation}
			\|\partial^\alpha\partial_s f^\pm(s)\|_{H^2}\lesssim\varepsilon_1^2\langle s\rangle^{-11/8}.
			\label{eq:commuted-full-source}
		\end{equation}
	\end{lemma}
	
	\begin{proof}
		By conjugation, it suffices to consider $f^+$. We multiply \eqref{eq:profile-equation} by $(i\xi)^\alpha$ and use $\xi=(\xi-\eta)+\eta$ to distribute the derivatives between the two inputs in each quadratic term. For $i=1,2$, write
		\[
		f_i=\partial^{\alpha_i}f(s),\qquad f_i^+=f_i,\quad f_i^-=\overline{f_i},\qquad z_i^\pm=e^{\mp isH}f_i^\pm,\qquad \alpha_1+\alpha_2=\alpha.
		\]
		By \eqref{eq:Z-norm} and \eqref{eq:bootstrap-assumption}, $\|f_i\|_{Z_1}\lesssim\varepsilon_1$. Since $|\alpha_i|\leq N_1$ and $e^{isH}$ is unitary on $H^{N_0}$, we have
		\[
		\|f_i\|_{H^{N_0-N_1}}\leq \|f(s)\|_{H^{N_0}} =\|z(s)\|_{H^{N_0}}\lesssim\varepsilon_1\langle s\rangle^{\delta^4}.
		\]
		
		We first estimate the quadratic terms. Exchanging the inputs if necessary, we may assume $k_1\leq k_2$. By the same rescaling as in \eqref{eq:condensate-quadratic-symbol-bound}, we obtain for $i=1,2$ and $1\leq p\leq\infty$
		\[
		\left\|\nabla^r\frac{|\nabla|}{H}P_{k_i}z_i^\pm\right\|_{L^p}\lesssim 2^{(r+1)k_i-2(k_i)_+}\|P_{k_i}z_i^\pm\|_{L^p},\qquad r=0,1,2.
		\]
		Since $|\xi|\lesssim2^{k_2}$ on the output support, Plancherel and H\"older applied to \eqref{eq:condensate-quadratic-fourier} and \eqref{eq:condensate-total-symbol} imply
		\[
		\begin{aligned}
			&2^{2(k_2)_+}\big\|\mathcal B_{\fm_{\mu\nu}}[P_{k_1}z_1^\mu,P_{k_2}z_2^\nu]\big\|_{L^2}\\
			&\quad\lesssim 2^{2(k_2)_+}\big(2^{2(k_2)_++(k_2)_-}+2^{k_2}+2^{k_2+(k_2)_+}\big)\|P_{k_1}z_1^\mu\|_{L^{10/3}}\|P_{k_2}z_2^\nu\|_{L^5}\\
			&\quad\lesssim 2^{(k_2)_-+4(k_2)_+}\|P_{k_1}z_1^\mu\|_{L^{10/3}}\|P_{k_2}z_2^\nu\|_{L^5}.
		\end{aligned}
		\]
		
		Assume first that $1\leq s\leq T$. Recall that $a_p=3/2-3/p$. Since $10/3<5<6/(1+2\delta)$, \eqref{eq:profile-Lp} gives $\|P_rz_i^\pm(s)\|_{L^p}\lesssim_p\varepsilon_1s^{-a_p}$ for $p=10/3$ and $p=5$ whenever $k_{\mathrm{lo}}<r<k_{\mathrm{hi}}$. For $r\geq k_{\mathrm{hi}}$, we interpolate between \eqref{eq:atom-moments} and the Sobolev bound on $P_rf_i$, placing weight $\delta/[2(1+\delta)]$ on the latter. By \eqref{eq:derivative-orders}, we get
		\begin{equation}
			\|Q_{jr}f_i^\pm\|_{L^2}\lesssim\varepsilon_1\langle s\rangle^{\delta^4}2^{-8r-(1+\delta/2)j},\qquad 0\leq s\leq T.
			\label{eq:source-high-frequency-atom}
		\end{equation}
		By \eqref{eq:reprojected-atom} and H\"older on $|x|\lesssim2^j$, we have
		\[
		\|(f_i^\pm)_{j,r}\|_{L^{p'}}\lesssim\|Q_{jr}f_i^\pm\|_{L^{p'}}\lesssim 2^{a_pj}\|Q_{jr}f_i^\pm\|_{L^2}.
		\]
		Since $2^{(3-6/p)r}(s2^{2r})^{-a_p}=s^{-a_p}$, we obtain from \eqref{eq:dyadic-Lp} and \eqref{eq:source-high-frequency-atom} that
		\[
		\sum_{r\geq k_{\mathrm{hi}}}2^{4r}\|P_rz_i^\pm\|_{L^p}\lesssim_p\varepsilon_1s^{-a_p+\delta^4}\sum_{r\geq k_{\mathrm{hi}}}\sum_{j\geq0}2^{-4r-(1+\delta/2-a_p)j}.
		\]
		Both sums converge since $a_{10/3}=3/5$ and $a_5=9/10$. Adding the terms with $k_{\mathrm{lo}}<r<k_{\mathrm{hi}}$, we get
		\begin{equation}
			\sum_{r>k_{\mathrm{lo}}}2^{4r_+}\|P_rz_i^\pm\|_{L^p} \lesssim_p\varepsilon_1 s^{-a_p+\delta^4}.
			\label{eq:source-nonlow-Lp}
		\end{equation}
		
		Combining \eqref{eq:profile-Lp} for $r\leq k_{\mathrm{lo}}$ with \eqref{eq:source-nonlow-Lp} for $r>k_{\mathrm{lo}}$, we obtain
		\[
		\begin{aligned}
			\sum_r\|P_rz_1^\mu\|_{L^{10/3}} &\lesssim\varepsilon_1\Biggl(\sum_{\substack{r\leq k_{\mathrm{lo}}\\2^r\leq s^{-1/4}}}2^{21r/10}+s^{-3/5}\sum_{\substack{r\leq k_{\mathrm{lo}}\\2^r>s^{-1/4}}}2^{-3r/10}+s^{-3/5+\delta^4}\Biggr)\lesssim\varepsilon_1s^{-21/40},\\
			\sum_r2^{r_-+4r_+}\|P_rz_2^\nu\|_{L^5} &\lesssim\varepsilon_1\Biggl(\sum_{\substack{r\leq k_{\mathrm{lo}}\\2^r\leq s^{-1/4}}}2^{17r/5}+s^{-9/10}\sum_{\substack{r\leq k_{\mathrm{lo}}\\2^r>s^{-1/4}}}2^{-r/5}+s^{-9/10+\delta^4}\Biggr)\lesssim\varepsilon_1s^{-17/20}.
		\end{aligned}
		\]
		For $0\leq s\leq\min(1,T)$, both sums are $\lesssim\varepsilon_1$ by Bernstein's inequality and the Sobolev bound on $f_i$. Indeed,
		\[
		\|P_rz_i^\pm\|_{L^p}\lesssim 2^{a_p r}\|P_rf_i^\pm\|_{L^2}\lesssim\varepsilon_1\,2^{a_p r-(N_0-N_1)r_+},\qquad p=10/3,5.
		\]
		Summing over both orderings of $k_1,k_2$ and using $21/40+17/20=11/8$, we obtain for $0\leq s\leq T$
		\begin{equation}
			\sum_{k_1,k_2}2^{2\max(k_1,k_2,0)}
			\big\|\mathcal B_{\fm_{\mu\nu}}[P_{k_1}z_1^\mu,P_{k_2}z_2^\nu]\big\|_{L^2}
			\lesssim\varepsilon_1^2\langle s\rangle^{-11/8}.
			\label{eq:weighted-quadratic-source}
		\end{equation}
		Since $1+|\xi|^2\lesssim2^{2\max(k_1,k_2,0)}$ on the output support and $e^{isH}$ is unitary on $H^2$, \eqref{eq:weighted-quadratic-source} proves \eqref{eq:commuted-full-source} for the quadratic terms.
		
		For the higher-order term in \eqref{eq:profile-equation}, we use
		\[
		\|a\|_{W^{N_1+2,\infty}}\lesssim\varepsilon_1\langle s\rangle^{-1},\qquad \|a\|_{H^{N_1+5}}\lesssim\varepsilon_1\langle s\rangle^{\delta^4}.
		\]
		The first bound follows from \eqref{eq:condensate-coefficient-decay}, and the second follows from \eqref{eq:condensate-physical-recovery} and the Sobolev bound in \eqref{eq:bootstrap-assumption}.
		
		By the Leibniz and chain rules, each term in the $H^3$ estimate for $\partial^\alpha\mathcal N_{\geq3}(a)$ contains at least three factors of the form $\partial^\beta a$ with a bounded coefficient. Since the total number of derivatives is at most $N_1+5$, at most one factor has more than $N_1+2$ derivatives. We put the most differentiated factor in $L^2$ and the others in $L^\infty$. Thus
		\[
		\|\partial^\alpha\mathcal N_{\geq3}(a)\|_{H^3} \lesssim \|a\|_{H^{N_1+5}}\|a\|_{W^{N_1+2,\infty}}^2 \lesssim \varepsilon_1^3\langle s\rangle^{-2+\delta^4}.
		\]
		Applying $|\nabla|$ proves \eqref{eq:commuted-full-source} for the higher-order term and completes the proof of Lemma~\ref{lem:profile-derivative}.
	\end{proof}
	
	\section{Preliminary reductions}
	\label{sec:common-estimates}
	
	Fix the multiindices $\alpha_1,\alpha_2$ and signs $\mu,\nu$ in Proposition~\ref{prop:nonlinear-slab}. For outputs satisfying \eqref{eq:dyadic-output-range}, we reduce the proof of \eqref{eq:nonlinear-target} to Proposition~\ref{prop:reduced-slab}, stated at the end of this section. We may assume $\varepsilon_1>0$ and use the normalized profiles $\ff_i^\pm:=\varepsilon_1^{-1}\partial^{\alpha_i}f^\pm$ for $i=1,2$. We write $\ff_{i,k}^\pm:=P_k\ff_i^\pm$ and $\ff_{i,j,k}^\pm:=P_{[k-2,k+2]}Q_{jk}\ff_i^\pm$.
	
	By \eqref{eq:bootstrap-assumption}, the unitarity of $e^{isH}$ on $H^{N_0}$, and \eqref{eq:dyadic-L2}, we have, for $0\leq s\leq T$ and $i=1,2$,
	\[
	\|\ff_i^\pm(s)\|_{Z_1}+\langle s\rangle^{-\delta^4}\|\ff_i^\pm(s)\|_{H^{N_0-|\alpha_i|}}\lesssim1, \qquad \|P_k\ff_i^\pm(s)\|_{L^2}\lesssim\mathfrak a_k.
	\]
	By \eqref{eq:commuted-full-source}, we also have $\|\partial_s\ff_i^\pm(s)\|_{H^2}\lesssim\varepsilon_1\langle s\rangle^{-11/8}$.
	
	\begin{lemma}[Dyadic $L^2$ estimate]
		\label{lem:frequency-sieve}
		For $k_1,k_2\in\mathbb Z$, $(k,j)\in\mathcal J$, and integers $m\geq0$, we have
		\begin{equation}
			2^{2k_+-(1/2-\delta)k_-} \norm{Q_{jk}\mathcal T^{\mu\nu}_{m;k} [\ff_{1,k_1}^\mu,\ff_{2,k_2}^\nu]}{B_j} \lesssim 2^{(1+\delta^4)m+(1+\delta)j} 2^{3\min(k_1,k_2,0)-N\max(k_1,k_2,0)}.
			\label{eq:unified-slab-bound}
		\end{equation}
	\end{lemma}
	
	\begin{proof}
		Exchanging the inputs if necessary, we may assume $k_1\leq k_2$. By \eqref{eq:dyadic-support-relations}, we have $k\leq k_2+10$. If $|k-k_2|\leq10$, we use $\min(k,k_1)\leq k_1$. Otherwise, $k<k_2-10\leq k_1$ and $|k_1-k_2|\leq10$, so $2^{3k/2-(1/2-\delta)k_-}\leq2^{3k_1/2-(1/2-\delta)(k_1)_-}$. Thus \eqref{eq:dyadic-L2} implies in both cases
		\[
		2^{2k_+-(1/2-\delta)k_-+\frac32\min(k,k_1,k_2)}\mathfrak a_{k_1}\mathfrak a_{k_2} \lesssim 2^{3k_1/2}\mathfrak a_{k_1}2^{(1+\delta)(k_2)_-} =2^{3(k_1)_--(k_1)_+/2+(1+\delta)(k_2)_-}.
		\]
		Since $k_1\leq k_2$ and $k\leq k_2+10$, \eqref{eq:condensate-quadratic-symbol-bound} gives $\|\fm\|_{\mathcal S^\infty}\lesssim 2^{(k_2)_-+2(k_2)_+}$.
		
		By Lemma~\ref{lem:bilinear-L2}(ii), \eqref{eq:dyadic-L2}, and $\|q_m\|_{L^1}\lesssim2^m$, we obtain
		\begin{equation}
			\begin{aligned}
				2^{2k_+-(1/2-\delta)k_-}\norm{Q_{jk}\mathcal T^{\mu\nu}_{m;k}[\ff_{1,k_1}^\mu,\ff_{2,k_2}^\nu]}{L^2} &\lesssim 2^{m+2k_+-(1/2-\delta)k_-+\frac32\min(k,k_1,k_2)}\mathfrak a_{k_1}\mathfrak a_{k_2}\|\fm\|_{\mathcal S^\infty}\\
				&\lesssim 2^{m+3(k_1)_-+2(k_2)_+}.
			\end{aligned}
			\label{eq:crude-bilinear}
		\end{equation}
		For $k_2\leq0$, \eqref{eq:unified-slab-bound} follows from \eqref{eq:strong-output-bound} and \eqref{eq:crude-bilinear}. For $k_2>0$, we use $N+4\leq N_0-N_1$ from \eqref{eq:derivative-orders} and the Sobolev bound in \eqref{eq:bootstrap-assumption} to obtain
		\[
		\|\ff_{2,k_2}^\nu(s)\|_{L^2}\lesssim2^{\delta^4m-(N+4)k_2}, \qquad s\in I_m.
		\]
		We use this estimate in place of $\mathfrak a_{k_2}=2^{-2k_2}$ in \eqref{eq:crude-bilinear}. The additional factor $2^{\delta^4m-(N+2)k_2}$ gives \eqref{eq:unified-slab-bound} after applying \eqref{eq:strong-output-bound}.
	\end{proof}
	
	\begin{proposition}[Elementary frequency reductions]
		\label{prop:elementary-frequency-reductions}
		Let $m\geq0$ and $(k,j)\in\mathcal J$.
		
		\textup{(i)} We have
		\begin{equation}
			\sum_{\min(k_1,k_2)\leq-\frac12(m+j)} 2^{2k_+-(1/2-\delta)k_-} \norm{Q_{jk}\mathcal T^{\mu\nu}_{m;k} [\ff_{1,k_1}^\mu,\ff_{2,k_2}^\nu]}{B_j} \lesssim 2^{-\gamma(m+j)}.
			\label{eq:elementary-input-bound}
		\end{equation}
		
		\textup{(ii)} We have
		\begin{equation}
			\sum_{\max(k_1,k_2)\geq\delta^2(m+j)/3} 2^{2k_+-(1/2-\delta)k_-} \norm{Q_{jk}\mathcal T^{\mu\nu}_{m;k} [\ff_{1,k_1}^\mu,\ff_{2,k_2}^\nu]}{B_j} \lesssim 2^{-\gamma(m+j)}.
			\label{eq:high-input-reduction}
		\end{equation}
	\end{proposition}
	
	\begin{proof}
		Exchanging the inputs if necessary, we may assume $k_1\leq k_2$. For $k_1\leq-(m+j)/2$, we have $\sum_{k_2\geq k_1}2^{-N(k_2)_+}\lesssim1+|k_1|$. By \eqref{eq:unified-slab-bound}, the left-hand side of \eqref{eq:elementary-input-bound} is bounded by
		\[
		C2^{(1+\delta^4)m+(1+\delta)j}\sum_{k_1\leq-(m+j)/2}(1+|k_1|)2^{3k_1} \lesssim (1+m+j)2^{-(1/2-\delta^4)m-(1/2-\delta)j}.
		\]
		For $k_2\geq\delta^2(m+j)/3$, we have $\sum_{k_1\leq k_2}2^{3(k_1)_-}\lesssim1+k_2$. Summing \eqref{eq:unified-slab-bound} in the opposite order and using $N\delta^2/3=4/3$, we bound the left-hand side of \eqref{eq:high-input-reduction} by
		\[
		C2^{(1+\delta^4)m+(1+\delta)j}\sum_{k_2\geq\delta^2(m+j)/3}(1+k_2)2^{-Nk_2}
		\lesssim (1+m+j)2^{-(1/3-\delta)(m+j)}.
		\]
		Both bounds are $\lesssim2^{-\gamma(m+j)}$ since $\gamma=\delta^3$.
	\end{proof}
	
	Define the input-frequency set
	\begin{equation}
		\mathcal I_{m,j} :=\left\{(k_1,k_2)\in\mathbb Z^2: -\frac12(m+j)<\min(k_1,k_2)\leq\max(k_1,k_2) <\frac{\delta^2}{3}(m+j)\right\}.
		\label{eq:balanced-input-set}
	\end{equation}
	For every $m\geq0$, Proposition~\ref{prop:elementary-frequency-reductions} reduces the input-frequency sum in \eqref{eq:nonlinear-target} to pairs in $\mathcal I_{m,j}$.
	
	For a real-valued phase $\Phi$ and a symbol $\fm$, define
	\begin{equation}
		\mathcal F\{\mathcal U_{t',\fm}[F,G]\}(\xi) :=\int_{\RR^3}e^{it'\Phi(\xi,\eta)} \fm(\xi,\eta)\widehat F(\xi-\eta)\widehat G(\eta)\dd\eta, \qquad t'\in\RR.
		\label{eq:eta-operator}
	\end{equation}
	
	\begin{proposition}[Approximate finite speed of propagation]
		\label{prop:approx-finite-speed}
		Let $m\geq0$, $(k,j)\in\mathcal J$, and $-k<(1-\delta^2)j$. For input frequencies satisfying
		\begin{equation}
			j\geq m+\max(k_1,k_2,0)+C_2,
			\label{eq:approx-finite-speed-range}
		\end{equation}
		we have
		\begin{equation}
			\sum_{\substack{k_1,k_2\in\mathbb Z\\j\geq m+\max(k_1,k_2,0)+C_2}} 2^{2k_+-(1/2-\delta)k_-} \|Q_{jk}\mathcal T^{\mu\nu}_{m;k}[\ff_{1,k_1}^\mu,\ff_{2,k_2}^\nu]\|_{B_j} \lesssim 2^{-\gamma(m+j)}.
			\label{eq:approx-finite-speed-bound}
		\end{equation}
	\end{proposition}
	
	\begin{proof}
		We may assume $q_m\not\equiv0$. By Proposition~\ref{prop:elementary-frequency-reductions}, we may restrict the sum in \eqref{eq:approx-finite-speed-bound} to $(k_1,k_2)\in\mathcal I_{m,j}$. For $k,k_1,k_2\in\mathbb Z$, set
		\begin{equation}
			v=v_{k,k_1,k_2} :=2^{3k_-+k_+}+2^{3(k_1)_-+(k_1)_+} +2^{3(k_2)_-+(k_2)_+}.
			\label{eq:propagation-velocity}
		\end{equation}
		By \eqref{eq:dyadic-support-relations}, we have $k\leq\max(k_1,k_2)+10$ and $v\lesssim2^{\max(k_1,k_2,0)}$. If $C_2$ is sufficiently large, then \eqref{eq:approx-finite-speed-range} implies
		\begin{equation}
			j\geq m+C_2,\qquad 2^mv\lesssim2^{j-C_2}\ll2^j.
			\label{eq:approx-finite-speed-transport}
		\end{equation}
		We decompose the inputs into spatial atoms and use $\fm$ as in Section~\ref{subsec:quadratic-multipliers}.
		
		\emph{Case 1: $\min(j_1,j_2)\leq(1-\delta^2)j$.} We integrate by parts in $\xi$. Exchanging the inputs if necessary, we may assume $j_1\leq j_2$. Then
		\[
		Q_{jk}\mathcal T^{\mu\nu}_{m;k}[\ff_{1,j_1,k_1}^\mu,\ff_{2,j_2,k_2}^\nu](x) =\widetilde\varphi_j^{(k)}(x)\int_0^t q_m(s)\iint e^{i(x\cdot\xi+s\Phi_{\mu\nu})}\fm\, \widehat{\ff}_{1,j_1,k_1}^{\mu}(s,\xi-\eta)\widehat{\ff}_{2,j_2,k_2}^{\nu}(s,\eta)\dd\xi\dd\eta\dd s.
		\]
		Put $A_i:=\sup_{s\in I_m}\|Q_{j_i k_i}\ff_i^\sigma(s)\|_{L^2}$ for $(i,\sigma)=(1,\mu),(2,\nu)$, and set $\epsilon=2^{-\max((-k)_+,j_1)}$. For $s\in I_m$ and $x\in\operatorname{supp}\widetilde\varphi_j^{(k)}$, we have $s\lesssim2^m$ and $|x|\approx2^j$. For $\Psi=x\cdot\xi+s\Phi_{\mu\nu}$, \eqref{eq:velocity-hessian-sizes}, \eqref{eq:xi-phase-gradient}, and \eqref{eq:approx-finite-speed-transport} imply
		\[
		s|\nabla_\xi\Phi_{\mu\nu}|\lesssim2^mv\ll2^j,\qquad |\nabla_\xi\Psi|\geq |x|/2\approx2^j,\qquad (2^j\epsilon)^{-1}\leq2^{-\delta^2j}.
		\]
		By \eqref{eq:reprojected-atom-bounds}, we have $\|\nabla_\zeta^q\widehat{\ff}_{1,j_1,k_1}^{\mu}(s)\|_{L^2}\lesssim_q\epsilon^{-q}A_1$ for $0\leq q\leq N_\xi$, and we also have $\|\ff_{2,j_2,k_2}^\nu(s)\|_{L^2}\lesssim A_2$. For the same $q$, the phase and symbol satisfy
		\begin{align}
			|\nabla_\xi^{q+1}\Phi_{\mu\nu}| &\lesssim_q v\epsilon^{-q},
			\label{eq:propagation-phase-derivatives}\\
			|\nabla_\xi^q\fm| &\lesssim_q2^{2\max(k_1,k_2,0)}\epsilon^{-q},
			\label{eq:propagation-symbol-derivatives}\\
			|\nabla_\xi^{q+1}\Psi| &\lesssim_q2^j\epsilon^{-q}.
			\label{eq:propagation-local-phase}
		\end{align}
		By rescaling in \eqref{eq:group-velocity}, we have $|\nabla^{q+1}H(\zeta)|\lesssim_q|\zeta|^{-q}|\nabla H(\zeta)|$ for $\zeta\neq0$. The frequency cutoffs give $|\xi|\approx2^k$ and $|\xi-\eta|\approx2^{k_1}$. Applying the derivative bound at $\zeta=\xi$ and $\zeta=\xi-\eta$ in \eqref{eq:xi-phase-gradient} proves \eqref{eq:propagation-phase-derivatives}. For \eqref{eq:propagation-symbol-derivatives}, we use the rescaling in \eqref{eq:condensate-quadratic-symbol-bound}. At fixed $\eta$, each $\xi$-derivative costs at most $C(2^{-k}+2^{-k_1})\lesssim\epsilon^{-1}$.
		
		Fix $s,x,\eta$ and take $\Lambda=|x|/2$ and $\phi=\Psi/\Lambda$ in Lemma~\ref{lem:scalar-nonstationary-phase}. Then $|\nabla_\xi\phi|\geq1$, and \eqref{eq:propagation-local-phase} gives $|\nabla_\xi^{q+1}\phi|\lesssim_q\epsilon^{-q}$ for $1\leq q\leq N_\xi$. Applying the lemma in $\xi$ with $N=N_\xi$, we gain $(2^j\epsilon)^{-N_\xi}$ since $\Lambda\approx2^j$.
		
		For $|\beta|\leq N_\xi$, Cauchy--Schwarz in $\eta$ at fixed $\xi$ gives
		\[
		\int_{|\xi|\approx2^k}\int_{\RR^3}\epsilon^{|\beta|}\bigl|\partial^\beta\widehat{\ff}_{1,j_1,k_1}^{\mu}(s,\xi-\eta)\bigr|\,\bigl|\widehat{\ff}_{2,j_2,k_2}^{\nu}(s,\eta)\bigr|\dd\eta\dd\xi \lesssim 2^{3k}A_1A_2.
		\]
		By \eqref{eq:dyadic-support-relations}, we have $2^{3k+2k_+-(1/2-\delta)k_-}\lesssim 2^{5\max(k_1,k_2,0)}$. Since $N_\xi\delta^2=10$ by \eqref{eq:output-parameters}, we also have $(2^j\epsilon)^{-N_\xi}\leq2^{-10j}$. Using $\|\widetilde\varphi_j^{(k)}\|_{L^2}\lesssim2^{3j/2}$, $\|q_m\|_{L^1}\lesssim 2^m$, and \eqref{eq:strong-output-bound}, we obtain
		\[
		\begin{aligned}
			&2^{2k_+-(1/2-\delta)k_-}\big\|Q_{jk}\mathcal T^{\mu\nu}_{m;k}[\ff_{1,j_1,k_1}^\mu,\ff_{2,j_2,k_2}^\nu]\big\|_{B_j}\\
			&\quad\lesssim 2^{m+(1+\delta)j+3j/2+7\max(k_1,k_2,0)-10j}A_1A_2 \lesssim 2^{-6m-(1/2-\delta)j}A_1A_2,
		\end{aligned}
		\]
		where the last inequality follows from \eqref{eq:approx-finite-speed-range}. By \eqref{eq:atom-moments}, we have
		\[
		\sum_{k_i}\sum_{j_i\geq(-k_i)_+} A_i \lesssim \sum_{k_i}\mathfrak a_{k_i}\sum_{j_i\geq(-k_i)_+}2^{-(1-\delta)(j_i-(-k_i)_+)}\lesssim1,\qquad i=1,2.
		\]
		Thus the contribution of Case~1 is $\lesssim 2^{-6m-(1/2-\delta)j}\leq 2^{-\gamma(m+j)}$.
		
		\emph{Case 2: $j_1,j_2>(1-\delta^2)j$.} Fix $s\in I_m$. With $t'=s$ and $\Phi=\Phi_{\mu\nu}$ in \eqref{eq:eta-operator}, we take absolute values and apply Young's inequality to bound the Fourier transform of the output in $L^3$. The Fourier support of the output has volume $O(2^{3k})$, so H\"older and Plancherel give
		\[
		\bigl\|\mathcal U_{s,\fm}[\ff_{1,j_1,k_1}^\mu(s),\ff_{2,j_2,k_2}^\nu(s)]\bigr\|_{L^2} \lesssim 2^{k/2}\|\fm\|_{L^\infty} \|\widehat{\ff}_{1,j_1,k_1}^\mu(s)\|_{L^{3/2}} \|\widehat{\ff}_{2,j_2,k_2}^\nu(s)\|_{L^{3/2}}.
		\]
		By \eqref{eq:balanced-input-set} and \eqref{eq:approx-finite-speed-range}, we have $m\leq j$ and $\max(k_1,k_2,0)\leq 2\delta^2j/3$. By \eqref{eq:dyadic-support-relations} and \eqref{eq:condensate-quadratic-symbol-bound}, we get
		\[
		2^{2k_+-(1/2-\delta)k_-+k/2}\|\fm\|_{L^\infty}
		\lesssim 2^{(9/2)\max(k_1,k_2,0)}\leq 2^{3\delta^2j}.
		\]
		For the two inputs, we use \eqref{eq:atom-fourier-three-halves}, which gives
		\[
		\|\widehat{\ff}_{i,j_i,k_i}^\pm(s)\|_{L^{3/2}}
		\lesssim 2^{-3(k_i)_+/2+(1-\delta)(k_i)_-}2^{-(1+\delta)j_i}.
		\]
		The frequency factors are summable in $k_1,k_2$. Summing also over $j_1,j_2>(1-\delta^2)j$, we obtain, uniformly in $s\in I_m$,
		\begin{equation}
			\begin{aligned}
				&\sum_{\substack{(k_1,k_2)\in\mathcal I_{m,j}\\ j\geq m+\max(k_1,k_2,0)+C_2}}
				\sum_{j_1,j_2>(1-\delta^2)j} 2^{2k_+-(1/2-\delta)k_-+(1+\delta)j}
				\|\widetilde\varphi_j^{(k)}\mathcal U_{s,\fm}[\ff_{1,j_1,k_1}^\mu(s),\ff_{2,j_2,k_2}^\nu(s)]\|_{L^2}\\
				&\quad\lesssim 2^{(1+\delta)j+3\delta^2j-2(1+\delta)(1-\delta^2)j}
				=2^{[-1-\delta+(5+2\delta)\delta^2]j}.
			\end{aligned}
			\label{eq:propagation-two-tail-fixed-time}
		\end{equation}
		Integrating \eqref{eq:propagation-two-tail-fixed-time} against $|q_m(s)|$ and using \eqref{eq:strong-output-bound}, we bound the contribution of Case~2 by
		\[
		C2^{m+[-1-\delta+(5+2\delta)\delta^2]j}\lesssim 2^{-\delta j/2}\leq 2^{-\gamma(m+j)},
		\]
		since $m\leq j$. This proves \eqref{eq:approx-finite-speed-bound}.
	\end{proof}
	
	By Proposition~\ref{prop:elementary-frequency-reductions}, we may restrict to $\mathcal I_{m,j}$. Proposition~\ref{prop:approx-finite-speed} therefore leaves only pairs satisfying
	\begin{equation}
		j<m+\max(k_1,k_2,0)+C_2.
		\label{eq:output-reduction-box}
	\end{equation}
	Combining \eqref{eq:balanced-input-set} with \eqref{eq:output-reduction-box}, we obtain
	\[
	\left(1-\frac{\delta^2}{3}\right)j<\left(1+\frac{\delta^2}{3}\right)m+C_2.
	\]
	For $m>M_0\geq2C_2$, this implies $m+j<3m$, so $\max(k_1,k_2)<\delta^2m$. It remains to estimate the pairs satisfying
	\begin{equation}
		\begin{gathered}
			-k<(1-\delta^2)j,\qquad -\frac12(m+j)<\min(k_1,k_2)\leq\max(k_1,k_2)<\delta^2m,\\
			j\leq m+\max(k_1,k_2,0)+C_2\leq(1+\delta^2)m+C_2.
		\end{gathered}
		\label{eq:geometric-region}
	\end{equation}
	For fixed $m,k,j$, each input index in \eqref{eq:geometric-region} ranges over an interval of length $O(1+m)$. Thus
	\begin{equation}
		\#\{(k_1,k_2):\eqref{eq:geometric-region}\} \lesssim (1+m)^2.
		\label{eq:outer-frequency-count}
	\end{equation}
	We prove the following estimate for each pair $(k_1,k_2)$ satisfying \eqref{eq:geometric-region}.
	
	\begin{proposition}[Reduced bilinear estimate]
		\label{prop:reduced-slab}
		Let $m>M_0$ and $(k,j)\in\mathcal J$. Fix $\mu,\nu=\pm$ and an input-frequency pair $(k_1,k_2)$ satisfying \eqref{eq:geometric-region}. Then
		\begin{equation}
			2^{2k_+-(1/2-\delta)k_-} \|Q_{jk}\mathcal T^{\mu\nu}_{m;k} [\ff_{1,k_1}^\mu,\ff_{2,k_2}^\nu]\|_{B_j} \lesssim 2^{-2\gamma m}.
			\label{eq:reduced-slab}
		\end{equation}
	\end{proposition}
	
	\begin{proof}[Reduction of Proposition~\ref{prop:nonlinear-slab} to Proposition~\ref{prop:reduced-slab}]
		For $0\leq m\leq M_0$ and $(k,j)\in\mathcal J$ satisfying \eqref{eq:dyadic-output-range}, we first prove
		\begin{equation}
			\sum_{k_1,k_2}2^{2k_+-(1/2-\delta)k_-} \|Q_{jk}\mathcal T_{m;k}^{\mu\nu} [\ff_{1,k_1}^\mu,\ff_{2,k_2}^\nu]\|_{B_j} \lesssim_{M_0}2^{-\gamma m}.
			\label{eq:bounded-slabs}
		\end{equation}
		By Propositions~\ref{prop:elementary-frequency-reductions} and~\ref{prop:approx-finite-speed}, it suffices to sum over $(k_1,k_2)\in\mathcal I_{m,j}$ satisfying \eqref{eq:output-reduction-box}. As above, $(1-\delta^2/3)j<(1+\delta^2/3)M_0+C_2$, so $j,k_1,k_2$ range over bounded sets by \eqref{eq:balanced-input-set}. Summing \eqref{eq:unified-slab-bound} over these pairs proves \eqref{eq:bounded-slabs}.
		
		For $m>M_0$, Proposition~\ref{prop:reduced-slab} and \eqref{eq:outer-frequency-count} bound the contribution of the pairs satisfying \eqref{eq:geometric-region} by
		\[
		C_{N_0,\delta}(1+m)^2\,2^{-2\gamma m}\lesssim 2^{-\gamma m}.
		\]
		We apply Proposition~\ref{prop:elementary-frequency-reductions} to the sum over pairs outside $\mathcal I_{m,j}$ and Proposition~\ref{prop:approx-finite-speed} to the sum over pairs in $\mathcal I_{m,j}$ satisfying \eqref{eq:approx-finite-speed-range}. Together with \eqref{eq:bounded-slabs}, this bounds the sum for the normalized inputs by $C2^{-\gamma m}$ for every $m\geq0$. Since $\partial^{\alpha_i}f^\pm=\varepsilon_1\ff_i^\pm$ for $i=1,2$, bilinearity of $\mathcal T^{\mu\nu}_{m;k}$ gives the factor $\varepsilon_1^2$ in \eqref{eq:nonlinear-target}.
	\end{proof}
	
	Sections~\ref{sec:large-modulation} and \ref{sec:resonant-estimates} are devoted to the proof of Proposition~\ref{prop:reduced-slab}.
	
	\section{Large modulation estimates}
	\label{sec:large-modulation}
	
	We estimate the large-modulation contribution in Proposition~\ref{prop:reduced-slab} by integrating by parts in time. Throughout Sections~\ref{sec:large-modulation} and~\ref{sec:resonant-estimates}, we fix $m>M_0$, $(k,j)\in\mathcal J$, and $(k_1,k_2)\in\mathbb Z^2$ satisfying \eqref{eq:geometric-region}.
	
	\subsection{Modulation decomposition and the normal form}
	\label{subsec:modulation-decomposition}
	
	For $m>M_0$, set
	\begin{equation}
		l_-:=\left\lfloor-\left(1-\frac\delta4\right)m\right\rfloor, \qquad l_0:=-C_2.
		\label{eq:lowest-phase-index}
	\end{equation}
	We refer to $l\geq l_0$ as large modulation and to $l_-\leq l<l_0$ as small modulation.  Since $m>M_0\geq2C_2$, we have $l_-<l_0$.
	
	Using the dyadic cutoffs from Section~\ref{subsec:dyadic-localization}, define
	\begin{equation}
		\varphi_l^{[l_-,\infty)}(r) :=
		\begin{cases}
			\varphi_l(r),&l>l_-,\\
			\varphi_{\leq l_-}(r),&l=l_-.
		\end{cases}
		\label{eq:truncated-phase-cutoffs}
	\end{equation}
	For $l\geq l_-$, define
	\[
	\mathcal F\{\mathcal T^{\mu\nu}_{m,l;k}[F,G]\}(\xi) :=\varphi_{[k-4,k+4]}(\xi)\int_0^t q_m(s)\int e^{is\Phi_{\mu\nu}}\fm_{\mu\nu}\varphi_l^{[l_-,\infty)}(\Phi_{\mu\nu}) \widehat F(s,\xi-\eta)\widehat G(s,\eta)\dd\eta\dd s.
	\]
	The cutoffs in \eqref{eq:truncated-phase-cutoffs} form a partition of unity, so
	\[
	\mathcal T^{\mu\nu}_{m;k}[F,G]=\sum_{l\geq l_-}\mathcal T^{\mu\nu}_{m,l;k}[F,G].
	\]
	
	At $l=l_-$, the cutoff includes zero modulation, so we do not integrate by parts in $s$. For $l>l_-$, we have $|\Phi_{\mu\nu}|^{-1}\approx2^{-l}$ on the support of the cutoff. At large modulation, we have $\sum_{l\geq l_0}2^{-l}=2^{C_2+1}\lesssim_{C_2}1$.
	
	For $l>l_-$, $s\in\RR$, and $F,G$ with Fourier supports in $\operatorname{supp}\varphi_{[k_1-2,k_1+2]}$ and $\operatorname{supp}\varphi_{[k_2-2,k_2+2]}$, respectively, define
	\begin{equation}
		\begin{split}
			\mathcal F\{\widetilde{\mathcal I}_{l,s}^{\mu\nu}[F,G]\}(\xi) :=\varphi_{[k-4,k+4]}(\xi) \int e^{i s\Phi_{\mu\nu}(\xi,\eta)}\fm_{\mu\nu}(\xi,\eta) \frac{\varphi_l(\Phi_{\mu\nu}(\xi,\eta))} {\Phi_{\mu\nu}(\xi,\eta)} \widehat F(\xi-\eta)\widehat G(\eta)\dd\eta.
		\end{split}
		\label{eq:average-normal-form-operator}
	\end{equation}
	
	For time-dependent inputs $F,G$ with these Fourier supports, we collect the upper endpoint term and the term with $q_m'$ in the operator
	\begin{equation}
		\mathcal A^{\mu\nu}_{m,l;k}[F,G] :=\int_0^t q_m'(s)\widetilde{\mathcal I}_{l,s}^{\mu\nu}[F(s),G(s)]\dd s -q_m(t)\widetilde{\mathcal I}_{l,t}^{\mu\nu}[F(t),G(t)].
		\label{eq:normal-form-A}
	\end{equation}
	For the input pairs $(\partial_s F,G)$ and $(F,\partial_s G)$, we use
	\[
	\mathcal B^{\mu\nu}_{m,l;k}[F,G] :=\int_0^t q_m(s)\widetilde{\mathcal I}_{l,s}^{\mu\nu}[F(s),G(s)]\dd s.
	\]
	
	For every $m>M_0$ with $q_m\not\equiv0$ and every $l>l_-$, integration by parts in $s$, using $q_m(0)=0$, gives
	\begin{equation}
		\mathcal T^{\mu\nu}_{m,l;k}[\ff_{1,k_1}^\mu,\ff_{2,k_2}^\nu] =i\mathcal A^{\mu\nu}_{m,l;k}[\ff_{1,k_1}^\mu,\ff_{2,k_2}^\nu] +i\mathcal B^{\mu\nu}_{m,l;k}[\partial_s \ff_{1,k_1}^{\mu},\ff_{2,k_2}^{\nu}] +i\mathcal B^{\mu\nu}_{m,l;k}[\ff_{1,k_1}^{\mu},\partial_s \ff_{2,k_2}^{\nu}].
		\label{eq:normal-form-identity}
	\end{equation}
	
	Take $\chi(u)=\varphi_0(u)/u$, extended by zero near $u=0$. Applying $P_k$ in \eqref{eq:average-normal-form-operator} and using \eqref{eq:scalar-modulation-average-identity}, we obtain
	\begin{equation}
		P_k\widetilde{\mathcal I}_{l,s}^{\mu\nu}[F,G]
		=2^{-l}\int_{\RR}\widehat\chi(\rho)\,\mathcal U_{s+2^{-l}\rho,\fm}[F,G]\dd\rho,
		\label{eq:normal-form-inversion}
	\end{equation}
	where $\mathcal U$ is defined in \eqref{eq:eta-operator} with $\Phi=\Phi_{\mu\nu}$ and $\fm$ as in Section~\ref{subsec:quadratic-multipliers}. For $s\in I_m$ and $|\rho|\leq2^{m+l-3}$, we have $t'=s+2^{-l}\rho\in[2^{m-3},2^{m+2}]$. For $l\geq l_0$, we have $m+l\geq m-C_2\geq m/2$. The rapid decay of $\widehat\chi$ therefore implies, for every $M\geq1$,
	\begin{equation}
		\sum_{l\geq l_0}2^{-l}\int_{|\rho|>2^{m+l-3}}|\widehat\chi(\rho)|\dd\rho \lesssim_{C_2,M}2^{-Mm}.
		\label{eq:large-modulation-rho-tail}
	\end{equation}
	
	The following proposition is proved at the end of this section.
	
	\begin{proposition}
		\label{prop:large-modulation}
		The large-modulation contribution satisfies
		\[
		\sum_{l\geq l_0}2^{2k_+-(1/2-\delta)k_-} \left\|Q_{jk}\mathcal T^{\mu\nu}_{m,l;k} [\ff_{1,k_1}^\mu,\ff_{2,k_2}^\nu]\right\|_{B_j} \lesssim 2^{-2\gamma m}.
		\]
	\end{proposition}
	\subsection{The quadratic normal-form term}
	\label{subsec:normal-form}
	
	\begin{proposition}
		\label{prop:quadratic-term}
		The quadratic normal-form term satisfies
		\[
		\sum_{l\geq l_0} 2^{2k_+-(1/2-\delta)k_-}\|Q_{jk}\mathcal A^{\mu\nu}_{m,l;k}[\ff_{1,k_1}^\mu,\ff_{2,k_2}^\nu]\|_{B_j} \lesssim 2^{-2\gamma m}.
		\]
	\end{proposition}
	
	\begin{proof}
		By \eqref{eq:strong-output-bound}, \eqref{eq:time-cutoffs}, and \eqref{eq:normal-form-A}, it suffices to prove, uniformly for $s\in I_m$,
		\[
		\sum_{l\geq l_0}2^{2k_+-(1/2-\delta)k_-+(1+\delta)j} \|Q_{jk}\widetilde{\mathcal I}_{l,s}^{\mu\nu} [\ff_{1,k_1}^\mu(s),\ff_{2,k_2}^\nu(s)]\|_{L^2} \lesssim2^{-2\gamma m}.
		\]
		Exchanging the inputs if necessary, we may assume $k_1\leq k_2$. By \eqref{eq:condensate-quadratic-symbol-bound}, we have $\|\fm\|_{\mathcal S^\infty}\lesssim2^{(k_2)_-+2(k_2)_+}$. We use \eqref{eq:normal-form-inversion} to estimate the sum over $l$.
		For $|\rho|>2^{m+l-3}$, both inputs are bounded in $L^2$, so \eqref{eq:fourier-volume} gives
		\[
		\|\mathcal U_{s+2^{-l}\rho,\fm}[\ff_{1,k_1}^\mu(s),\ff_{2,k_2}^\nu(s)]\|_{L^2}\lesssim 2^{3k/2}\|\fm\|_{\mathcal S^\infty}.
		\]
		By \eqref{eq:dyadic-support-relations} and \eqref{eq:geometric-region}, we have $k_+\leq\delta^2m+10$. Using $(-k)_+\leq j$ and the bound for $\|\fm\|_{\mathcal S^\infty}$ above, we obtain
		\begin{equation}
			2^{2k_+-(1/2-\delta)k_-+(1+\delta)j}\|\fm\|_{\mathcal S^\infty} \lesssim 2^{3j/2+2k_++2\max(k_1,k_2,0)}\lesssim_{C_2}2^{2m}.
			\label{eq:large-modulation-weighted-symbol}
		\end{equation}
		Taking $M=5$ in \eqref{eq:large-modulation-rho-tail}, we bound the contribution of this range by $C2^{2m+3k/2-5m}\lesssim 2^{-2m}$.
		
		For $|\rho|\leq2^{m+l-3}$, we have $t'=s+2^{-l}\rho\approx2^m$. Applying \eqref{eq:profile-Lp} with $p=3$ to $\ff_{1,k_1}^{\mu}(s)$ and with $p=4$ to $\ff_{2,k_2}^{\nu}(s)$, we get
		\[
		\|e^{-\mu it'H}\ff_{1,k_1}^{\mu}(s)\|_{L^3}\lesssim2^{-m/2-2(k_1)_+},\qquad \|e^{-\nu it'H}\ff_{2,k_2}^{\nu}(s)\|_{L^4}\lesssim2^{-3m/4-3(k_2)_-/4-2(k_2)_+}.
		\]
		Combining these bounds with \eqref{eq:bilinear-output-bernstein} for $(p,q)=(3,4)$, we obtain
		\begin{align*}
			\|\mathcal U_{t',\fm}[\ff_{1,k_1}^\mu(s),\ff_{2,k_2}^\nu(s)]\|_{L^2}
			&\lesssim 2^{k/4}\|\fm\|_{\mathcal S^\infty}\|e^{-\mu it'H}\ff_{1,k_1}^\mu(s)\|_{L^3}\|e^{-\nu it'H}\ff_{2,k_2}^\nu(s)\|_{L^4}\\
			&\lesssim 2^{k/4-5m/4-2(k_1)_++(k_2)_-/4}.
		\end{align*}
		Integrating against $|\widehat\chi(\rho)|$ and summing $2^{-l}$ over $l\geq l_0$, we bound this part of the weighted sum by
		\[
		C2^{-5m/4+(1+\delta)j+2k_+-(1/2-\delta)k_-+k/4-2(k_1)_++(k_2)_-/4}.
		\]
		For $k\geq0$, we have $k\leq\delta^2m+10$ and $j\leq(1+\delta^2)m+C_2$. Thus the preceding expression is $\lesssim_{C_2}2^{[-1/4+\delta+(13/4)\delta^2+\delta^3]m}\lesssim 2^{-2\gamma m}$.
		
		For $k<0$, \eqref{eq:dyadic-support-relations} implies $(k_2)_+\leq(k_1)_++10$. Since $-k<(1-\delta^2)j$ and $j\leq m+(k_2)_++C_2$, we have
		\[
		(1+\delta)j-(1/4-\delta)k \leq \big[5/4-(1/4-\delta)\delta^2\big]j \leq \big[5/4-(1/4-\delta)\delta^2\big]m+5(k_2)_+/4+C.
		\]
		The factor $2^{5(k_2)_+/4-2(k_1)_+}$ is bounded. This leaves $C2^{-(1/4-\delta)\delta^2m}\lesssim 2^{-2\gamma m}$, since $\delta=10^{-2}$ and $\gamma=\delta^3$.
	\end{proof}
	
	\subsection{Terms with \texorpdfstring{$\partial_s f$}{a profile time derivative}}
	\label{subsec:cubic-normal-forms}
	
	We estimate the terms in \eqref{eq:normal-form-identity} in which $\partial_s$ falls on an input profile. For the term with $\partial_s$ on the second input, we make the change of variables $\eta\mapsto\xi-\eta$ and relabel the inputs so that the differentiated profile is the first argument.
	
	\begin{proposition}[Normal form with $\partial_s\ff_{1,k_1}^\mu$]
		\label{prop:grouped-remainder}
		We have
		\begin{equation}
			\sum_{l\geq l_0}2^{2k_+-(1/2-\delta)k_-} \bigl\|Q_{jk}\mathcal B^{\mu\nu}_{m,l;k} [\partial_s\ff_{1,k_1}^{\mu},\ff_{2,k_2}^{\nu}]\bigr\|_{B_j} \lesssim \varepsilon_1 2^{-2\gamma m}.
			\label{eq:grouped-remainder}
		\end{equation}
		The same bound holds if $\fm_{\mu\nu}(\xi,\eta)$ in \eqref{eq:average-normal-form-operator} is replaced by $\fm_{\nu\mu}(\xi,\xi-\eta)$, with $\partial_s$ still on the first input in \eqref{eq:grouped-remainder}.
	\end{proposition}
	
	\begin{proof}
		For all $s\in I_m$, \eqref{eq:commuted-full-source} gives
		\begin{equation}
			\|\partial_s\ff_{1,k_1}^{\mu}(s)\|_{L^2} \lesssim \varepsilon_1 2^{-2(k_1)_+}2^{-11m/8}.
			\label{eq:normal-form-full-source}
		\end{equation}
		For $|\rho|>2^{m+l-3}$ in \eqref{eq:normal-form-inversion}, we argue as in the proof of Proposition~\ref{prop:quadratic-term}. By \eqref{eq:fourier-volume}, \eqref{eq:large-modulation-rho-tail} with $M=5$, \eqref{eq:large-modulation-weighted-symbol}, and \eqref{eq:normal-form-full-source}, the contribution to \eqref{eq:grouped-remainder} is bounded by
		\[
		C\varepsilon_1 2^{m-11m/8+3k/2+2m-5m}\lesssim\varepsilon_1 2^{-2m}.
		\]
		
		For $|\rho|\leq2^{m+l-3}$, we have $t'=s+2^{-l}\rho\approx2^m$. Applying \eqref{eq:bilinear-output-bernstein} with $(p,q)=(2,\infty)$ and $(2,4)$, we obtain
		\begin{align*}
			&\|\mathcal U_{t',\fm}[\partial_s\ff_{1,k_1}^\mu(s),\ff_{2,k_2}^\nu(s)]\|_{L^2}\\
			&\quad\lesssim\|\fm\|_{\mathcal S^\infty}\|\partial_s\ff_{1,k_1}^\mu(s)\|_{L^2}
			\min\big\{\|e^{-\nu it'H}\ff_{2,k_2}^\nu(s)\|_{L^\infty},\,
			2^{3k/4}\|e^{-\nu it'H}\ff_{2,k_2}^\nu(s)\|_{L^4}\big\}.
		\end{align*}
		By \eqref{eq:dyadic-support-relations}, \eqref{eq:condensate-quadratic-symbol-bound}, and \eqref{eq:geometric-region}, we have for either ordering of the inputs
		\begin{equation}
			\|\fm\|_{\mathcal S^\infty}\lesssim 2^{2\delta^2m}\big(2^{k_-}+2^{(k_2)_-}\big).
			\label{eq:differentiated-input-symbol}
		\end{equation}
		Indeed, $k_+\leq\delta^2m+10$, and the last two terms in \eqref{eq:condensate-quadratic-symbol-bound} are bounded by $C2^{2\delta^2m+k_-}$. For the first term after exchanging the inputs, we use $2^{(k_1)_-}\lesssim2^{k_-}+2^{(k_2)_-}$.
		
		By \eqref{eq:direct-Linfty-envelope} and \eqref{eq:profile-Lp} with $p=4$, we have
		\[
		\|e^{-\nu it'H}\ff_{2,k_2}^\nu(s)\|_{L^\infty}
		+2^{(k_2)_-}\|e^{-\nu it'H}\ff_{2,k_2}^\nu(s)\|_{L^4}\lesssim 2^{-3m/4}.
		\]
		We use the $L^\infty$ bound with $2^{k_-}$ in \eqref{eq:differentiated-input-symbol} and the $L^4$ bound with $2^{(k_2)_-}$. By \eqref{eq:normal-form-full-source}, we get
		\begin{align*}
			&2^{2k_+-(1/2-\delta)k_-}
			\|\mathcal U_{t',\fm}[\partial_s\ff_{1,k_1}^\mu(s),\ff_{2,k_2}^\nu(s)]\|_{L^2}\\
			&\quad\lesssim\varepsilon_1 2^{(-17/8+2\delta^2)m+2k_+-(1/2-\delta)k_-}\big(2^{k_-}+2^{3k/4}\big)
			\lesssim\varepsilon_1 2^{(-17/8+2\delta^2)m+(11/4)k_+}.
		\end{align*}
		Integrating against $|q_m(s)\widehat\chi(\rho)|$ and summing $2^{-l}$ over $l\geq l_0$, we bound this part of \eqref{eq:grouped-remainder} by
		\[
		C\varepsilon_1 2^{(-9/8+2\delta^2)m+(1+\delta)j+(11/4)k_+}
		\lesssim_{C_2}\varepsilon_1 2^{[-1/8+\delta+(23/4)\delta^2+\delta^3]m}
		\lesssim\varepsilon_1 2^{-2\gamma m}.
		\]
		Here we used \eqref{eq:strong-output-bound}, $\|q_m\|_{L^1}\lesssim2^m$, $\sum_{l\geq l_0}2^{-l}\lesssim_{C_2}1$, $j\leq(1+\delta^2)m+C_2$, and $k_+\leq\delta^2m+10$.
	\end{proof}
	
	\begin{proof}[Proof of Proposition~\ref{prop:large-modulation}]
		Since $l\geq l_0>l_-$, we may apply \eqref{eq:normal-form-identity}. Proposition~\ref{prop:quadratic-term} controls the term with $\mathcal A^{\mu\nu}_{m,l;k}$. We apply Proposition~\ref{prop:grouped-remainder} to the two differentiated terms, exchanging the inputs when $\partial_s$ falls on $\ff_{2,k_2}^{\nu}$. Since $\varepsilon_1\leq1$, this proves Proposition~\ref{prop:large-modulation}.
	\end{proof}
	
	\section{Small modulation and space--time resonance}
	\label{sec:resonant-estimates}
	
	We now complete the proof of Proposition~\ref{prop:reduced-slab}. At small modulation, we first estimate the terms with $\max(j_1,j_2)>(1-3\delta^2)m$ for all choices of signs. We then integrate by parts in $\eta$ away from space resonance. This leaves only the $++$ interaction near $\mathcal R_{++}$.
	
	\subsection{Large spatial scales of the inputs}
	\label{subsec:large-input-scales}
	
	Fix $\mu,\nu=\pm$ and write $\Phi=\Phi_{\mu\nu}$. For $l_-\leq l<l_0$, we have $|\Phi|\leq2^{l+1}\leq2^{-C_2}\leq1/2$ on the support of the modulation cutoff by \eqref{eq:lowest-phase-index} and \eqref{eq:truncated-phase-cutoffs}. In particular, the $--$ term vanishes since $\Phi_{--}\geq3\sqrt2$.
	
	Let $r_1\leq r_2\leq r_3$ be as in Lemma~\ref{lem:phase-gap}. On the support of the modulation cutoff, this lemma implies $r_1r_3\gtrsim1$. Since $r_3\leq r_1+r_2\leq2r_2$, we also have $r_1r_2\gtrsim1$. Thus, by \eqref{eq:dyadic-support-relations} and \eqref{eq:geometric-region}, it suffices to consider $(k,k_1,k_2)$ satisfying
	\begin{equation}
		k_1+k_2\geq-C,\qquad k+\max(k_1,k_2)\geq-C,\qquad |k|\leq\delta^2m+C.
		\label{eq:small-modulation-indices}
	\end{equation}
	
	By \eqref{eq:atom-moments}, for $s\in I_m$ and $i=1,2$, we have
	\begin{equation}
		\big\|\partial_\xi^\alpha\widehat{\ff_{i,j_i,k_i}^{\pm}}(s)\big\|_{L^2_\xi} \lesssim_\alpha 2^{|\alpha|j_i}2^{-2(k_i)_+-(1-\delta)j_i}.
		\label{eq:intermediate-profile-derivative}
	\end{equation}
	
	For $\fm$ as in Section~\ref{subsec:quadratic-multipliers}, we have
	\begin{equation}
		|\partial_\eta^\alpha\fm(\xi,\eta)|\lesssim_\alpha 2^{2\max(k_1,k_2,0)-|\alpha|\min(k_1,k_2,0)}.
		\label{eq:condensate-small-modulation-symbol}
	\end{equation}
	\eqref{eq:condensate-small-modulation-symbol} follows by the same rescaling as in \eqref{eq:condensate-quadratic-symbol-bound}, since each $\eta$-derivative at fixed $\xi$ costs at most a factor of $C2^{-\min(k_1,k_2,0)}$. Note that $2^{-\min(k_1,k_2,0)}\leq2^{\max(j_1,j_2)}$.
	
	We claim that
	\begin{equation}
		\begin{aligned}
			&\sum_{j_1,j_2}\sum_{l=l_-}^{l_0-1}2^{2k_+-(1/2-\delta)k_-} \big\|Q_{jk}\mathcal T^{\mu\nu}_{m,l;k}[\ff^\mu_{1,j_1,k_1},\ff^\nu_{2,j_2,k_2}]\big\|_{B_j}\\
			&\qquad\lesssim(1+m)2^{m+(1+\delta)j+(11/2)\max(k_1,k_2,0)}\lesssim2^{3m}.
		\end{aligned}
		\label{eq:mixed-naive-normalization}
	\end{equation}
	For the first inequality in \eqref{eq:mixed-naive-normalization}, we apply \eqref{eq:strong-output-bound} and \eqref{eq:fourier-volume} at fixed $s$ and sum over $j_1,j_2$ using \eqref{eq:intermediate-profile-derivative} with $\alpha=0$. Here, by \eqref{eq:dyadic-support-relations} and \eqref{eq:condensate-small-modulation-symbol}, we have
	\[
	2^{2k_+-(1/2-\delta)k_-+3k/2}\|\fm\|_{L^\infty}\lesssim 2^{(11/2)\max(k_1,k_2,0)}.
	\]
	We also used $\|q_m\|_{L^1}\lesssim2^m$ and $l_0-l_-\lesssim1+m$. The second inequality follows from \eqref{eq:geometric-region}.
	
	\begin{proposition}
		\label{prop:direct-low-modulation}
		For $\mu,\nu=\pm$, we have
		\begin{equation}
			\sum_{l=l_-}^{l_0-1}\sum_{\max(j_1,j_2)>(1-3\delta^2)m}
			2^{2k_+-(1/2-\delta)k_-}
			\big\|Q_{jk}\mathcal T^{\mu\nu}_{m,l;k}[\ff^\mu_{1,j_1,k_1},\ff^\nu_{2,j_2,k_2}]\big\|_{B_j}
			\lesssim_{C_2}2^{-\delta m/4}.
			\label{eq:direct-low-modulation-bound}
		\end{equation}
	\end{proposition}
	
	\begin{proof}
		We apply \eqref{eq:scalar-modulation-average-identity} with $\chi=\varphi$ for $l=l_-$ and $\chi=\varphi_0$ for $l>l_-$. The phase factor becomes $e^{it'\Phi}$ with $t'=s+2^{-l}\rho$, while the inputs are evaluated at $s$. Since $|e^{it'\Phi}|=1$, the proof of \eqref{eq:mixed-naive-normalization} gives the same bound uniformly in $\rho$. Thus, by $m+l\geq\delta m/8$ and the rapid decay of $\widehat\chi$, the contribution of $|\rho|>2^{m+l-3}$ to \eqref{eq:direct-low-modulation-bound} is $O_{M,\delta}(2^{-Mm})$ for every $M\geq1$. On the remaining range, $t'\in[2^{m-3},2^{m+2}]$ for $s\in I_m$.
		
		The restrictions in \eqref{eq:small-modulation-indices} concern only the indices $k,k_1,k_2$ and hence still hold after Fourier inversion. Fix $l_-\leq l<l_0$ and suppose first that $j_1\geq j_2$. At fixed $s,t'$, we apply \eqref{eq:large-J-strong-Lp} to the first input and sum over $j_2\leq j_1$ using \eqref{eq:large-J-summed-L24}. The same bounds hold for either sign by conjugation. Thus
		\[
		\begin{aligned}
			&\sum_{j_1>(1-3\delta^2)m}\sum_{j_2\leq j_1}
			\|e^{-\mu it'H}\ff^\mu_{1,j_1,k_1}(s)\|_{L^{24/11}}
			\|e^{-\nu it'H}\ff^\nu_{2,j_2,k_2}(s)\|_{L^{24}}\\
			&\quad\lesssim 2^{-15(k_1)_+/8-(9/8+3\delta)(k_2)_-}
			2^{-(1+\delta/2)m}\sum_{j_1>(1-3\delta^2)m}2^{-(1+\delta)j_1}\\
			&\quad\lesssim 2^{-(1+\delta/2)m-(1+\delta)(1-3\delta^2)m}.
		\end{aligned}
		\]
		In the last inequality, we used $-(k_2)_-\leq(k_1)_++C$ from \eqref{eq:small-modulation-indices} and $9/8+3\delta<15/8$. For $j_2>j_1$, we interchange the two inputs.
		
		We now apply \eqref{eq:strong-output-bound} and \eqref{eq:bilinear-kernel-bound}, sum the individual norms as above, and integrate in $\rho$ and $s$. Since $\|\widehat\chi\|_{L^1}\lesssim1$ and $\|q_m\|_{L^1}\lesssim2^m$, we obtain
		\begin{equation}
			\begin{aligned}
				&\sum_{\max(j_1,j_2)>(1-3\delta^2)m}2^{2k_+-(1/2-\delta)k_-}
				\big\|Q_{jk}\mathcal T^{\mu\nu}_{m,l;k}[\ff^\mu_{1,j_1,k_1},\ff^\nu_{2,j_2,k_2}]\big\|_{B_j}\\
				&\quad\lesssim 2^{2k_+-(1/2-\delta)k_-+(1+\delta)[j-(1-3\delta^2)m]-\delta m/2}
				\|\fm\|_{\mathcal S^\infty}+2^{-10m}\\
				&\quad\lesssim_{C_2} 2^{[-\delta/2+(8+4\delta)\delta^2]m}+2^{-10m}
				\lesssim_{C_2}2^{-\delta m/3}.
			\end{aligned}
			\label{eq:mixed-large-J-holder-budget}
		\end{equation}
		For the second inequality, we used \eqref{eq:condensate-quadratic-symbol-bound}, \eqref{eq:geometric-region}, and \eqref{eq:small-modulation-indices}, which imply
		\[
		2^{2k_+-(1/2-\delta)k_-}\lesssim 2^{2\delta^2m},\qquad
		\|\fm\|_{\mathcal S^\infty}\lesssim 2^{2\delta^2m},\qquad
		j\leq(1+\delta^2)m+C_2.
		\]
		Summing \eqref{eq:mixed-large-J-holder-budget} over the $O(1+m)$ values of $l$, including $l=l_-$, proves \eqref{eq:direct-low-modulation-bound}.
	\end{proof}
	
	\subsection{Reduction to the resonant region}
	\label{subsec:retained-resonance}
	
	It remains to consider
	\begin{equation}
		l_-\leq l<l_0,\qquad \max(j_1,j_2)\leq(1-3\delta^2)m.
		\label{eq:resonant-region}
	\end{equation}
	For each $(j_1,j_2)$ in \eqref{eq:resonant-region}, we split the integral according to the size of $|\nabla_\eta\Phi|$. In $\mathrm R_{m,l}$ and $\mathrm{NR}_{m,l}$ we suppress the signs, the frequency indices, and the dependence on $j_1,j_2$ through $\kappa$. Set
	\begin{equation}
		\kappa:=2^{\delta^2m} \bigl(2^{-m/2}+2^{\max(j_1,j_2)-m}\bigr)\lesssim 2^{-2\delta^2m}.
		\label{eq:NR-kappa}
	\end{equation}
	For $F,G$ with Fourier supports in $\operatorname{supp}\varphi_{[k_1-2,k_1+2]}$ and $\operatorname{supp}\varphi_{[k_2-2,k_2+2]}$, respectively, we define
	\begin{equation}
		\begin{aligned}
			\mathcal F\{\mathrm{R}_{m,l}[F,G]\}(\xi) :={}&\varphi_{[k-4,k+4]}(\xi)\int_0^t q_m(s)\int_{\RR^3}e^{is\Phi} \varphi_l^{[l_-,\infty)}(\Phi)\fm_{\mu\nu}(\xi,\eta)\\
			&\qquad{}\times\varphi\!\left(\frac{|\nabla_\eta\Phi|}{\kappa}\right) \widehat F(s,\xi-\eta)\widehat G(s,\eta)\dd\eta\dd s.
		\end{aligned}
		\label{eq:R-atomic-definition}
	\end{equation}
	We define $\mathrm{NR}_{m,l}[F,G]$ by replacing $\varphi(|\nabla_\eta\Phi|/\kappa)$ with $1-\varphi(|\nabla_\eta\Phi|/\kappa)$ in \eqref{eq:R-atomic-definition}. Thus,
	\begin{equation}
		\mathcal T_{m,l;k}^{\mu\nu}[F,G]=\mathrm R_{m,l}[F,G]+\mathrm{NR}_{m,l}[F,G].
		\label{eq:R-NR-identity}
	\end{equation}
	
	After Fourier inversion of the modulation cutoff, the symbols for $P_k\mathrm{R}_{m,l}$ and $P_k\mathrm{NR}_{m,l}$ are, respectively,
	\begin{equation}
		\fm(\xi,\eta)\varphi\!\left(\frac{|\nabla_\eta\Phi|}{\kappa}\right),\qquad \fm(\xi,\eta)\left[1-\varphi\!\left(\frac{|\nabla_\eta\Phi|}{\kappa}\right)\right],
		\label{eq:small-modulation-symbol}
	\end{equation}
	where $\fm$ is $\fm_{\mu\nu}$ with the frequency cutoffs from Section~\ref{subsec:quadratic-multipliers}.
	
	\begin{proposition}
		\label{prop:gradient-remainder}
		For every $M\geq1$, we have
		\begin{equation}
			\sum_{l=l_-}^{l_0-1}\sum_{\max(j_1,j_2)\leq(1-3\delta^2)m}
			2^{2k_+-(1/2-\delta)k_-}
			\big\|Q_{jk}\mathrm{NR}_{m,l}[\ff_{1,j_1,k_1}^\mu,\ff_{2,j_2,k_2}^\nu]\big\|_{B_j}
			\lesssim_M 2^{-Mm}.
			\label{eq:NR-lower-closure}
		\end{equation}
	\end{proposition}
	
	\begin{proof}
		For $|\rho|\leq2^{m+l-3}$ in \eqref{eq:scalar-modulation-average-identity}, we have $t'=s+2^{-l}\rho\approx2^m$. On the support of the second symbol in \eqref{eq:small-modulation-symbol}, we have $|\nabla_\eta\Phi|\geq\kappa$. To apply Lemma~\ref{lem:scalar-nonstationary-phase}, we write $t'\Phi=\Lambda\phi$ with $\phi=2\Phi/\kappa$, $\Lambda=t'\kappa/2$, and $\epsilon=\kappa$. Then $|\nabla_\eta\phi|\geq1$ in a neighborhood of the support. Since $\kappa\leq1$ and all derivatives of $H$ of order at least two are bounded, we have $|\partial_\eta^\alpha\phi|\lesssim_\alpha\kappa^{-1}\leq\kappa^{1-|\alpha|}$ for $|\alpha|\geq2$.
		
		Each $\eta$-derivative falling on $1-\varphi(|\nabla_\eta\Phi|/\kappa)$ costs at most $C\kappa^{-1}$. By \eqref{eq:intermediate-profile-derivative} and \eqref{eq:condensate-small-modulation-symbol}, a derivative on either input or on $\fm$ costs at most $C2^{\max(j_1,j_2)}$. Thus, by \eqref{eq:NR-kappa}, each integration by parts gains a factor bounded by
		\[
		(t'\kappa)^{-1}(1+2^{\max(j_1,j_2)}+\kappa^{-1}) \lesssim 2^{-m}(2^{\max(j_1,j_2)}\kappa^{-1}+\kappa^{-2})\lesssim2^{-\delta^2m}.
		\]
		After $M_\eta$ integrations by parts, we apply the Fourier volume bound in Lemma~\ref{lem:bilinear-L2}\textup{(ii)} to the differentiated inputs, whose frequency supports are unchanged.
		
		For $|\rho|>2^{m+l-3}$, we apply Lemma~\ref{lem:bilinear-L2}\textup{(ii)} at fixed $t'$ and use the rapid decay of $\widehat\varphi$ and $\widehat\varphi_0$. Combining the two bounds and integrating in $s$, we obtain, for integers $M_\eta,M_\rho\geq1$,
		\begin{equation}
			\begin{aligned}
				&\big\|Q_{jk}\mathrm{NR}_{m,l}[\ff_{1,j_1,k_1}^\mu,\ff_{2,j_2,k_2}^\nu]\big\|_{L^2}\\
				&\quad\lesssim_{M_\eta,M_\rho} 2^{m+2\max(k_1,k_2,0)+\frac32\min(k,k_1,k_2)} \bigl[2^{-M_\eta\delta^2m}+2^{-M_\rho(m+l)}\bigr]\prod_{i=1}^2 2^{-2(k_i)_+-(1-\delta)j_i}.
			\end{aligned}
			\label{eq:NR-atomic-bound}
		\end{equation}
		We apply \eqref{eq:strong-output-bound} and sum \eqref{eq:NR-atomic-bound} as in the proof of \eqref{eq:mixed-naive-normalization}. Since $m+l\geq\delta m/8$, the left-hand side of \eqref{eq:NR-lower-closure} is
		\[
		\lesssim_{M_\eta,M_\rho}2^{3m}\bigl(2^{-M_\eta\delta^2m}+2^{-M_\rho\delta m/8}\bigr) \lesssim_M2^{-Mm}
		\]
		when $M_\eta\delta^2,M_\rho\delta/8>M+4$.
	\end{proof}
	
	We now locate the support of the remaining terms. Here we use the modulation cutoff before Fourier inversion.
	
	\begin{lemma}
		\label{lem:small-J-localization}
		Assume \eqref{eq:geometric-region} and \eqref{eq:resonant-region}. If $\mu=-\nu$, then $\mathrm R_{m,l}$ vanishes. If $\mu=\nu=+$, then on the support of the integrand in \eqref{eq:R-atomic-definition} we have
		\begin{equation}
			|\eta-\xi/2|\lesssim\kappa,\qquad \bigl||\xi|-2^{3/4}\bigr|\lesssim2^l+\kappa^2.
			\label{eq:R-retained-support}
		\end{equation}
		In particular, $\eta$ and $\xi-\eta$ lie near the input sphere $|\zeta|=2^{-1/4}$, away from $\operatorname{supp}A_{\geq1}$.
	\end{lemma}
	
	\begin{proof}
		By \eqref{eq:eta-phase-gradient} and the oddness of $\nabla H$, we have
		\[
		\nabla_\eta\Phi=\nabla H\bigl(\mu(\xi-\eta)\bigr)-\nabla H(\nu\eta).
		\]
		Since $|\Phi|\leq1/2$, Lemma~\ref{lem:phase-gap} and the triangle inequality imply $\max(|\xi-\eta|,|\eta|)\gtrsim1$. Thus at least one of the two gradients above has magnitude $\gtrsim1$. Since their difference is $O(\kappa)$ by \eqref{eq:R-atomic-definition} and $\kappa\ll1$, the segment joining them stays uniformly away from the origin. By \eqref{eq:hessian-eigenvalues}, the derivative of $(\nabla H)^{-1}$ is uniformly bounded on this segment. Hence
		\[
		|\mu(\xi-\eta)-\nu\eta|\lesssim|\nabla_\eta\Phi|\lesssim\kappa.
		\]
		For $\mu=-\nu$, the left-hand side is $|\xi|$. By \eqref{eq:small-modulation-indices} and \eqref{eq:NR-kappa}, this implies
		\[
		2^{-\delta^2m}\lesssim 2^k\approx|\xi|\lesssim\kappa\lesssim2^{-2\delta^2m},
		\]
		which is impossible for $m>M_0$ with $M_0$ sufficiently large.
		
		For $\mu=\nu=+$, we get $|\eta-\xi/2|\lesssim\kappa$. Since $\nabla_\eta\Phi_{++}(\xi,\xi/2)=0$ and $D^2H$ is bounded, Taylor's formula gives
		\[
		|p(\xi)|=|\Phi_{++}(\xi,\xi/2)|\lesssim|\Phi_{++}(\xi,\eta)|+|\eta-\xi/2|^2
		\lesssim2^l+\kappa^2\lesssim 2^{-C_2}+2^{-4\delta^2m}\ll1.
		\]
		By \eqref{eq:hessian-eigenvalues}, we have $h'(r)-h'(r/2)>0$ for $r>0$. Thus $p(r\omega)=h(r)-2h(r/2)$ is strictly increasing in $r$. Since its zero at $r=2^{3/4}$ is simple by Section~\ref{subsec:resonance-geometry}, we obtain $\bigl||\xi|-2^{3/4}\bigr|\lesssim|p(\xi)|$. This proves \eqref{eq:R-retained-support}. The assertion about the input frequencies follows since both $\eta$ and $\xi-\eta$ are within $O(\kappa)$ of $\xi/2$.
	\end{proof}
	
	\subsection{The \texorpdfstring{$++$}{++} interaction near space--time resonance}
	
	We now estimate the contribution of $\mathrm R_{m,l}$ for $\mu=\nu=+$. We write $\Phi=\Phi_{++}$ and omit the $+$ superscripts on the inputs. By Lemma~\ref{lem:small-J-localization}, all three frequencies lie in fixed annuli on the support of the integrand in \eqref{eq:R-atomic-definition}. Thus, choosing $C_2$ sufficiently large and using \eqref{eq:geometric-region}, we may assume
	\begin{equation}
		|k|+|k_1|+|k_2|\leq C_2,\qquad j\leq m+2C_2.
		\label{eq:retained-bounded-frequencies}
	\end{equation}
	In particular, $2^{2k_+-(1/2-\delta)k_-}\approx_{C_2} 2^{2k_+}$.
	
	\begin{proposition}[Small-modulation estimate near $\mathcal R_{++}$]
		\label{prop:resonant-small-modulation}
		Assume \eqref{eq:retained-bounded-frequencies}. Then
		\begin{equation}
			\sum_{l=l_-}^{l_0-1} \sum_{\max(j_1,j_2)\leq(1-3\delta^2)m} 2^{2k_+}\bigl\|Q_{jk}\mathrm{R}_{m,l} [\ff_{1,j_1,k_1},\ff_{2,j_2,k_2}]\bigr\|_{B_j} \lesssim2^{-\delta m/10}.
			\label{eq:resonant-small-modulation-bound}
		\end{equation}
	\end{proposition}
	
	\begin{proof}
		Exchanging the inputs if necessary, we may assume $j_1\geq j_2$. We first prove an almost orthogonality estimate in time (for related arguments, see~\cite[Lemma~4.13]{IonescuPausader2014} and~\cite[Section~3.4.1]{CuiShi2026}). For $l\leq l_-+j_1$, we apply it directly. For $l>l_-+j_1$, we integrate by parts in $s$ and apply it to the terms in which $\partial_s$ falls on an input.
		
		Set $g_i(s)=\chi_{\mathrm I}(D)\ff_{i,j_i,k_i}(s)$, where $\chi_{\mathrm I}$ is a fixed smooth radial cutoff supported where $\bigl||\zeta|-2^{-1/4}\bigr|\ll1$, with $\operatorname{supp}\chi_{\mathrm I}\cap\operatorname{supp}A_{\geq1}=\varnothing$. By Lemma~\ref{lem:small-J-localization}, we may take $\chi_{\mathrm I}(\eta)=\chi_{\mathrm I}(\xi-\eta)=1$ on the support of the integrand in \eqref{eq:R-atomic-definition}. For $g_i$, we use \eqref{eq:FG-atom-moments} with $\chi_{\mathrm I}(D)$ in place of $A_{\leq0}$. For $\partial_s g_i$, we use \eqref{eq:reprojected-atom-bounds} and \eqref{eq:commuted-full-source}. Thus, for $s\in I_m$ and $|\beta|\leq3$, we obtain
		\begin{equation}
			\begin{aligned}
				\|\partial_\zeta^\beta\widehat g_i(s)\|_{L^2} &\lesssim_\beta 2^{|\beta|j_i-(1+\delta)j_i},\\
				\|\partial_\zeta^\beta\partial_s\widehat g_i(s)\|_{L^2} &\lesssim_\beta 2^{|\beta|j_i}\varepsilon_1^{-1}\|P_{k_i}\partial^{\alpha_i}\partial_s f(s)\|_{L^2} \lesssim_\beta\varepsilon_1 2^{|\beta|j_i-11m/8}.
			\end{aligned}
			\label{eq:resonant-cartesian-moments}
		\end{equation}
		
		As in the proof of Lemma~\ref{lem:small-J-localization}, the input cutoffs and $\varphi(|\nabla_\eta\Phi|/\kappa)$ imply
		\[
		|2\eta-\xi|\lesssim|\nabla_\eta\Phi|\lesssim\kappa.
		\]
		Since $\eta\in\operatorname{supp}\chi_{\mathrm I}$ and $\kappa\ll1$, we have
		\[
		\bigl||\xi|-2^{3/4}\bigr|\leq|\xi-2\eta|+2\bigl||\eta|-2^{-1/4}\bigr|\ll1.
		\]
		Fourier inversion of the modulation cutoff as in \eqref{eq:scalar-modulation-average-identity} leaves the input cutoffs and $\varphi(|\nabla_\eta\Phi|/\kappa)$ unchanged. Thus, for each $\rho$, the output lies near $|\xi|=2^{3/4}$, where $p'(|\xi|)\gtrsim1$.
		
		\emph{The amplitude and its radial derivative.}
		Write $\xi=r\omega$ and $y=\eta-\xi/2$. With $t'=s+2^{-l}\rho$ in \eqref{eq:scalar-modulation-average-identity}, we factor $e^{it'p(r)}$ out of the integral in $\eta$. For inputs $h_1,h_2$, we write the remaining amplitude as follows, suppressing its dependence on $\rho$.
		\[
		\begin{aligned}
			F(s,r,\omega)={}&\varphi_{[k-4,k+4]}(\xi) \int_{\RR^3}e^{it'[\Phi(\xi,\xi/2+y)-p(r)]}\fm_{++}(\xi,\xi/2+y)\\
			&\quad{}\times\varphi\!\left(\frac{|\nabla_\eta\Phi(\xi,\xi/2+y)|}{\kappa}\right) \widehat h_1(\xi/2-y)\widehat h_2(\xi/2+y)\dd y .
		\end{aligned}
		\]
		We differentiate in $r$ at fixed $s,\rho,\omega$, keeping $y$ fixed under the integral. If the inputs were exchanged to arrange $j_1\geq j_2$, the change $y\mapsto-y$ replaces $\fm_{++}(\xi,\xi/2+y)$ by $\fm_{++}(\xi,\xi/2-y)$. Suppose $\operatorname{supp}\widehat h_i\subseteq\operatorname{supp}\chi_{\mathrm I}$ and $\|\partial_\zeta^\beta\widehat h_i\|_{L^2}\lesssim_\beta2^{|\beta|j_i}M_i$ for $|\beta|\leq3$. For $|\rho|\leq2^{m+l-3}$, we claim
		\begin{equation}
			\sum_{b=0}^1 2^{-b(j_1+2\delta^2m)} \big\|\partial_r^b F(s,r,\omega)\big\|_{L^2_\xi} \lesssim 2^{-3m/2+3j_2/2}M_1M_2.
			\label{eq:resonant-radial-amplitude}
		\end{equation}
		To prove \eqref{eq:resonant-radial-amplitude}, we set $y=\kappa v$. By the bound for $|2\eta-\xi|$ above, we have $|v|=|2\eta-\xi|/(2\kappa)\lesssim1$ on the support of the integrand. The terms linear in $\kappa v$ cancel in the difference
		\[
		\Phi(\xi,\xi/2+\kappa v)-p(r)=2H(\xi/2)-H(\xi/2-\kappa v)-H(\xi/2+\kappa v).
		\]
		At fixed $\omega,v$, Taylor's formula therefore gives
		\[
		\big|\nabla_{\xi,v}^q[\nabla_\eta\Phi(\xi,\xi/2+\kappa v)]\big|\lesssim_q\kappa,\qquad \big|\nabla_{\xi,v}^q\partial_r[\Phi(\xi,\xi/2+\kappa v)-p(r)]\big|\lesssim_q\kappa^2
		\]
		for $q\geq0$.
		
		In $\partial_r F$, the derivative falls on the multiplier, the exponential, or one of the inputs. We insert smooth cutoffs in $\xi-\eta$ and $\eta$, supported near the input sphere and equal to one on $\operatorname{supp}\chi_{\mathrm I}$. We suppress these cutoffs in the following multiplier bound. With $\eta=\xi/2+\kappa v$, the multiplier is supported where $|\xi|\approx2^{3/4}$ and $|v|\lesssim1$. Its derivatives are uniformly bounded in these variables, so integration by parts in $(\xi,v)$ gives
		\[
		\left\|\partial_r^b\!\left[\varphi_{[k-4,k+4]}(\xi)\,\fm_{++}(\xi,\eta) \varphi\!\left(\frac{|\nabla_\eta\Phi(\xi,\eta)|}{\kappa}\right)\right]\right\|_{\mathcal S^\infty} \lesssim 1,\qquad b=0,1.
		\]
		Here $\partial_r$ is taken at fixed $\omega,v$ after setting $\eta=\xi/2+\kappa v$. We used the invariance of the $\mathcal S^\infty$-norm under invertible linear changes of variables.
		
		When $\partial_r$ falls on $e^{it'(\Phi-p)}$, we get the additional factor $it'\partial_r(\Phi-p)$. Since $t'\approx2^m$ and $|\nabla_{\xi,v}^q\partial_r(\Phi-p)|\lesssim_q\kappa^2$, the same argument bounds the $\mathcal S^\infty$-norm of the product of this factor and the multiplier by $C2^m\kappa^2$.
		
		When $\partial_r$ falls on an input, the chain rule at fixed $\omega,y$ gives
		\[
		\partial_r\widehat h_1(\xi/2-y)=\frac{\omega}{2}\cdot(\nabla_\zeta\widehat h_1)(\xi/2-y),\qquad \partial_r\widehat h_2(\xi/2+y)=\frac{\omega}{2}\cdot(\nabla_\zeta\widehat h_2)(\xi/2+y).
		\]
		On $\operatorname{supp}\chi_{\mathrm I}$, we have $|\zeta|\approx2^{-1/4}$. Since $t'\approx2^m$, Plancherel and \eqref{eq:dyadic-L1-Linfty} imply the following bounds for $|\beta|\leq1$.
		\[
		\begin{aligned}
			\big\|e^{-it'H}\mathcal F^{-1}\{\partial_\zeta^\beta\widehat h_1\}\big\|_{L^2} &\lesssim\|\partial_\zeta^\beta\widehat h_1\|_{L^2}\lesssim 2^{|\beta|j_1}M_1,\\
			\big\|e^{-it'H}\mathcal F^{-1}\{\partial_\zeta^\beta\widehat h_2\}\big\|_{L^\infty} &\lesssim 2^{-3m/2}\|x^\beta h_2\|_{L^1}\\
			&\lesssim 2^{-3m/2+3j_2/2}\big\|\langle2^{-j_2}x\rangle^2x^\beta h_2\big\|_{L^2}\\
			&\lesssim 2^{-3m/2+(3/2+|\beta|)j_2}M_2 .
		\end{aligned}
		\]
		The last inequality uses the moment bounds through order $|\beta|+2\leq3$.
		
		To apply \eqref{eq:bilinear-kernel-bound}, we write the exponential that remains after differentiation, with $\eta=\xi/2+y$, as
		\[
		e^{it'(\Phi-p)}=e^{it'(H(\xi)-p(r))}e^{-it'H(\xi-\eta)}e^{-it'H(\eta)}.
		\]
		The first factor preserves the $L^2_\xi$ norm. The other two are the Fourier multipliers for the flow $e^{-it'H}$ acting on the two inputs. By \eqref{eq:bilinear-kernel-bound} and the preceding estimates, for $b=0,1$ we obtain
		\[
		\begin{aligned}
			\big\|\partial_r^b F(s,r,\omega)\big\|_{L^2_\xi}
			&\lesssim (1+2^m\kappa^2+2^{j_1}+2^{j_2})^b\,2^{-3m/2+3j_2/2}M_1M_2\\
			&\lesssim 2^{b(j_1+2\delta^2m)}\,2^{-3m/2+3j_2/2}M_1M_2.
		\end{aligned}
		\]
		In the last inequality, we used \eqref{eq:NR-kappa} and $j_2\leq j_1\leq m$. This proves \eqref{eq:resonant-radial-amplitude}.
		
		For $|\rho|>2^{m+l-3}$, we apply Lemma~\ref{lem:bilinear-L2}\textup{(ii)} at fixed $t'$. Since $m+l\geq\delta m/4-1$, $2^{-l}\lesssim2^m$, and $j\leq m+2C_2$, the rapid decay of $\widehat\chi$ gives
		\[
		2^m 2^{-l}\,2^{2k_++(1+\delta)j}\int_{|\rho|>2^{m+l-3}}|\widehat\chi(\rho)|\dd\rho\lesssim_{\delta,C_2}2^{-10m}
		\]
		for $\chi(u)=\varphi(u),\,\varphi_0(u),\,\varphi_0(u)/u$. The factor $2^m$ bounds the time integral of $|q_m|$. Integration by parts in time contributes a factor $2^{-l}$ through $1/\Phi$. Since $l<l_0\leq0$, we may also use $1\leq2^{-l}$ in the direct estimate. When $h_i=\partial_s g_i$, \eqref{eq:resonant-cartesian-moments} supplies an additional factor $\varepsilon_1$.
		
		By \eqref{eq:R-retained-support}, the Fourier transform of $\mathrm R_{m,l}[g_1,g_2]$ vanishes unless $\bigl||\xi|-2^{3/4}\bigr|\lesssim2^l+\kappa^2$. For any $h$ supported in this shell, we obtain from \eqref{eq:shell-output-L2}
		\begin{equation}
			\begin{aligned}
				2^{2k_+}\|Q_{jk}\mathcal F^{-1}h\|_{B_j} &\lesssim_{C_2}2^{(1+\delta)j}(2^l+\kappa^2+2^{-j})^{2\delta}\|h\|_{L^2_\xi}\\
				&\lesssim_{C_2}2^{(1+\delta)m}(2^l+\kappa^2+2^{-m})^{2\delta}\|h\|_{L^2_\xi}.
			\end{aligned}
			\label{eq:resonant-radial-weight}
		\end{equation}
		Here we used $k_+\leq C_2$, $j\leq m+2C_2$ from \eqref{eq:retained-bounded-frequencies}, and the fact that the weight in \eqref{eq:shell-output-L2} increases with $j$. Since $0\leq j_2\leq j_1\leq m$ and $2\delta^2<\delta/4$, we obtain from \eqref{eq:lowest-phase-index} and \eqref{eq:NR-kappa}
		\[
		\kappa^2+2^{-m}\lesssim 2^{2\delta^2m}(2^{-m}+2^{2j_1-2m}) \lesssim 2^{-(1-2\delta^2)m+j_1}\lesssim 2^{l_-+j_1}.
		\]
		Thus the factor in \eqref{eq:resonant-radial-weight} coming from the Fourier support satisfies
		\[
		(2^l+\kappa^2+2^{-m})^{2\delta}\lesssim
		\begin{cases}
			2^{2\delta(l_-+j_1)},& l\leq l_-+j_1,\\
			2^{2\delta l},& l>l_-+j_1.
		\end{cases}
		\]
		
		\emph{Almost orthogonality in time.}
		Fix $|\rho|\leq2^{m+l-3}$. Let $h_i=h_i(s)$ satisfy the support and moment bounds above with $M_i$ independent of $s$. We write $F(s)$ for the corresponding amplitude $F(s,r,\omega)$ and extend $q_m F$ by zero outside $[0,t]$. The factor $e^{i2^{-l}\rho p(r)}$ is independent of $s$ and has modulus one. Thus
		\[
		\begin{aligned}
			\left\|\int_0^t q_m(s)e^{i(s+2^{-l}\rho)p(r)}F(s)\dd s\right\|_{L^2_\xi}^2
			&=(2\pi)^2\big\|\mathcal F_s(q_m F)(-p(r),r,\omega)\big\|_{L^2_\xi}^2\\
			&\lesssim\|\mathcal F_s(q_m F)\|_{L^2(\RR\times S^2;L^\infty_r)}^2\\
			&\lesssim\|q_m F\|_{L^2_{s,\xi}}\|q_m\partial_r F\|_{L^2_{s,\xi}}.
		\end{aligned}
		\]
		In the first inequality, we take the supremum in the radial variable at fixed temporal frequency and $\omega$. We then change variables from $r$ to $-p(r)$, using $r\approx1$ and $p'(r)\gtrsim1$ on the support of $F$. For the second inequality, we apply the one-dimensional Sobolev inequality in $r$, followed by Cauchy--Schwarz in the remaining variables and Plancherel in $s$.
		
		By \eqref{eq:resonant-radial-amplitude} with $b=0,1$ and $\|q_m\|_{L^2_s}^2\lesssim2^m$, we have
		\[
		\|q_m F\|_{L^2_{s,\xi}}\|q_m\partial_r F\|_{L^2_{s,\xi}}
		\lesssim 2^{m+j_1+2\delta^2m}\,2^{-3m+3j_2}M_1^2M_2^2.
		\]
		Taking the square root, we obtain
		\begin{equation}
			\left\|\int_0^t q_m(s)e^{i(s+2^{-l}\rho)p(r)}F(s)\dd s\right\|_{L^2_\xi} \lesssim 2^{(m+j_1)/2+\delta^2m-3m/2+3j_2/2}M_1M_2.
			\label{eq:resonant-time-orthogonality}
		\end{equation}
		
		\emph{Case 1: $l\leq l_-+j_1$.}
		We take $h_i=g_i(s)$ and $M_i=2^{-(1+\delta)j_i}$ by \eqref{eq:resonant-cartesian-moments}. We use \eqref{eq:scalar-modulation-average-identity} with $\chi=\varphi$ for $l=l_-$ and $\chi=\varphi_0$ for $l>l_-$.
		After integration in $\rho$, the two cutoffs impose $|\Phi|\lesssim2^l$ and $|\nabla_\eta\Phi|\lesssim\kappa$. Hence \eqref{eq:R-retained-support} gives $\bigl||\xi|-2^{3/4}\bigr|\lesssim2^l+\kappa^2$. We apply \eqref{eq:resonant-radial-weight} to this output and use \eqref{eq:resonant-time-orthogonality} for $|\rho|\leq2^{m+l-3}$. Combining this with the bound for the remaining $\rho$-integral, we obtain
		\begin{align*}
			2^{2k_+}\|Q_{jk}\mathrm R_{m,l}[g_1,g_2]\|_{B_j} &\lesssim 2^{(1+\delta)m+2\delta(l_-+j_1)} 2^{(m+j_1)/2+\delta^2m-3m/2+3j_2/2-(1+\delta)(j_1+j_2)}+2^{-10m}\\
			&\lesssim 2^{(-\delta+3\delta^2/2)m-(1/2-\delta)(j_1-j_2)}+2^{-10m}.
		\end{align*}
		
		\emph{Case 2: $l>l_-+j_1$.}
		Here $|\Phi|\approx2^l$, and the cutoff $\varphi(|\nabla_\eta\Phi|/\kappa)$ is independent of $s$. For notational convenience, we omit the frequency arguments $\xi-\eta$ and $\eta$ of $\widehat g_1$ and $\widehat g_2$, respectively. Since $q_m(0)=0$, integration by parts in $s$ as in \eqref{eq:normal-form-identity} gives
		\[
		\begin{aligned}
			\int_0^t e^{is\Phi}q_m(s)\widehat g_1(s)\widehat g_2(s)\dd s &=\frac{e^{it\Phi}}{i\Phi}q_m(t)\widehat g_1(t)\widehat g_2(t) -\frac{1}{i\Phi}\int_0^t e^{is\Phi}q_m'(s)\widehat g_1(s)\widehat g_2(s)\dd s\\
			&\quad{}-\frac{1}{i\Phi}\int_0^t e^{is\Phi}q_m(s) \bigl(\partial_s\widehat g_1(s)\widehat g_2(s)+\widehat g_1(s)\partial_s\widehat g_2(s)\bigr)\dd s.
		\end{aligned}
		\]
		Taking $\chi(u)=\varphi_0(u)/u$ as in Section~\ref{subsec:modulation-decomposition}, we have
		\[
		\frac{\varphi_l(\Phi)}{\Phi}=2^{-l}\chi(2^{-l}\Phi).
		\]
		By \eqref{eq:R-retained-support}, each integral in $\eta$ vanishes unless
		\[
		\bigl||\xi|-2^{3/4}\bigr|\lesssim 2^l+\kappa^2\lesssim 2^l.
		\]
		Since $l>l_-+j_1$, the factor $(2^l+\kappa^2+2^{-m})^{2\delta}$ in \eqref{eq:resonant-radial-weight} is $\lesssim 2^{2\delta l}$.
		
		For the endpoint and $q_m'$ terms, we insert $\mathbf1_{\{|r-2^{3/4}|\leq C2^l\}}$ before expanding $\chi(2^{-l}\Phi)$ by Fourier inversion. Since $r$ is restricted to a neighborhood of $2^{3/4}$, the Sobolev inequality in $r$ gives $\|F\|_{L^\infty_rL^2_\omega}^2\lesssim\|F\|_{L^2_\xi}\|\partial_r F\|_{L^2_\xi}$. Thus, for $|\rho|\leq2^{m+l-3}$,
		\[
		\|\mathbf1_{\{|r-2^{3/4}|\leq C2^l\}}e^{it'p(r)}F(s)\|_{L^2_\xi} \lesssim 2^{l/2}\|F(s)\|_{L^\infty_rL^2_\omega} \lesssim 2^{(l+j_1)/2+\delta^2m-3m/2+3j_2/2-(1+\delta)(j_1+j_2)}
		\]
		by \eqref{eq:resonant-radial-amplitude} with $b=0,1$. We apply \eqref{eq:resonant-radial-weight} to the endpoint at $s=t$ and to the integral with $q_m'$, both with $h_i=g_i$. Since $|q_m(t)|+\|q_m'\|_{L^1}\lesssim1$, we obtain
		\begin{align*}
			&2^{2k_+-l}|q_m(t)|\left\|Q_{jk}\mathcal F^{-1}\!\int_{\RR}\widehat\chi(\rho)e^{i(t+2^{-l}\rho)p(r)}F(t)\dd\rho\right\|_{B_j}\\
			&\quad{}+2^{2k_+-l}\left\|Q_{jk}\mathcal F^{-1}\!\int_0^t q_m'(s)\int_{\RR}\widehat\chi(\rho)e^{i(s+2^{-l}\rho)p(r)}F(s)\dd\rho\dd s\right\|_{B_j}\\
			&\lesssim 2^{-l}2^{(1+\delta)m+2\delta l}2^{(l+j_1)/2+\delta^2m-3m/2+3j_2/2-(1+\delta)(j_1+j_2)}+2^{-10m}\\
			&\lesssim 2^{(-\delta+\delta^2)m-j_1/2}+2^{-10m},
		\end{align*}
		where we used $l>j_1-m$ and $j_2\leq j_1$.
		
		For the two remaining integrals, we take $(h_1,h_2)=(\partial_s g_1,g_2)$ and $(h_1,h_2)=(g_1,\partial_s g_2)$, respectively. In either case, by \eqref{eq:resonant-cartesian-moments} and $j_2\leq j_1$, we have
		\[
		M_1M_2\lesssim\varepsilon_1 2^{-11m/8-(1+\delta)j_2}.
		\]
		We apply \eqref{eq:resonant-radial-weight} before expanding $\chi(2^{-l}\Phi)$ by Fourier inversion. For $|\rho|\leq2^{m+l-3}$, we use \eqref{eq:resonant-time-orthogonality}, which involves no time derivatives of $h_1,h_2$. The rapid decay of $\widehat\chi$ bounds the contribution from $|\rho|>2^{m+l-3}$ by $C_\delta\varepsilon_1 2^{-10m}$. Thus, for each choice of inputs, we obtain
		\begin{align*}
			&2^{2k_+-l}\left\|Q_{jk}\mathcal F^{-1}\!\int_0^t q_m(s)\int_{\RR}\widehat\chi(\rho)e^{i(s+2^{-l}\rho)p(r)}F(s)\dd\rho\dd s\right\|_{B_j}\\
			&\quad\lesssim_\delta 2^{(1+\delta)m+(2\delta-1)l}2^{(m+j_1)/2+\delta^2m-3m/2+3j_2/2}M_1M_2+\varepsilon_1 2^{-10m}\\
			&\quad\lesssim_\delta \varepsilon_1 2^{(-11/8+\delta+\delta^2)m+(-1+2\delta)l+j_1/2+(1/2-\delta)j_2}+\varepsilon_1 2^{-10m}\\
			&\quad\lesssim_\delta \varepsilon_1 2^{(-3/8-\delta+\delta^2)m+\delta j_1}
			\lesssim_\delta \varepsilon_1 2^{(-3/8+\delta^2)m},
		\end{align*}
		where we used $l>j_1-m$ and $j_2\leq j_1\leq m$ in the last line. Combining the two cases and summing over the $O_\delta((1+m)^3)$ admissible triples $(l,j_1,j_2)$, we bound the total contribution by $C_\delta(1+m)^3 2^{(-\delta+3\delta^2/2)m}\lesssim_\delta2^{-\delta m/10}$. This proves \eqref{eq:resonant-small-modulation-bound}.
	\end{proof}
	
	\begin{proof}[Proof of Proposition~\ref{prop:reduced-slab}]
		We use the partition of unity in \eqref{eq:truncated-phase-cutoffs} and apply Proposition~\ref{prop:large-modulation} to the sum over $l\geq l_0$. For $l_-\leq l<l_0$, we decompose the inputs as in \eqref{eq:reprojected-atom} and apply Proposition~\ref{prop:direct-low-modulation} to the terms with $\max(j_1,j_2)>(1-3\delta^2)m$. In the remaining range \eqref{eq:resonant-region}, we use \eqref{eq:R-NR-identity}. Proposition~\ref{prop:gradient-remainder} with $M=1$ bounds the contribution of $\mathrm{NR}_{m,l}$. By Lemma~\ref{lem:small-J-localization} and the support of the modulation cutoff, only the $++$ interaction contributes to $\mathrm R_{m,l}$. In this case we may assume \eqref{eq:retained-bounded-frequencies} and apply Proposition~\ref{prop:resonant-small-modulation}. By the triangle inequality and $2\gamma<\delta/10$, we obtain
		\[
		2^{2k_+-(1/2-\delta)k_-}\big\|Q_{jk}\mathcal T^{\mu\nu}_{m;k}[\ff_{1,k_1}^\mu,\ff_{2,k_2}^\nu]\big\|_{B_j}
		\lesssim_{C_2}2^{-2\gamma m}+2^{-\delta m/4}+2^{-m}+2^{-\delta m/10}
		\lesssim 2^{-2\gamma m}.
		\]
		This proves \eqref{eq:reduced-slab} and hence Proposition~\ref{prop:nonlinear-slab} by the reduction in Section~\ref{sec:common-estimates}.
	\end{proof}
	
	\section{Remaining profile estimates}
	\label{sec:higher-order-terms}
	
	For outputs near the uncertainty scale, we estimate the quadratic Duhamel integral over $[0,t]$ to prove Proposition~\ref{prop:critical-output-normal-form}. For the cubic and higher-order terms, we prove the dyadic estimate in Proposition~\ref{prop:condensate-higher-order}.
	
	\subsection{Low output near the uncertainty scale}
	\label{subsec:critical-output}
	
	\begin{proof}[Proof of Proposition~\ref{prop:critical-output-normal-form}]
		Fix $(k,j)$ satisfying \eqref{eq:critical-output-range}. In \eqref{eq:eta-operator}, we take $\Phi=\Phi_{\mu\nu}$ and $\fm$ as in Section~\ref{subsec:quadratic-multipliers}. By \eqref{eq:reprojected-atom}, \eqref{eq:time-cutoffs}, and \eqref{eq:slab-operator}, for the normalized inputs and each fixed $(k_1,k_2)$, the sum over $m$ in \eqref{eq:critical-output-full-time} satisfies
		\[
		Q_{jk}\sum_{m\geq0}\mathcal T_{m;k}^{\mu\nu}[\ff_{1,k_1}^\mu,\ff_{2,k_2}^\nu] =\widetilde\varphi_j^{(k)}\int_0^t\mathcal U_{s,\fm}[\ff_{1,k_1}^\mu(s),\ff_{2,k_2}^\nu(s)]\dd s.
		\]
		We split the sum over $(k_1,k_2)$ into two cases.
		\begin{flalign}
			&\text{\emph{Case 1: }} k+\max(k_1,k_2)\leq-8. &&
			\label{eq:critical-normal-form-symbol}
		\end{flalign}
		On the support of the cutoffs, $|\xi|\leq2^{k+1}$, $|\xi-\eta|\leq2^{k_1+5}$, and $|\eta|\leq2^{k_2+5}$. Hence $|\xi|\max(|\xi-\eta|,|\eta|)\leq 2^{k+\max(k_1,k_2)+6}\leq1/4$, so Lemma~\ref{lem:phase-gap} implies $|\Phi_{\mu\nu}|\geq1/2$. For $F,G\in C^1([0,t];L^2)$ with these Fourier supports, integration by parts on $[0,t]$ gives
		\begin{equation}
			-i\int_0^t\mathcal U_{s,\fm}[F,G]\dd s =-\Bigl.\mathcal U_{s,\fm/\Phi_{\mu\nu}}[F,G]\Bigr|_0^t +\int_0^t\big(\mathcal U_{s,\fm/\Phi_{\mu\nu}}[\partial_s F,G]+\mathcal U_{s,\fm/\Phi_{\mu\nu}}[F,\partial_s G]\big)\dd s.
			\label{eq:critical-global-normal-form}
		\end{equation}
		To pass from $L^2$ to $B_j$, we use \eqref{eq:strong-output-bound} together with
		\begin{equation}
			0\leq j+k\leq\delta^2j,\qquad 2^{-(1/2-\delta)k+(1+\delta)j} =2^{3j/2-(1/2-\delta)(j+k)}=2^{-3k/2+(1+\delta)(j+k)}.
			\label{eq:critical-output-weight}
		\end{equation}
		
		To estimate the terms in \eqref{eq:critical-global-normal-form}, we first prove the following bounds for the symbol $\fm/\Phi_{\mu\nu}$.
		\[
		\left\|\frac{\fm}{\Phi_{\mu\nu}}\right\|_{\mathcal S^\infty}\lesssim1,\qquad \left\|\partial_\xi^\alpha\!\left(\frac{\fm}{\Phi_{\mu\nu}}\right)\right\|_{L^\infty_{\xi,\eta}}\lesssim_\alpha(2^{-k}+2^{-k_1})^{|\alpha|},\qquad |\alpha|\leq4.
		\]
		
		For bounded input frequencies, $|\Phi_{\mu\nu}|\geq1/2$ and all derivatives of $\Phi_{\mu\nu}$ are bounded. Thus the proof of \eqref{eq:condensate-quadratic-symbol-bound} applies to $\fm/\Phi_{\mu\nu}$. If one input has high frequency, then by \eqref{eq:dyadic-support-relations} and \eqref{eq:condensate-quadratic-symbol-bound}, we have
		\[
		|k_1-k_2|\leq10,\qquad \|\fm\|_{\mathcal S^\infty}\lesssim 2^{-k_2}+2^k.
		\]
		
		For $\mu=\nu$, we have $|\Phi_{\mu\nu}|\approx2^{2k_2}$, and the derivative bounds for $H$ in the proof of \eqref{eq:propagation-phase-derivatives} give $|\partial_\xi^\alpha\partial_\eta^\beta\Phi_{\mu\nu}|\lesssim_{\alpha,\beta}2^{2k_2-k|\alpha|-k_2|\beta|}$. For $\mu=-\nu$, we use
		\[
		H(\eta-\xi)-H(\eta)=-\int_0^1 \xi\cdot\nabla H(\eta-\tau\xi)\dd\tau .
		\]
		Differentiating this identity and using \eqref{eq:critical-normal-form-symbol}, we get
		\[
		2^{k|\alpha|+k_2|\beta|}\bigl|\partial_\xi^\alpha\partial_\eta^\beta\bigl(H(\eta-\xi)-H(\eta)\bigr)\bigr| \lesssim_{\alpha,\beta}2^{k+k_2}\lesssim1.
		\]
		On the support of $\fm$, we have $|\Phi_{\mu\nu}|\gtrsim 2^{2k_2}$ for $\mu=\nu$ and $|\Phi_{\mu\nu}|\geq 1/2$ for $\mu=-\nu$. By the chain rule and the preceding derivative estimates, we obtain
		\[
		2^{k|\alpha|+k_2|\beta|}\left|\partial_\xi^\alpha\partial_\eta^\beta\!\left(\frac{1}{\Phi_{\mu\nu}}\right)\right| \lesssim_{\alpha,\beta}
		\begin{cases}
			2^{-2k_2}, & \mu=\nu,\\
			1, & \mu=-\nu.
		\end{cases}
		\]
		In the high-frequency case, the product rule and the bounds for the factors of $\fm$ used in \eqref{eq:condensate-quadratic-symbol-bound} show that $(\fm/\Phi_{\mu\nu})(2^k\xi,2^{k_2}\eta)$ has uniformly bounded derivatives and is supported in a fixed compact set. Rescaling gives the claimed $\mathcal S^\infty$ and $\xi$-derivative bounds for $\fm/\Phi_{\mu\nu}$. The same proof applies after exchanging the inputs as in Section~\ref{subsec:quadratic-multipliers}.
		
		At $j=-k$, the output-volume factor $2^{3k/2}$ exactly cancels the weight in \eqref{eq:critical-output-weight}. For $j>-k$, a factor $2^{(1+\delta)(j+k)}$ remains. To absorb this factor, we use spatial decay on the output annulus $|x|\approx2^j$.
		
		We decompose the normalized profile $\ff_1^\mu=\varepsilon_1^{-1}\partial^{\alpha_1}f^\mu$ into the atoms $\ff_{1,j_1,k_1}^\mu=P_{[k_1-2,k_1+2]}Q_{j_1k_1}\ff_1^\mu$ of Section~\ref{sec:common-estimates}. For $v$ as in \eqref{eq:propagation-velocity}, $0\leq s\leq T$, and $G\in L^2$, we claim that
		\begin{equation}
			\begin{aligned}
				&\|\widetilde\varphi_j^{(k)}\mathcal U_{s,\fm/\Phi_{\mu\nu}}[\ff_{1,j_1,k_1}^\mu(s),P_{k_2}G]\|_{L^2}\\
				&\quad\lesssim 2^{\frac32\min(k,k_1,k_2)}\|Q_{j_1k_1}\ff_1^\mu(s)\|_{L^2}\|P_{k_2}G\|_{L^2} \min\!\left\{1,\left[2^{-j}(2^{-k}+2^{j_1}+sv)\right]^4\right\}.
			\end{aligned}
			\label{eq:critical-remainder-moment}
		\end{equation}
		We take $G=\ff_2^\nu(s)$ at the endpoints and $G=\partial_s\ff_2^\nu(s)$ in the integral with the derivative on the second input. By \eqref{eq:fourier-volume}, we obtain \eqref{eq:critical-remainder-moment} with the last factor replaced by $1$, which suffices for $j=-k$. For $j>-k$, we use $|x|\approx2^j$ on the support of the cutoff and Plancherel to obtain
		\[
		\|\widetilde\varphi_j^{(k)}h\|_{L^2_x}\lesssim 2^{-4j}\big\||x|^4h\big\|_{L^2_x}\lesssim 2^{-4j}\|\Delta_\xi^2\widehat h\|_{L^2_\xi}.
		\]
		Take $h=\mathcal U_{s,\fm/\Phi_{\mu\nu}}[\ff_{1,j_1,k_1}^\mu(s),P_{k_2}G]$. For $|\alpha|=4$, differentiation at fixed $\eta$ gives
		\[
		\partial_\xi^\alpha\widehat h(\xi) =\sum_{\beta\leq\alpha}\binom{\alpha}{\beta} \int_{\RR^3}\partial_\xi^\beta\!\left(e^{is\Phi_{\mu\nu}}\frac{\fm}{\Phi_{\mu\nu}}\right) \partial_\xi^{\alpha-\beta}\widehat{\ff}_{1,j_1,k_1}^{\mu}(s,\xi-\eta)\, \widehat{P_{k_2}G}(\eta)\dd\eta .
		\]
		As in the proof of \eqref{eq:propagation-phase-derivatives}, for $1\leq q\leq4$ we have $|\nabla_\xi^q\Phi_{\mu\nu}|\lesssim_q v(2^{-k}+2^{-k_1})^{q-1}$ on the frequency support. Combining this with the bound on $\fm/\Phi_{\mu\nu}$ above and $2^{-k_1}\leq2^{j_1}$, we get $|\partial_\xi^\beta(e^{is\Phi_{\mu\nu}}\fm/\Phi_{\mu\nu})|\lesssim(2^{-k}+2^{j_1}+sv)^{|\beta|}$. Differentiation preserves all three frequency supports. Using \eqref{eq:reprojected-atom-bounds} on the first input and \eqref{eq:fourier-volume} on each term, we obtain
		\[
		\begin{aligned}
			\|\partial_\xi^\alpha\widehat h\|_{L^2_\xi} &\lesssim 2^{\frac32\min(k,k_1,k_2)}\|Q_{j_1k_1}\ff_1^\mu(s)\|_{L^2}\|P_{k_2}G\|_{L^2} \sum_{\beta\leq\alpha}(2^{-k}+2^{j_1}+sv)^{|\beta|}2^{(4-|\beta|)j_1}\\
			&\lesssim 2^{\frac32\min(k,k_1,k_2)}(2^{-k}+2^{j_1}+sv)^4 \|Q_{j_1k_1}\ff_1^\mu(s)\|_{L^2}\|P_{k_2}G\|_{L^2}.
		\end{aligned}
		\]
		Multiplication by $2^{-4j}$ proves the fourth-power bound in \eqref{eq:critical-remainder-moment}.
		
		We first estimate the boundary term at $s=0$ in \eqref{eq:critical-global-normal-form}. By \eqref{eq:critical-output-weight}, the frequency factor in \eqref{eq:critical-remainder-moment} satisfies
		\[
		2^{-(1/2-\delta)k+(1+\delta)j}2^{3\min(k,k_1,k_2)/2} \leq 2^{-(1/2-\delta)k+(1+\delta)j}2^{3k/2}=2^{(1+\delta)(j+k)}.
		\]
		Since $sv=0$ at this endpoint, we have
		\[
		\begin{aligned}
			2^{(1+\delta)(j+k)}\min\!\left\{1,\left[2^{-j}(2^{-k}+2^{j_1})\right]^4\right\} &\lesssim 2^{-(3-\delta)(j+k)}+2^{(1+\delta)(j+k)}\min\{1,2^{4(j_1-j)}\}\\
			&\leq 1+2^{j_1/8}\lesssim 2^{j_1/8}.
		\end{aligned}
		\]
		In the second inequality, we used $(1+\delta)(j+k)\leq j/8$ from \eqref{eq:critical-output-weight} and $\min\{1,2^{4(j_1-j)}\}\leq2^{(j_1-j)/8}$. Applying \eqref{eq:critical-remainder-moment} at $s=0$ and summing over the inputs, we obtain
		\[
		\sum_{\substack{k_1\leq-k-8\\k_2\leq-k-8}}2^{-(1/2-\delta)k}\big\|\widetilde\varphi_j^{(k)}\mathcal U_{0,\fm/\Phi_{\mu\nu}}[\ff_{1,k_1}^\mu(0),\ff_{2,k_2}^\nu(0)]\big\|_{B_j} \lesssim \left(\sum_{k_1,j_1}2^{j_1/8}\|Q_{j_1k_1}\ff_1^\mu(0)\|_{L^2}\right)\left(\sum_{k_2}\mathfrak a_{k_2}\right)\lesssim1.
		\]
		Here we used \eqref{eq:atom-moments} to sum over $k_1,j_1$ and \eqref{eq:dyadic-L2} to bound $\|\ff_{2,k_2}^\nu(0)\|_{L^2}$ by $C\mathfrak a_{k_2}$.
		
		At $s=t$, first suppose $|k_1-k_2|>10$. Exchanging the inputs if necessary, we may assume $k_1<k_2-10$. By \eqref{eq:dyadic-support-relations}, we then have $|k-k_2|\leq10$. Using the output-volume bound $2^{3k/2}$ from \eqref{eq:fourier-volume} and the input bounds \eqref{eq:dyadic-L2}, we get
		\[
		\begin{aligned}
			&\sum_{\substack{k_1<k_2-10\\k_2\leq-k-8}}2^{-(1/2-\delta)k}\big\|\widetilde\varphi_j^{(k)}\mathcal U_{t,\fm/\Phi_{\mu\nu}}[\ff_{1,k_1}^\mu(t),\ff_{2,k_2}^\nu(t)]\big\|_{B_j}\\
			&\qquad\lesssim 2^{(1+\delta)(j+k)}\sum_{\substack{k_1<k_2-10\\|k-k_2|\leq10}}\mathfrak a_{k_1}\mathfrak a_{k_2}\lesssim 2^{(1+\delta)(j+k)+3k}\lesssim1.
		\end{aligned}
		\]
		For $|k_1-k_2|\leq10$, we have $v\approx2^{3(k_2)_-+(k_2)_+}$. We use the $L^4$ bounds for both inputs when $tv\geq2^{j-3(j+k)/10}$ and the fourth moment in \eqref{eq:critical-remainder-moment} otherwise.
		
		In the first case, we apply \eqref{eq:strong-output-bound} and \eqref{eq:bilinear-output-bernstein} with $p=q=4$ and symbol $\fm/\Phi_{\mu\nu}$ to obtain
		\[
		\begin{aligned}
			2^{-(1/2-\delta)k}\|\widetilde\varphi_j^{(k)}\mathcal U_{t,\fm/\Phi_{\mu\nu}}[\ff_{1,k_1}^\mu(t),\ff_{2,k_2}^\nu(t)]\|_{B_j} &\lesssim (2^j/(tv))^{3/2}2^{-(1/2-\delta)(j+k)}2^{3(k_2)_--5(k_2)_+/2}\\
			&\lesssim 2^{-(1/20-\delta)(j+k)}2^{3(k_2)_--5(k_2)_+/2}.
		\end{aligned}
		\]
		In the first inequality, we used $\|\fm/\Phi_{\mu\nu}\|_{\mathcal S^\infty}\lesssim1$ and the $L^4$ bounds $Ct^{-3/4}2^{-3(k_i)_-/4-2(k_i)_+}$ from \eqref{eq:profile-Lp} for $i=1,2$. In the second, we used $2^j/(tv)\leq2^{3(j+k)/10}$.
		
		Since there are $O(1)$ choices of $k_1$ for each $k_2$, the contribution of these pairs is bounded by
		\[
		C2^{-(1/20-\delta)(j+k)}\sum_{k_2}2^{3(k_2)_--5(k_2)_+/2}\lesssim1.
		\]
		
		If $tv<2^{j-3(j+k)/10}$, we apply \eqref{eq:critical-remainder-moment} at $s=t$ and use
		\[
		2^{(1+\delta)(j+k)}(2^{-j}tv)^4\leq2^{-(1/5-\delta)(j+k)}\leq1 .
		\]
		We estimate the terms $2^{-k}$ and $2^{j_1}$ in \eqref{eq:critical-remainder-moment} as we did at $s=0$, since \eqref{eq:atom-moments} and \eqref{eq:dyadic-L2} hold uniformly in time. Thus
		\[
		\begin{aligned}
			&\sum_{\substack{k_1,k_2\leq-k-8\\ |k_1-k_2|\leq10\\ tv<2^{j-3(j+k)/10}}} 2^{-(1/2-\delta)k}\big\|\widetilde\varphi_j^{(k)}\mathcal U_{t,\fm/\Phi_{\mu\nu}}[\ff_{1,k_1}^\mu(t),\ff_{2,k_2}^\nu(t)]\big\|_{B_j}\\
			&\quad\lesssim \left(\sum_{k_1,j_1}2^{j_1/8}\|Q_{j_1k_1}\ff_1^\mu(t)\|_{L^2}\right) \left(\sum_{k_2}\mathfrak a_{k_2}\right)\lesssim1.
		\end{aligned}
		\]
		This bounds the term at $s=t$ uniformly in $t$.
		
		It remains to estimate the two integrals in \eqref{eq:critical-global-normal-form}. We first take $G=\partial_s\ff_2^\nu(s)$ in \eqref{eq:critical-remainder-moment}. As at $s=0$, the terms $2^{-k}$ and $2^{j_1}$ contribute at most $C2^{j_1/8}$ after multiplication by $2^{(1+\delta)(j+k)}$. By \eqref{eq:dyadic-support-relations} and \eqref{eq:propagation-velocity}, we have $v\lesssim2^{(k_1)_+}$ since $k\leq0$. Thus, using $(1+\delta)(j+k)\leq j/8$, we obtain
		\[
		2^{(1+\delta)(j+k)}\min\{1,(2^{-j}sv)^4\}\leq (sv)^{1/8}\lesssim\langle s\rangle^{1/8}2^{(k_1)_+/8}.
		\]
		For fixed $k,k_1$, we use the decay in \eqref{eq:critical-remainder-moment} for $k_2\leq k$. After factoring out $2^{3k/2}$, we sum over the range allowed by \eqref{eq:dyadic-support-relations} using
		\[
		\sum_{k_2\in(-\infty,k+10]\cup[k_1-10,k_1+10]} 2^{\frac32(\min(k,k_1,k_2)-k)}\|P_{k_2}G\|_{L^2}\lesssim\|G\|_{L^2}.
		\]
		For $k_2\leq k$, we sum the geometric bound $2^{3(k_2-k)/2}$. For $k_2>k$, the weight is at most one and there are only $O(1)$ terms. Applying \eqref{eq:critical-remainder-moment} and summing over $k_1,j_1$ by \eqref{eq:atom-moments} with weights $2^{j_1/8}$ and $2^{(k_1)_+/8}$, we obtain
		\begin{align*}
			&\sum_{k_1,k_2\leq-k-8}2^{-(1/2-\delta)k}\bigg\|\widetilde\varphi_j^{(k)}\int_0^t\mathcal U_{s,\fm/\Phi_{\mu\nu}}[\ff_{1,k_1}^\mu(s),P_{k_2}\partial_s\ff_2^\nu(s)]\dd s\bigg\|_{B_j}\\
			&\qquad\lesssim\int_0^t\langle s\rangle^{1/8}\|\partial_s\ff_2^\nu(s)\|_{L^2}\dd s
			\lesssim\varepsilon_1\int_0^t\langle s\rangle^{-5/4}\dd s\lesssim\varepsilon_1.
		\end{align*}
		In the second inequality, we used \eqref{eq:commuted-full-source} for the normalized profile $\ff_2^\nu$. Exchanging the inputs gives the same bound when $\partial_s$ falls on $\ff_1^\mu$. This completes Case~1.
		
		\emph{Case 2: $k+\max(k_1,k_2)>-8$.} Since $j\leq-k/(1-\delta^2)$ by \eqref{eq:critical-output-range}, we have
		\[
		2^{-(1/2-\delta)k+(1+\delta)j}\leq2^{-2k}\lesssim2^{2\max(k_1,k_2,0)}.
		\]
		Recall that $z_i^\pm=\partial^{\alpha_i}z^\pm(s)$ in the proof of Lemma~\ref{lem:profile-derivative}. Since the input cutoffs in $\fm$ equal one on the respective Fourier supports, we have
		\[
		\mathcal U_{s,\fm}[\ff_{1,k_1}^\mu(s),\ff_{2,k_2}^\nu(s)]
		=\varepsilon_1^{-2}e^{isH}P_k\mathcal B_{\fm_{\mu\nu}}[P_{k_1}z_1^\mu,P_{k_2}z_2^\nu].
		\]
		By \eqref{eq:strong-output-bound} and the preceding inequality, the output weight is bounded by $C2^{2\max(k_1,k_2,0)}$. The unitarity of $e^{isH}$ on $L^2$ and \eqref{eq:weighted-quadratic-source} then give
		\[
		\sum_{k+\max(k_1,k_2)>-8}2^{-(1/2-\delta)k}
		\big\|\widetilde\varphi_j^{(k)}\mathcal U_{s,\fm}[\ff_{1,k_1}^\mu(s),\ff_{2,k_2}^\nu(s)]\big\|_{B_j}
		\lesssim\langle s\rangle^{-11/8}.
		\]
		Integrating over $[0,t]$ completes Case~2. Combining the two cases and restoring the factor $\varepsilon_1$ from each input, we obtain \eqref{eq:critical-output-full-time}.
	\end{proof}
	
	\subsection{Cubic and higher-order terms}
	\label{subsec:higher-order-profile}
	
	\begin{proof}[Proof of Proposition~\ref{prop:condensate-higher-order}]
		To recover $2^{(1+\delta)j}$ in \eqref{eq:strong-output-bound}, we estimate $P_ke^{isH}|\nabla|\partial^\alpha\mathcal N_{\geq3}(a)$ and its second moment in $L^2$. We place the weight $\langle x\rangle^{2/3}$ on each of three $L^6$ factors.
		
		We first prove that for $|\beta|\leq N_1+7$, $0\leq b\leq2/3$, and $0\leq s\leq T$,
		\begin{equation}
			\|\langle x\rangle^b\partial^\beta a(s)\|_{L^6}\lesssim\varepsilon_1\langle s\rangle^{-7/8+b}.
			\label{eq:higher-order-weighted-L6}
		\end{equation}
		Choose $\alpha\leq\beta$ with $|\alpha|\leq N_1$ and $|\beta-\alpha|\leq7$. By \eqref{eq:condensate-physical-recovery} and the decomposition following \eqref{eq:reprojected-atom},
		\[
		\partial^\beta a(s)=\sum_{\mu=\pm}\sum_{k,j}\partial^{\beta-\alpha}\frac{|\nabla|}{2H}e^{-\mu isH}(\partial^\alpha f^\mu)_{j,k}(s).
		\]
		For each summand and $0\leq b\leq1$, we claim that
		\begin{align*}
			&\biggl\|\langle x\rangle^b\partial^{\beta-\alpha}\frac{|\nabla|}{2H}e^{-\mu isH}(\partial^\alpha f^\mu)_{j,k}(s)\biggr\|_{L^6}\\
			&\quad\lesssim 2^{(1+|\beta-\alpha|)k-2k_+}(2^j+s2^{k_+})^b
			\min\biggl\{2^k,\frac{2^{2k+j}}{1+s2^{4k}/(1+2^{2k})}\biggr\}
			\|Q_{jk}\partial^\alpha f^\mu(s)\|_{L^2}.
		\end{align*}
		For $b=0$, the two bounds follow from Bernstein's inequality and \eqref{eq:dyadic-Lp} with $p=6$, respectively. For the second, we also use $\|Q_{jk}\partial^\alpha f^\mu\|_{L^{6/5}}\lesssim2^j\|Q_{jk}\partial^\alpha f^\mu\|_{L^2}$ by H\"older on $|x|\lesssim2^j$.
		
		For $b=1$, we first commute $x$ through the multipliers and the flow. By rescaling, the symbol of $\partial^{\beta-\alpha}|\nabla|(2H)^{-1}P_{[k-2,k+2]}$ has $\mathcal S^\infty$-norm $\lesssim 2^{(1+|\beta-\alpha|)k-2k_+}$. A derivative on this symbol costs $2^{-k}\leq2^j$. Differentiating $e^{-\mu isH}$ introduces the factor $-\mu is\nabla H$, whose $\mathcal S^\infty$-norm after localization to $|\xi|\approx2^k$ is $\lesssim s2^{k_+}$. On the support of $Q_{jk}\partial^\alpha f^\mu$, we have $|x|\lesssim2^j$. This proves the claim for $b=1$, and the intermediate bounds follow by H\"older.
		
		We now sum over $k,j$ for $0\leq b\leq2/3$. For $2^j\leq s$, we use the dispersive bound and $2^j+s2^{k_+}\lesssim s2^{k_+}$. If $k\leq k_{\mathrm{lo}}$, we apply \eqref{eq:atom-moments} and sum over $j$ using $\sum_{j\geq-k}2^{-\delta j}\lesssim2^{\delta k}$. Splitting the sum over $k$ at $2^k\approx s^{-1/4}$, we bound this contribution by
		\[
		C\varepsilon_1s^b\sum_{k\leq k_{\mathrm{lo}}}\frac{2^{7k/2}}{1+s2^{4k}}\lesssim\varepsilon_1s^{-7/8+b}.
		\]
		For the remaining sums, we use \eqref{eq:atom-moments} for $k<k_{\mathrm{hi}}$ and \eqref{eq:source-high-frequency-atom} for $k\geq k_{\mathrm{hi}}$. Thus
		\[
		\|Q_{jk}\partial^\alpha f^\mu(s)\|_{L^2}
		\lesssim\varepsilon_1\langle s\rangle^{\delta^4}2^{-8k_++(1/2-\delta)k_--(1-\delta)j}.
		\]
		Since $|\beta-\alpha|\leq7$, the contribution of $2^j\leq s$ and $k>k_{\mathrm{lo}}$ is bounded by
		\[
		C\varepsilon_1s^{-1+b+\delta^4}\sum_{k>k_{\mathrm{lo}}}2^{-(2-b)k_+}\sum_{2^j\leq s}2^{\delta j}
		\lesssim\varepsilon_1s^{-1+b+\delta+\delta^4}.
		\]
		For $2^j>s$, we use Bernstein's inequality and $2^j+s2^{k_+}\lesssim2^{j+k_+}$ to bound the sum by
		\[
		C\varepsilon_1\langle s\rangle^{\delta^4}\sum_{2^j>s}2^{-(1-\delta-b)j}
		\sum_k2^{(5/2-\delta)k_--(1-b)k_+}
		\lesssim\varepsilon_1\langle s\rangle^{-1+b+\delta+\delta^4}.
		\]
		This proves \eqref{eq:higher-order-weighted-L6} since $\delta+\delta^4<1/8$.
		
		We now prove that for $|\beta|\leq N_1+5$ and $q=0,1,2$,
		\begin{equation}
			\|\langle x\rangle^q\partial^\beta\mathcal N_{\geq3}(a(s))\|_{L^2}
			\lesssim\varepsilon_1^3\langle s\rangle^{-21/8+q}.
			\label{eq:higher-order-weighted-product}
		\end{equation}
		As in the proof of Lemma~\ref{lem:profile-derivative}, each term in $\partial^\beta\mathcal N_{\geq3}(a)$ is a product of at least three factors of the form $\partial^{\alpha_i}a$ with a bounded coefficient. Since $\sum_i|\alpha_i|\leq N_1+7$, at most one factor has more than $N_1+2$ derivatives. We apply \eqref{eq:higher-order-weighted-L6} with $b=q/3$ to the three most differentiated factors and put the others in $L^\infty$ by \eqref{eq:condensate-coefficient-decay}. By H\"older, we obtain \eqref{eq:higher-order-weighted-product}.
		
		For $|\alpha|\leq N_1$, we claim that
		\begin{align*}
			\|P_ke^{isH}|\nabla|\partial^\alpha\mathcal N_{\geq3}(a)\|_{L^2}
			&\lesssim\varepsilon_1^3\,2^{k_--4k_+}\langle s\rangle^{-21/8},\\
			\|(|x|^2+2^{-2k_-})P_ke^{isH}|\nabla|\partial^\alpha\mathcal N_{\geq3}(a)\|_{L^2}
			&\lesssim\varepsilon_1^3\,2^{-2k_+}\langle s\rangle^{-5/8}.
		\end{align*}
		By \eqref{eq:velocity-hessian-sizes}, for $|\beta|\leq2$ we have
		\[
		\big|\partial_\xi^\beta\big[\varphi_k(\xi)e^{isH(\xi)}|\xi|\big]\big|
		\lesssim 2^k(2^{-k}+s2^{k_+})^{|\beta|}.
		\]
		For $k>0$, Plancherel and \eqref{eq:higher-order-weighted-product} imply
		\[
		\big\|\mathbf1_{\{|\xi|\approx2^k\}}\partial_\xi^\beta\widehat{\partial^\alpha\mathcal N_{\geq3}(a)}\big\|_{L^2_\xi} \lesssim 2^{-5k}\|\nabla^5(x^\beta\partial^\alpha\mathcal N_{\geq3}(a))\|_{L^2} \lesssim\varepsilon_1^3\,2^{-5k}\langle s\rangle^{-21/8+|\beta|}.
		\]
		The claim for $k>0$ follows by the product rule.
		
		For $k\leq0$, the first bound follows from \eqref{eq:higher-order-weighted-product} with $q=0$. For the second bound, we use $|\nabla_\xi^2(\varphi_k(\xi)|\xi|)|+2^{-2k_-}\varphi_k(\xi)|\xi|\lesssim 2^{-k}$. By Hardy's inequality in $\xi$ and \eqref{eq:higher-order-weighted-product},
		\[
		2^{-k}\big\|\mathbf1_{\{|\xi|\approx2^k\}}\widehat{\partial^\alpha\mathcal N_{\geq3}(a)}\big\|_{L^2_\xi}
		\lesssim\|x\partial^\alpha\mathcal N_{\geq3}(a)\|_{L^2}
		\lesssim\varepsilon_1^3\langle s\rangle^{-13/8}.
		\]
		In each remaining term with $q$ derivatives on $\widehat{\partial^\alpha\mathcal N_{\geq3}(a)}$, the multiplier is bounded by $C\langle s\rangle^{2-q}$. Thus \eqref{eq:higher-order-weighted-product} proves the second bound.
		
		On the support of $\widetilde\varphi_j^{(k)}$, we have $2^{2j}\lesssim |x|^2+2^{-2k_-}$, including when $j=(-k)_+$. Interpolating the two bounds for the output with weight $(1+\delta)/2$ on the second and applying \eqref{eq:strong-output-bound}, we obtain
		\[
		2^{2k_+-(1/2-\delta)k_-}\|Q_{jk}e^{isH}|\nabla|\partial^\alpha\mathcal N_{\geq3}(a)\|_{B_j}
		\lesssim\varepsilon_1^3\,2^{\delta k_-/2-(1-\delta)k_+}\langle s\rangle^{-13/8+\delta}.
		\]
		We integrate against $q_m(s)\dd s$ on $[t_1,t_2]$, take the supremum over $(k,j)\in\mathcal J$, and sum over $|\alpha|\leq N_1$. Since $\langle s\rangle\approx2^m$ on $\operatorname{supp}q_m$ and $\|q_m\|_{L^1}\lesssim2^m$, we obtain \eqref{eq:condensate-higher-order-slab-target} with $2^{-(5/8-\delta)m}$ in place of $2^{-\gamma m}$.
	\end{proof}
	
	\begin{proof}[Proof of Proposition~\ref{prop:bootstrap}]
		We apply $\partial^\alpha$ with $|\alpha|\leq N_1$ to Duhamel's formula \eqref{eq:condensate-duhamel-formula}. Using Proposition~\ref{prop:nonlinear-profile} for the quadratic terms and \eqref{eq:condensate-higher-order-slab-target} with $t_1=0$ and $t_2=t$ for the remaining~terms,~we~obtain
		\begin{equation}
			\|f(t)-f(0)\|_Z\lesssim\varepsilon_1^2+\varepsilon_1^3\sum_{m\geq0}2^{-\gamma m}\lesssim\varepsilon_1^2,\qquad 0\leq t\leq T.
			\label{eq:condensate-full-profile-target}
		\end{equation}
		Since $f(0)=z_0$, we have $\|f(t)\|_Z\leq\|z_0\|_Z+C\varepsilon_1^2$. Choose $\varepsilon_*$ so that $C\varepsilon_*\leq\delta^4$ in \eqref{eq:condensate-sobolev-growth}. Then $\langle t\rangle^{-\delta^4}\|z(t)\|_{H^{N_0}}\lesssim\|z_0\|_{H^{N_0}}$. Adding the two estimates and using \eqref{eq:initial-data} proves \eqref{eq:bootstrap-improvement}.
	\end{proof}
	
	\section{Global existence and scattering}
	\label{sec:closure}
	
	\subsection{Local existence}
	\label{subsec:local-existence}
	
	\begin{proof}[Proof of Proposition~\ref{prop:condensate-local-theory}]
		We first construct the wave function $\psi$ and the density perturbation $a$. We then recover $u$ and prove that $f=e^{itH}z$ is continuous in $Z$. Define the initial wave function by
		\[
		\arg\psi_0=\frac12\Delta^{-1}\operatorname{div}u_0,\qquad \psi_0=(1+a_0)^{1/2}e^{i\arg\psi_0}.
		\]
		Since $\nabla\times u_0=0$, we have $2\nabla\arg\psi_0=u_0$. By the homogeneous Sobolev inequality, $\|\arg\psi_0\|_{L^6}\lesssim\|u_0\|_{L^2}$. The condition $\arg\psi_0\in L^6(\RR^3)$ fixes the additive constant in the phase.
		
		We solve the coupled system
		\begin{equation}
			\begin{cases}
				i\partial_t\psi=-\Delta\psi+ [(-\Delta)^{-1}a]\psi,\\
				\partial_t[|\nabla|^{-1}a] =-2R\cdot  \operatorname{Im}(\overline\psi\nabla\psi),
			\end{cases}
			\label{eq:condensate-local-augmented-system}
		\end{equation}
		in the class
		\begin{equation}
			\psi-1\in L^6,\qquad \nabla\psi\in H^{N_0},\qquad |\nabla|^{-1}a\in H^{N_0}.
			\label{eq:condensate-local-gradient-class}
		\end{equation}
		By \eqref{eq:condensate-physical-recovery} and Plancherel, we have
		\[
		\big\||\nabla|^{-1}a_0\big\|_{H^{N_0}}+\|a_0\|_{H^{N_0+1}}+\|u_0\|_{H^{N_0}}\lesssim\|z_0\|_{H^{N_0}}.
		\]
		Since $|\sqrt{1+a_0}-1|\leq|a_0|$ and $|e^{i\arg\psi_0}-1|\leq|\arg\psi_0|$, Sobolev embedding gives
		\[
		\|\psi_0-1\|_{L^6}\leq\|a_0\|_{L^6}+\|\arg\psi_0\|_{L^6} \lesssim\|\nabla a_0\|_{L^2}+\|u_0\|_{L^2}.
		\]
		Differentiating $\psi_0$ and using $2\nabla\arg\psi_0=u_0$, we obtain
		\[
		\nabla\psi_0=\frac{\psi_0}{2}\left(\frac{\nabla a_0}{1+a_0}+iu_0\right).
		\]
		Since $\inf_x(1+a_0)>0$ and $\nabla a_0,\nabla\arg\psi_0\in H^{N_0}$, Sobolev composition and product estimates imply $\nabla\psi_0\in H^{N_0}$.
		
		To prove continuity of $f$ in $Z$, we will need to estimate the products in \eqref{eq:equation} in $L^1$ with weight~$\langle x\rangle^{1+\delta}$. We place the weight $\langle x\rangle^{(1+\delta)/2}$ on each of two factors. For the initial data, we show that
		\begin{equation}
			\sum_{|\alpha|\leq N_1+12}\|\langle x\rangle^{(1+\delta)/2}\partial^\alpha z_0\|_{L^2} \lesssim \|z_0\|_Z+\|z_0\|_{H^{N_0}}.
			\label{eq:condensate-local-half-weight-data}
		\end{equation}
		Write $\alpha=\alpha_1+\alpha_2$ with $|\alpha_1|\leq N_1$ and $|\alpha_2|\leq12$. On $|\xi|\approx2^k$, the symbol $(i\xi)^{\alpha_2}$ and its first derivatives are bounded by $C2^{12k_+}$. By Plancherel, \eqref{eq:reprojected-atom-bounds} with $q=0,1$, and interpolation, we obtain
		\[
		\big\|\langle x\rangle^{(1+\delta)/2}\partial^{\alpha_2}(\partial^{\alpha_1}z_0)_{j,k}\big\|_{L^2} \lesssim 2^{12k_++(1+\delta)j/2}\|Q_{jk}\partial^{\alpha_1}z_0\|_{L^2}.
		\]
		By \eqref{eq:atom-moments} and Plancherel, we also have
		\[
		\|Q_{jk}\partial^{\alpha_1}z_0\|_{L^2} \lesssim \min\Bigl\{2^{-2k_++(1/2-\delta)k_--(1-\delta)j}\|z_0\|_Z, 2^{-(N_0-N_1)k_+}\|z_0\|_{H^{N_0}}\Bigr\}.
		\]
		We use the geometric mean of the $Z$ and $H^{N_0}$ bounds with respective weights $3/4$ and $1/4$. Thus
		\begin{align*}
			&\sum_{(k,j)\in\mathcal J}2^{12k_++(1+\delta)j/2}\|Q_{jk}\partial^{\alpha_1}z_0\|_{L^2}\\
			&\quad\lesssim\|z_0\|_Z^{3/4}\|z_0\|_{H^{N_0}}^{1/4} \sum_{(k,j)\in\mathcal J}2^{[21/2-(N_0-N_1)/4]k_++3(1-2\delta)k_-/8-(1-5\delta)j/4} \lesssim\|z_0\|_Z+\|z_0\|_{H^{N_0}}.
		\end{align*}
		The sum converges since $(N_0-N_1)/4>21/2$ by \eqref{eq:derivative-orders} and $\delta=10^{-2}$. We sum over the atoms in the decomposition following \eqref{eq:reprojected-atom} to obtain \eqref{eq:condensate-local-half-weight-data}.
		
		We next deduce weighted bounds for $\nabla\psi_0$ and $|\nabla|^{-1}a_0$ from \eqref{eq:condensate-local-half-weight-data}. By \eqref{eq:condensate-physical-recovery}, we have
		\[
		|\nabla|^{-1}a_0=H^{-1}\operatorname{Re}z_0,\qquad \nabla a_0=R\frac{|\nabla|^2}{H}\operatorname{Re}z_0,\qquad u_0=R\operatorname{Im}z_0.
		\]
		The symbol $\fm$ of each of these multipliers satisfies $|\fm(\xi)|\lesssim1$ and $|\nabla_\xi\fm(\xi)|\lesssim|\xi|^{-1}$ for $\xi\ne0$. By Plancherel's theorem and Hardy's inequality in $\xi$, we get
		\[
		\|x\,\fm(D)h\|_{L^2} \lesssim \|\nabla_\xi\widehat h\|_{L^2_\xi}+\big\||\xi|^{-1}\widehat h\big\|_{L^2_\xi} \lesssim \|xh\|_{L^2}.
		\]
		Interpolating with the unweighted $L^2$ bound, we obtain
		\[
		\|\langle x\rangle^{(1+\delta)/2}\fm(D)h\|_{L^2}\lesssim\|\langle x\rangle^{(1+\delta)/2}h\|_{L^2}.
		\]
		In particular, by \eqref{eq:condensate-physical-recovery}, we have
		\[
		\big\|\langle x\rangle^{(1+\delta)/2}\partial^\alpha(|\nabla|^{-1}a_0,\nabla a_0,u_0)\big\|_{L^2} \lesssim \big\|\langle x\rangle^{(1+\delta)/2}\partial^\alpha z_0\big\|_{L^2}.
		\]
		Since $\inf_x(1+a_0)>0$, Sobolev embedding implies $\psi_0,\,\psi_0/(1+a_0)\in W^{N_1+12,\infty}$. Differentiating the formula for $\nabla\psi_0$ and using the preceding estimate and \eqref{eq:condensate-local-half-weight-data}, we obtain, for $|\alpha|\leq N_1+12$,
		\[
		\|\langle x\rangle^{(1+\delta)/2}\partial^\alpha\nabla\psi_0\|_{L^2} \lesssim_{z_0}\sum_{\beta\leq\alpha}\|\langle x\rangle^{(1+\delta)/2}\partial^\beta(\nabla a_0,u_0)\|_{L^2} \lesssim_{z_0}\sum_{\beta\leq\alpha}\|\langle x\rangle^{(1+\delta)/2}\partial^\beta z_0\|_{L^2}<\infty.
		\]
		
		To solve \eqref{eq:condensate-local-augmented-system}, we define the map $\Gamma$ by
		\begin{align*}
			[\Gamma(\psi,a)]_1(t)&=1+e^{it\Delta}(\psi_0-1)-i\int_0^t e^{i(t-s)\Delta}\bigl([(-\Delta)^{-1}a(s)]\psi(s)\bigr)\dd s,\\
			|\nabla|^{-1}[\Gamma(\psi,a)]_2(t)&=|\nabla|^{-1}a_0-2\int_0^t R\cdot\operatorname{Im}\bigl(\overline{\psi(s)}\nabla\psi(s)\bigr)\dd s.
		\end{align*}
		By Sobolev embedding and $\nabla(-\Delta)^{-1}a=R|\nabla|^{-1}a$, we have
		\[
		\|\psi-1\|_{L^6\cap L^\infty}\lesssim\|\nabla\psi\|_{H^1}, \qquad \|(-\Delta)^{-1}a\|_{L^6\cap L^\infty}\lesssim\big\||\nabla|^{-1}a\big\|_{H^1}.
		\]
		For $(\psi_i,a_i)$ satisfying \eqref{eq:condensate-local-gradient-class}, $i=1,2$, the Sobolev product estimates and the $L^2$ boundedness of $R$ imply
		\begin{align*}
			&\big\|\nabla\bigl([(-\Delta)^{-1}a_1]\psi_1-[(-\Delta)^{-1}a_2]\psi_2\bigr)\big\|_{H^{N_0}} +2\big\|R\cdot\operatorname{Im}(\overline{\psi}_1\nabla\psi_1-\overline{\psi}_2\nabla\psi_2)\big\|_{H^{N_0}}\\
			&\quad\leq C\Bigl(\big\||\nabla|^{-1}(a_1-a_2)\big\|_{H^{N_0}}+\|\nabla(\psi_1-\psi_2)\|_{H^{N_0}}\Bigr),
		\end{align*}
		where $C$ depends only on bounds for $\|\nabla\psi_i\|_{H^{N_0}}$ and $\||\nabla|^{-1}a_i\|_{H^{N_0}}$, $i=1,2$.
		
		We consider $(\psi,a)$ satisfying $\psi-1\in C([0,T_0];L^6)$ and $\nabla\psi,|\nabla|^{-1}a\in C([0,T_0];H^{N_0})$. We use the distance
		\[
		d_{T_0}\bigl((\psi_1,a_1),(\psi_2,a_2)\bigr):=\sup_{0\leq t\leq T_0}\Bigl( \|\nabla(\psi_1-\psi_2)(t)\|_{H^{N_0}} +\big\||\nabla|^{-1}(a_1-a_2)(t)\big\|_{H^{N_0}} \Bigr).
		\]
		Completeness follows from that of $C([0,T_0];H^{N_0})$ and the Sobolev estimate
		\[
		\|\psi_1-\psi_2\|_{L^6}\lesssim\|\nabla(\psi_1-\psi_2)\|_{L^2}.
		\]
		We take the closed ball centered at $\bigl(1+e^{it\Delta}(\psi_0-1),a_0\bigr)$ with radius
		\[
		\mathsf{R}=1+\|\nabla\psi_0\|_{H^{N_0}}+\big\||\nabla|^{-1}a_0\big\|_{H^{N_0}}.
		\]
		
		For any $(\psi,a)$ in the ball, unitarity and the triangle inequality give
		\[
		\|\nabla\psi(t)\|_{H^{N_0}}+\big\||\nabla|^{-1}a(t)\big\|_{H^{N_0}}\leq2\mathsf{R},\qquad 0\leq t\leq T_0.
		\]
		Using this bound, we integrate the difference estimate for the nonlinear terms to obtain
		\[
		\begin{aligned}
			d_{T_0}\bigl(\Gamma(\psi,a),\bigl(1+e^{it\Delta}(\psi_0-1),a_0\bigr)\bigr) &\leq C_{\mathsf{R}}T_0,\\
			d_{T_0}\bigl(\Gamma(\psi_1,a_1),\Gamma(\psi_2,a_2)\bigr) &\leq C_{\mathsf{R}}T_0\,d_{T_0}\bigl((\psi_1,a_1),(\psi_2,a_2)\bigr).
		\end{aligned}
		\]
		The first bound uses $(\psi_2,a_2)=(1,0)$ in the nonlinear terms. Choose $T_0$ so that $C_{\mathsf{R}}T_0\leq1/2$. Since $\mathsf{R}\geq1$, the map $\Gamma$ sends the ball into itself and is a contraction.
		
		We now show that the fixed point inherits the weighted bounds on the initial data. For a constant $C$ to be chosen below, we restrict $\Gamma$ to the subset of the ball on which
		\begin{equation}
			\sup_{0\leq t\leq T_0}\sum_{|\alpha|\leq N_1+12} \Bigl[\|\langle x\rangle^{(1+\delta)/2}\partial^\alpha\nabla\psi(t)\|_{L^2} +\|\langle x\rangle^{(1+\delta)/2}\partial^\alpha|\nabla|^{-1}a(t)\|_{L^2}\Bigr]\leq C.
			\label{eq:condensate-local-weighted-variables}
		\end{equation}
		The subset defined by \eqref{eq:condensate-local-weighted-variables} is closed in $d_{T_0}$ by Fatou's lemma, applied at each fixed $t$ along a subsequence converging almost everywhere.
		
		To show that this set is nonempty, we verify that the center of the ball satisfies \eqref{eq:condensate-local-weighted-variables}. Let $h\in H^1$ with $\langle x\rangle^{(1+\delta)/2}h\in L^2$. Since the weight has bounded first and second derivatives, the weighted $L^2$ energy estimate for the free Schr\"odinger flow gives
		\[
		\|\langle x\rangle^{(1+\delta)/2}e^{it\Delta}h\|_{L^2}\leq\|\langle x\rangle^{(1+\delta)/2}h\|_{L^2}+Ct\|h\|_{H^1},\qquad t\geq0.
		\]
		Applying this estimate to $h=\partial^\alpha\nabla\psi_0$ for $|\alpha|\leq N_1+12$ and using the weighted bounds for the initial data, we see that $\bigl(1+e^{it\Delta}(\psi_0-1),a_0\bigr)$ satisfies \eqref{eq:condensate-local-weighted-variables} for sufficiently large $C$.
		
		It remains to show that $\Gamma$ preserves \eqref{eq:condensate-local-weighted-variables}. By the preceding $H^{N_0}$ bound and Sobolev embedding, we have
		\[
		\sup_{0\leq t\leq T_0}\Bigl(\|\psi(t)\|_{W^{N_1+12,\infty}}+\|(-\Delta)^{-1}a(t)\|_{W^{N_1+12,\infty}}\Bigr)\lesssim_{\mathsf{R}}1.
		\]
		Using the identity
		\[
		\nabla\bigl([(-\Delta)^{-1}a]\psi\bigr) =[(-\Delta)^{-1}a]\nabla\psi+\psi R|\nabla|^{-1}a,
		\]
		the product rule, and the weighted $L^2$ bound for $R$, we obtain the following estimate for $|\alpha|\leq N_1+12$.
		\begin{align*}
			&\big\|\langle x\rangle^{(1+\delta)/2}\partial^\alpha\nabla\bigl([(-\Delta)^{-1}a]\psi\bigr)\big\|_{L^2} +\big\|\langle x\rangle^{(1+\delta)/2}\partial^\alpha R\cdot\operatorname{Im}(\overline\psi\nabla\psi)\big\|_{L^2}\\
			&\quad\lesssim_{\mathsf{R}}\sum_{\beta\leq\alpha} \big\|\langle x\rangle^{(1+\delta)/2}\partial^\beta(\nabla\psi,|\nabla|^{-1}a)\big\|_{L^2}.
		\end{align*}
		For $(\psi,a)$ satisfying \eqref{eq:condensate-local-weighted-variables}, we apply the weighted estimate for $e^{i(t-s)\Delta}$ to the first component of $\Gamma$ and integrate the product bounds for both components. Here the $H^1$ term is controlled by the preceding $H^{N_0}$ estimate for the nonlinear terms, since $N_1+13\leq N_0$. We obtain
		\begin{align*}
			&\sup_{0\leq t\leq T_0}\sum_{|\alpha|\leq N_1+12} \Bigl[\big\|\langle x\rangle^{(1+\delta)/2}\partial^\alpha\nabla[\Gamma(\psi,a)]_1(t)\big\|_{L^2} +\big\|\langle x\rangle^{(1+\delta)/2}\partial^\alpha|\nabla|^{-1}[\Gamma(\psi,a)]_2(t)\big\|_{L^2}\Bigr]\\
			&\quad\leq C_{T_0,z_0}+C_{\mathsf R}T_0 C\leq C
		\end{align*}
		for $C_{\mathsf R}T_0\leq1/2$ and $C\geq2C_{T_0,z_0}$. Here $C_{T_0,z_0}$ bounds the contribution of the center of the ball and $C_{\mathsf R}T_0 C$ bounds the two Duhamel integrals.
		
		The contraction mapping principle now gives a unique fixed point satisfying \eqref{eq:condensate-local-weighted-variables}. It solves \eqref{eq:condensate-local-augmented-system} on $[0,T_0]$, where $T_0$ depends only on $\mathsf{R}$. For solutions of \eqref{eq:condensate-local-augmented-system} continuous in the norms of \eqref{eq:condensate-local-gradient-class}, uniqueness follows from the difference estimate and Gronwall's inequality.
		
		To recover a solution of \eqref{eq:condensate-madelung-system} from $(\psi,a)$, we first verify that $a=|\psi|^2-1$ on $[0,T_0]$. Since the potential is real-valued, the first equation in \eqref{eq:condensate-local-augmented-system} gives
		\[
		\partial_t(|\psi|^2-1) =-2\operatorname{div}\operatorname{Im}(\overline\psi\nabla\psi).
		\]
		By the second equation in \eqref{eq:condensate-local-augmented-system}, we have $\partial_t(a-|\psi|^2+1)=0$. Thus $a=|\psi|^2-1$ by the initial condition. Since $|\psi_0|$ is bounded away from zero and $\psi$ is continuous in time in $L^\infty$, we may shorten the interval so that $\inf_{t,x}|\psi(t,x)|>0$. The variables in \eqref{eq:condensate-madelung-transform} then solve \eqref{eq:condensate-madelung-system}, with $z\in C([0,T_0];H^{N_0})$.
		
		To prove uniqueness for \eqref{eq:condensate-madelung-system}, consider a solution $(a,u)$ with $1+a$ bounded away from zero. We recover the wave function $\psi$ by setting
		\[
		\arg\psi=\frac12\Delta^{-1}\operatorname{div}u\in L^6,\qquad \psi=\sqrt{1+a}\,e^{i\arg\psi}.
		\]
		Applying $\frac12\Delta^{-1}\operatorname{div}$ to the velocity equation, we get
		\[
		\partial_t\arg\psi=\frac{\Delta\sqrt{1+a}}{\sqrt{1+a}}-\frac{|u|^2}{4}-(-\Delta)^{-1}a.
		\]
		Using the equation for $\partial_t\arg\psi$, the continuity equation, and $u=2\nabla\arg\psi$, we find that $(\psi,a)$ solves \eqref{eq:condensate-local-augmented-system} with initial data $(\psi_0,a_0)$. The unique solution of \eqref{eq:condensate-local-augmented-system} for these data determines $(a,u)$ through \eqref{eq:condensate-madelung-transform}. Finally, $\psi(t)-1\in L^6$ and $\nabla\psi(t)\in L^\infty$, so $\psi(t)-1$ is uniformly continuous and tends to zero as $|x|\to\infty$.
		
		It remains to prove $f\in C([0,T_0];Z)$. Since $f(0)=z_0\in Z$, it suffices by Duhamel's formula to bound $\|e^{itH}(i\partial_t-H)z(t)\|_Z$ uniformly on $[0,T_0]$. To estimate the products in \eqref{eq:equation}, we transfer \eqref{eq:condensate-local-weighted-variables} to $a$ and $u$ using
		\[
		a=-R\cdot\nabla(|\nabla|^{-1}a),\qquad u=2\operatorname{Im}\bigl(\psi^{-1}\nabla\psi\bigr).
		\]
		Since $\inf_{t,x}|\psi(t,x)|>0$, we have $\psi^{-1}\in L^\infty([0,T_0];W^{N_1+10,\infty})$. By the weighted $L^2$ bound for $R$, the product rule, and \eqref{eq:condensate-local-weighted-variables}, we obtain
		\begin{equation}
			\begin{aligned}
				&\sup_{0\leq t\leq T_0}\sum_{|\alpha|\leq N_1+10}\|\langle x\rangle^{(1+\delta)/2}\partial^\alpha(a,u)(t)\|_{L^2}\\
				&\quad\lesssim_{T_0,z_0}\sup_{0\leq t\leq T_0}\sum_{|\beta|\leq N_1+11} \big\|\langle x\rangle^{(1+\delta)/2}\partial^\beta(\nabla\psi,|\nabla|^{-1}a)(t)\big\|_{L^2}<\infty.
			\end{aligned}
			\label{eq:condensate-local-physical-weights}
		\end{equation}
		
		We write $(i\partial_t-H)z=HR\cdot F+|\nabla|G$, where
		\[
		F=-iau,\qquad G=\frac{1}{2}|u|^2+\frac{a\Delta a}{1+a}+\frac{|\nabla a|^2}{2(1+a)^2}.
		\]
		For $|\alpha|\leq N_1$, each term in the expansions of $\langle\nabla\rangle^8\partial^\alpha F$ and $\langle\nabla\rangle^8\partial^\alpha G$ contains at least two factors of the form $\partial^\beta a$ or $\partial^\beta u_i$, with $|\beta|\leq N_1+10$. We apply Cauchy--Schwarz with the weight $\langle x\rangle^{(1+\delta)/2}$ on each of two such factors and use \eqref{eq:condensate-local-physical-weights}. The remaining factors are bounded in $L^\infty$ by Sobolev embedding and $\inf_{t,x}(1+a)>0$. Thus
		\begin{align*}
			&\sum_{|\alpha|\leq N_1}\Bigl( \|\langle x\rangle^{1+\delta}\langle\nabla\rangle^8\partial^\alpha F\|_{L^1} +\|\langle x\rangle^{1+\delta}\langle\nabla\rangle^8\partial^\alpha G\|_{L^1}\Bigr)\\
			&\quad\lesssim_{T_0,z_0}\biggl(\sum_{|\beta|\leq N_1+10}\Bigl[\|\langle x\rangle^{(1+\delta)/2}\partial^\beta a\|_{L^2} +\|\langle x\rangle^{(1+\delta)/2}\partial^\beta u\|_{L^2}\Bigr]\biggr)^2 \lesssim_{T_0,z_0}1.
		\end{align*}
		
		To pass from these weighted $L^1$ bounds to the $Z$ norm, we show that, for $|s|\leq T_0$,
		\begin{equation}
			\begin{aligned}
				\|e^{isH}H R\cdot F\|_Z &\lesssim_{T_0}\sum_{|\alpha|\leq N_1}\|\langle x\rangle^{1+\delta}\langle\nabla\rangle^8\partial^\alpha F\|_{L^1},\\
				\|e^{isH}|\nabla|G\|_Z &\lesssim_{T_0}\sum_{|\alpha|\leq N_1}\|\langle x\rangle^{1+\delta}\langle\nabla\rangle^8\partial^\alpha G\|_{L^1}.
			\end{aligned}
			\label{eq:condensate-local-source-kernel}
		\end{equation}
		For $HR\cdot F$ in \eqref{eq:condensate-local-source-kernel}, we first prove the kernel bound
		\[
		\bigg\|\langle x\rangle^{1+\delta}\mathcal F^{-1}\bigg[ \frac{e^{isH(\xi)}\varphi_k(\xi)H(\xi)}{\langle\xi\rangle^8} \frac{\xi_i}{|\xi|}\bigg]\bigg\|_{L^2} \lesssim_{T_0}
		\begin{cases}
			2^{(1/2-\delta)k},&k\leq0,\\
			2^{(-7/2+\delta)k},&k>0.
		\end{cases}
		\]
		The symbol in brackets has $L^2_\xi$ norm $\lesssim 2^{3k/2-6k_+}$, and each of the first two $\xi$-derivatives costs at most $C_{T_0}2^{|k|}$. By Plancherel, the $L^2$ norm of the kernel with weight $\langle x\rangle^2$ is $\lesssim_{T_0}2^{3k/2-6k_++2|k|}$. Interpolating with the unweighted bound proves the claim.
		
		For every $(k,j)\in\mathcal J$, we have
		\[
		2^{(1+\delta)j}|\widetilde\varphi_j^{(k)}(x)|\lesssim\langle x\rangle^{1+\delta}+2^{-(1+\delta)k_-}.
		\]
		
		By \eqref{eq:strong-output-bound}, Young's inequality, and the weighted and unweighted kernel bounds above, we obtain
		\begin{align*}
			&2^{2k_+-(1/2-\delta)k_-}\|Q_{jk}e^{isH}H R\cdot F\|_{B_j}\\
			&\quad\lesssim 2^{2k_+-(1/2-\delta)k_-}\big\|(\langle x\rangle^{1+\delta}+2^{-(1+\delta)k_-})P_ke^{isH}H R\cdot F\big\|_{L^2}\\
			&\quad\lesssim_{T_0}\bigl(2^{(-3/2+\delta)k_+}+2^{-5k_+/2}\bigr)\|\langle x\rangle^{1+\delta}\langle\nabla\rangle^8F\|_{L^1}\\
			&\quad\lesssim_{T_0}\|\langle x\rangle^{1+\delta}\langle\nabla\rangle^8F\|_{L^1}.
		\end{align*}
		For the term $|\nabla|G$, the same kernel bounds hold with $H(\xi)\xi_i/|\xi|$ replaced by $|\xi|$. We apply these estimates to $\partial^\alpha F$ and $\partial^\alpha G$, take the supremum over $(k,j)$, and sum over $|\alpha|\leq N_1$ to obtain \eqref{eq:condensate-local-source-kernel}.
		
		Combining \eqref{eq:condensate-local-source-kernel} with the weighted bounds for $F$ and $G$ in Duhamel's formula, we obtain, for $0\leq s\leq t\leq T_0$,
		\begin{equation}
			\|f(t)-f(s)\|_Z\leq\int_s^t\big\|e^{i\tau H}(i\partial_\tau-H)z(\tau)\big\|_Z\dd\tau \lesssim_{T_0,z_0}|t-s|.
			\label{eq:condensate-local-profile-continuity}
		\end{equation}
		
		For the continuation argument, suppose that $\|z(t_0)\|_{H^{N_0}}\leq M$ and $\inf_x(1+a(t_0,x))\geq c>0$. Applying the estimates for the initial data at $t_0$, we get
		\[
		\|\nabla\psi(t_0)\|_{H^{N_0}}+\big\||\nabla|^{-1}a(t_0)\big\|_{H^{N_0}}\leq C(M,c).
		\]
		With initial data $(\psi(t_0),a(t_0))$, the contraction argument for \eqref{eq:condensate-local-augmented-system} gives a solution on $[t_0,t_0+\tau]$, where $\tau>0$ depends only on $M$ and $c$. Since $\partial_t a=-2\operatorname{Im}(\overline\psi\Delta\psi)$, we have
		\[
		\|\partial_t a(t)\|_{L^\infty}\leq 2\|\psi(t)\|_{L^\infty}\|\Delta\psi(t)\|_{L^\infty}\leq C(M,c).
		\]
		Choosing $\tau$ smaller if necessary, we have $1+a\geq c/2$ throughout this interval.
		
		By \eqref{eq:condensate-local-weighted-variables}, the weighted norms at $t_0$ are finite. The same argument propagates these bounds on $[t_0,t_0+\tau]$ without further restricting $\tau$. Applying \eqref{eq:condensate-local-physical-weights} and \eqref{eq:condensate-local-source-kernel} in Duhamel's formula, we obtain \eqref{eq:condensate-local-profile-continuity} for $t_0\leq s\leq t\leq t_0+\tau$.
	\end{proof}
	
	\subsection{Global existence and scattering in the Madelung variables}
	\label{subsec:madelung-scattering}
	
	We now combine Propositions~\ref{prop:condensate-local-theory} and~\ref{prop:bootstrap} to prove Theorem~\ref{thm:madelung}.
	
	\begin{proof}[Proof of Theorem~\ref{thm:madelung}]
		By \eqref{eq:condensate-physical-recovery} and Sobolev embedding, we have
		\[
		\|a_0\|_{L^\infty}=\||\nabla|H^{-1}\operatorname{Re}z_0\|_{L^\infty} \lesssim\|z_0\|_{H^2}\leq\varepsilon_0 .
		\]
		We may assume $\varepsilon_0>0$, since otherwise $z\equiv0$. For sufficiently small $\varepsilon_0$, Proposition~\ref{prop:condensate-local-theory} gives a local solution with $z\in C([0,T_0];H^{N_0})$ and $f\in C([0,T_0];Z)$. Let $C\geq1$ bound the constants in \eqref{eq:bootstrap-improvement} and \eqref{eq:condensate-coefficient-decay}. We set $\varepsilon_1=4C\varepsilon_0$ and choose $\varepsilon_0$ small enough that $\varepsilon_1\leq\varepsilon_*$ and $C\varepsilon_1\leq1/4$. By continuity, $\|a(t)\|_{L^\infty}\leq1/2$ and \eqref{eq:bootstrap-assumption} hold on $[0,T_1]$ for some $T_1>0$.
		
		For $0\leq t\leq T_1$, \eqref{eq:bootstrap-improvement} and \eqref{eq:condensate-coefficient-decay} give
		\begin{align*}
			\langle t\rangle^{-\delta^4}\|z(t)\|_{H^{N_0}}+\|f(t)\|_Z &\leq C\varepsilon_0+C\varepsilon_1^2 \leq \frac{1}{4}\varepsilon_1+\frac{1}{4}\varepsilon_1=\frac{1}{2}\varepsilon_1,\\
			\|a(t)\|_{L^\infty}&\leq C\varepsilon_1\langle t\rangle^{-1}\leq\frac{1}{4}.
		\end{align*}
		By continuity, these improved bounds hold throughout the interval of existence.
		
		Suppose the maximal existence time $T$ is finite. Then $\|z(t)\|_{H^{N_0}}$ stays bounded on $[0,T)$ and $1+a(t)\geq3/4$. By the proof of Proposition~\ref{prop:condensate-local-theory}, the solution extends in the same class to $[t_0,t_0+\tau]$, where $\tau>0$ is independent of $t_0<T$. Taking $t_0>T-\tau$ contradicts the maximality of $T$. Thus the solution is global.
		
		With $\varepsilon_1=4C\varepsilon_0$, \eqref{eq:condensate-sobolev-growth} gives $\|z(t)\|_{H^{N_0}}\lesssim\|z_0\|_{H^{N_0}}\langle t\rangle^{C'\varepsilon_0}$. Applying \eqref{eq:sector-decay-Linfty} to $f(t)$ gives $\|z(t)\|_{L^\infty}\lesssim\varepsilon_0\langle t\rangle^{-3/4}$. For $1\leq|\beta|\leq N_1+1$, choose $i$ with $\beta_i>0$. By Bernstein and \eqref{eq:condensate-coefficient-decay}, we get
		\[
		\|\partial^\beta z(t)\|_{L^\infty} \lesssim\sum_k 2^k\|P_k\partial^{\beta-e_i}z(t)\|_{L^\infty} \lesssim\varepsilon_0\langle t\rangle^{-1}.
		\]
		
		We next prove scattering in $H^{N_1+2}$. Summing \eqref{eq:commuted-full-source} over $|\alpha|\leq N_1$ and integrating in time, we obtain, for $0\leq t_1\leq t_2$,
		\[
		\|f(t_2)-f(t_1)\|_{H^{N_1+2}} \lesssim\varepsilon_0^2\int_{t_1}^{t_2}\langle s\rangle^{-11/8}\dd s \lesssim\varepsilon_0^2\langle t_1\rangle^{-3/8}.
		\]
		The preceding estimate shows that $f(t)$ is Cauchy in $H^{N_1+2}$ as $t\to\infty$. Denote its limit by $f_{\infty}$. Taking $t_1=t$ and letting $t_2\to\infty$, we obtain by unitarity
		\[
		\|z(t)-e^{-itH}f_{\infty}\|_{H^{N_1+2}} =\|f(t)-f_{\infty}\|_{H^{N_1+2}}\lesssim\varepsilon_0^2\langle t\rangle^{-3/8}.
		\]
		
		To estimate $f(t)-f_{\infty}$ in $Z$, we pass to the limit in each localized $L^2$ norm. Indeed, by \eqref{eq:condensate-full-profile-target} and the triangle inequality, $\|f(t)-f(s)\|_Z\lesssim\varepsilon_0^2$ for all $s,t\geq0$. For fixed $(k,j)\in\mathcal J$, $0\leq n\leq j+1$, and $|\alpha|\leq N_1$, the $L^2$ boundedness of $A_n^{(j)}$ and $Q_{jk}$ implies
		\[
		\big\|A_n^{(j)}Q_{jk}\partial^\alpha(f(s)-f_{\infty})\big\|_{L^2} \lesssim \|f(s)-f_{\infty}\|_{H^{N_1+2}}\to0
		\]
		as $s\to\infty$. We now take the suprema in \eqref{eq:distance-Bj} and \eqref{eq:distance-Z}. By Fatou's lemma for the sum in \eqref{eq:Z-norm}, we get
		\[
		\|f(t)-f_{\infty}\|_Z \leq\liminf_{s\to\infty}\|f(t)-f(s)\|_Z\lesssim\varepsilon_0^2.
		\]
		Since $f(t)\in Z$, it follows that $f_{\infty}\in Z$.
	\end{proof}
	
	\subsection{Global existence and scattering for the Schr\"odinger--Poisson system}
	\label{subsec:hartree-scattering}
	
	We first prove Remark~\ref{rem:neutrality} and show that \eqref{eq:physical-initial-data} implies $\|z_0\|_{H^{N_0}\cap Z}\lesssim\varepsilon_0$. We then deduce Theorem~\ref{thm:main} from Theorem~\ref{thm:madelung} by expressing $\psi$ in terms of $a$ and $u$.
	
	\begin{proof}[Proof of Theorem~\ref{thm:main}]
		Under \eqref{eq:physical-initial-data}, Sobolev embedding implies that $\psi_0$ is continuous, $\psi_0(x)\to1$ as $|x|\to\infty$, and $\|\psi_0-1\|_{L^\infty}\leq1/2$ for $\varepsilon_*$ sufficiently small. In this case, we take the principal argument of $\psi_0$. Under the hypotheses of Remark~\ref{rem:weaker-localization}, $\psi_0$ admits a continuous argument since it never vanishes and $\RR^3$ is simply connected. We choose it to agree with the principal argument outside a large ball. This determines $\arg\psi_0$ uniquely, since any two continuous arguments differ by a constant in $2\pi\mathbb Z$.
		
		By \eqref{eq:condensate-madelung-transform} and \eqref{eq:condensate-diagonal-variable}, we have
		\begin{align*}
			a_0&=|\psi_0|^2-1,\qquad u_0=2\operatorname{Im}\bigl(\nabla\psi_0/\psi_0\bigr)=2\nabla\arg\psi_0,\\
			z_0&=H|\nabla|^{-1}a_0-i|\nabla|^{-1}\operatorname{div}u_0 =H|\nabla|^{-1}a_0+2i|\nabla|\arg\psi_0 .
		\end{align*}
		Both \eqref{eq:physical-initial-data} and \eqref{eq:profile-initial-data} imply $(-\Delta)^{-1}a_0\in L^2$. Indeed, under \eqref{eq:profile-initial-data} we have $a_0\in L^2$, and by \eqref{eq:condensate-physical-recovery} and \eqref{eq:dyadic-L2}, $\|P_k(-\Delta)^{-1}a_0\|_{L^2}\lesssim 2^{-k}\|P_kz_0\|_{L^2}\lesssim\varepsilon_0 2^{k/2}$ for $k\leq0$. If $a_0\in L^1$, then $\widehat a_0$ is continuous, so $|\xi|^{-2}\widehat a_0\in L^2_\xi$ forces $\widehat a_0(0)=0$.
		
		For the converse in Remark~\ref{rem:neutrality}, assume only the first two bounds in \eqref{eq:physical-initial-data} and neutrality. By the Sobolev composition estimate and $|a_0|+|\arg\psi_0|\lesssim|\psi_0-1|$, we have
		\[
		\|(a_0,\arg\psi_0)\|_{H^{N_0+1}}+\|\langle x\rangle^3(a_0,\arg\psi_0)\|_{L^2}\lesssim\varepsilon_0.
		\]
		In particular, $a_0\in L^1$ and $\widehat a_0,\widehat{\arg\psi_0}\in H^3_\xi$. Since $\widehat a_0(0)=0$, Sobolev embedding gives
		\[
		|\widehat a_0(\xi)|\leq |\xi|\,\|\nabla_\xi\widehat a_0\|_{L^\infty}\lesssim\varepsilon_0|\xi|.
		\]
		Since $|\xi|^{-1}\in L^2_{\mathrm{loc}}(\RR^3)$ and $a_0\in L^2$, Plancherel gives $\|(-\Delta)^{-1}a_0\|_{L^2}\lesssim\varepsilon_0$. Under \eqref{eq:physical-initial-data}, neutrality follows as above, so the bound on $\widehat a_0$ also implies $|\widehat z_0(\xi)|\lesssim\varepsilon_0$ for $|\xi|\leq1$. For $|\xi|\geq1$, we use $H(\xi)/|\xi|\lesssim|\xi|$ to conclude that $\|z_0\|_{H^{N_0}}\lesssim\varepsilon_0$.
		
		To estimate the $Z$-norm, fix $|\alpha|\leq N_1$. For $k\leq0$ and $q=0,1,2$, we claim that
		\[
		\big\|\nabla_\xi^q\widehat{P_k\partial^\alpha z_0}\big\|_{L^2_\xi}
		\lesssim\varepsilon_0 2^{(3/2-q)k}.
		\]
		Indeed, each derivative on the cutoff or the multipliers costs $2^{-k}$. For the terms with at most one derivative on $\widehat a_0$ or $\widehat{\arg\psi_0}$, we use the preceding bound for $\widehat a_0$ and $H^3_\xi\subset W^{1,\infty}_\xi$. When both derivatives fall on one of these Fourier transforms, we use $H^3_\xi\subset W^{2,6}_\xi$ and H\"older on $|\xi|\approx2^k$. The resulting bound is $C\varepsilon_0 2^{-k}2^k\lesssim\varepsilon_0 2^{-k/2}$. This proves the claim. By Plancherel with $q=0$ for $j=-k$ and $q=2$ for $j>-k$, we obtain
		\[
		2^{-(1/2-\delta)k+(1+\delta)j}\|Q_{jk}\partial^\alpha z_0\|_{L^2}
		\lesssim\varepsilon_0 2^{-(1-\delta)(j+k)}\leq\varepsilon_0.
		\]
		
		For $k>0$, we have
		\[
		\|Q_{jk}\partial^\alpha z_0\|_{L^2}
		\lesssim\varepsilon_0\min\big\{2^{-(N_0-|\alpha|)k},\,2^{-3j+(|\alpha|+1)k}\big\}.
		\]
		The first bound follows from the $H^{N_0}$ bound on $z_0$ and suffices for $j=0$. For $j>0$, we have $|x|\approx2^j$ on the spatial cutoff. The multipliers in $P_k\partial^\alpha z_0$ and their first three derivatives are bounded by $C2^{(|\alpha|+1)k}$, so the second bound follows from Plancherel and the $H^3_\xi$ bounds above. Interpolating with weight $(1+\delta)/3$ on the second bound, we obtain
		\[
		2^{2k+(1+\delta)j}\|Q_{jk}\partial^\alpha z_0\|_{L^2}
		\lesssim\varepsilon_0 2^{[2+|\alpha|-N_0+(1+\delta)(N_0+1)/3]k}\leq\varepsilon_0,
		\]
		since $|\alpha|\leq N_0/2+2$. Applying \eqref{eq:strong-output-bound} in both frequency ranges proves $\|z_0\|_Z\lesssim\varepsilon_0$.
		
		Thus under either \eqref{eq:physical-initial-data} or \eqref{eq:profile-initial-data}, we have $\nabla\times u_0=0$ and $\|z_0\|_{H^{N_0}\cap Z}\lesssim\varepsilon_0$. Taking $\varepsilon_*$ sufficiently small, we apply Theorem~\ref{thm:madelung} to obtain a global solution $(a,u)$ with $1+a\geq1/2$. For $t\geq0$, we set
		\[
		\arg\psi(t)=\frac12\Delta^{-1}\operatorname{div}u(t),\qquad \psi(t)=\sqrt{1+a(t)}\,e^{i\arg\psi(t)}.
		\]
		At $t=0$, this phase and $\arg\psi_0$ both have gradient $u_0/2$ and tend to zero at infinity, so $\psi(0)=\psi_0$. As shown in the proof of Proposition~\ref{prop:condensate-local-theory}, the wave function $\psi$ defined above satisfies the Schr\"odinger equation in \eqref{eq:main-cauchy-problem} with potential $\phi=(-\Delta)^{-1}a$. We also have $-\Delta\phi=a=|\psi|^2-1$ and $|\psi|^2\geq1/2$. Since $\nabla\phi=R|\nabla|^{-1}a\in H^{N_0}$, Sobolev embedding gives $\phi\in L^6$ and $\nabla\phi\in L^\infty$. Thus $\phi(t,x)\to0$ as $|x|\to\infty$.
		
		By \eqref{eq:condensate-physical-recovery} and the Madelung transform, we have
		\[
		a=|\nabla|H^{-1}\operatorname{Re}z,\qquad \arg\psi=\frac12|\nabla|^{-1}\operatorname{Im}z,\qquad u=2\nabla\arg\psi.
		\]
		Let $f_{\infty}$ be the scattering state from Theorem~\ref{thm:madelung}. Since $f(0)=z_0$, Theorem~\ref{thm:madelung} implies
		\[
		\|f_{\infty}-z_0\|_{H^{N_1+2}\cap Z}+\|f(t)-f_{\infty}\|_{H^{N_1+2}\cap Z}\lesssim\varepsilon_0^2.
		\]
		Hence $\|f_{\infty}\|_{H^{N_1+2}\cap Z}+\|f(t)\|_{H^{N_1+2}\cap Z}\lesssim\varepsilon_0$. For $h=f(t)$ or $h=f_{\infty}$, Plancherel and \eqref{eq:dyadic-L2} give
		\begin{equation}
			\big\||\nabla|^{-1}e^{-itH}h\big\|_{H^{N_1+3}}
			\lesssim\sum_{k\leq0}2^{-k}\|P_kh\|_{L^2}+\|h\|_{H^{N_1+2}}
			\lesssim\varepsilon_0\Bigl(\sum_{k\leq0}2^{k/2}+1\Bigr)\lesssim\varepsilon_0.
			\label{eq:inverse-derivative-profiles}
		\end{equation}
		Taking $h=f(t)$ in \eqref{eq:inverse-derivative-profiles} and using $|\xi|^2/H(\xi)\leq1$, we get $\|(a,\arg\psi)(t)\|_{H^{N_1+3}}\lesssim\varepsilon_0$. In particular, $\arg\psi$ is uniformly bounded in $L^\infty$. Since $1/2\leq1+a\leq3/2$, we may apply the Sobolev composition estimate to $(y,\theta)\mapsto\sqrt{1+y}\,e^{i\theta}-1$. Using $|\nabla|^{-1}a=H^{-1}\operatorname{Re}z$, we obtain
		\begin{align*}
			\|\psi(t)-1\|_{H^{N_0+1}}+\big\||\nabla|^{-1}a(t)\big\|_{H^{N_0}} &\lesssim \|(a,\arg\psi)(t)\|_{H^{N_0+1}}+\|z(t)\|_{H^{N_0}}\\
			&\lesssim \|\arg\psi(t)\|_{L^2}+\|z(t)\|_{H^{N_0}} \lesssim \varepsilon_0\langle t\rangle^{C\varepsilon_0}.
		\end{align*}
		For the second inequality, we used $\|a(t)\|_{H^{N_0+1}}+\|\nabla\arg\psi(t)\|_{H^{N_0}}\lesssim\|z(t)\|_{H^{N_0}}$. The last inequality follows from \eqref{eq:inverse-derivative-profiles} and Theorem~\ref{thm:madelung}.
		
		As in the proof of Proposition~\ref{prop:condensate-local-theory}, $(\psi,a)$ is continuous in the norms of \eqref{eq:condensate-local-gradient-class}. For any solution of \eqref{eq:main-cauchy-problem} in the class of Theorem~\ref{thm:main}, the continuity equation implies that $(\psi,|\psi|^2-1)$ solves \eqref{eq:condensate-local-augmented-system}. Hence uniqueness follows from that for \eqref{eq:condensate-local-augmented-system}.
		
		We next prove the pointwise decay estimates for $\operatorname{Re}\psi-1$, $\operatorname{Im}\psi$, and $\nabla\psi$ in Theorem~\ref{thm:main}. By \eqref{eq:condensate-coefficient-decay}, we have $\|a\|_{W^{1,\infty}}\lesssim\varepsilon_0\langle t\rangle^{-1}$. Recall that $u=R\operatorname{Im}z$. By \eqref{eq:sector-decay-Linfty} and the uniform $L^1$ kernel bound for the localized Riesz transforms, we have
		\[
		\|u(t)\|_{L^\infty}\leq\sum_k\|R P_k\operatorname{Im}z(t)\|_{L^\infty} \lesssim\sum_k\|P_k z(t)\|_{L^\infty} \lesssim\varepsilon_0\langle t\rangle^{-3/4}.
		\]
		Since $\arg\psi=\frac12|\nabla|^{-1}\operatorname{Im}z$, we have
		\begin{align*}
			\|\arg\psi(t)\|_{L^\infty} &\lesssim\sum_k 2^{-k}\|P_k z(t)\|_{L^\infty}\\
			&\lesssim\varepsilon_0\Bigl(\sum_{k\leq0}2^{2k}(1+t2^{4k})^{-1-\delta}+\langle t\rangle^{-1-\delta}\Bigr) \lesssim\varepsilon_0\langle t\rangle^{-1/2}.
		\end{align*}
		The second inequality follows from \eqref{eq:dyadic-Linfty}. For the last inequality, we split the sum over $k\leq0$ at $2^k\approx\langle t\rangle^{-1/4}$. Writing $\psi=\sqrt{1+a}\,e^{i\arg\psi}$ and using $2(\operatorname{Re}\psi-1)=a-|\psi-1|^2$ and $2\nabla\arg\psi=u$, we obtain
		\begin{align*}
			\|\operatorname{Im}\psi\|_{L^\infty} &\leq\|\psi-1\|_{L^\infty}\lesssim\|a\|_{L^\infty}+\|\arg\psi\|_{L^\infty} \lesssim\varepsilon_0\langle t\rangle^{-1/2},\\
			2\|\operatorname{Re}\psi-1\|_{L^\infty} &\leq\|a\|_{L^\infty}+\|\psi-1\|_{L^\infty}^2\lesssim\varepsilon_0\langle t\rangle^{-1},\\
			\|\nabla\psi\|_{L^\infty} &\lesssim\|\nabla a\|_{L^\infty}+\|u\|_{L^\infty}\lesssim\varepsilon_0\langle t\rangle^{-3/4}.
		\end{align*}
		
		We now prove scattering for $\psi-1$. Set
		\[
		g(t):=\frac{|\nabla|}{2H}\operatorname{Re}(e^{-itH}f_{\infty})+\frac{i}{2}|\nabla|^{-1}\operatorname{Im}(e^{-itH}f_{\infty}).
		\]
		Since $H^2=|\nabla|^4+2$, differentiation in $t$ gives $i\partial_t g=-\Delta g+2(-\Delta)^{-1}\operatorname{Re}g$. By \eqref{eq:inverse-derivative-profiles} with $h=f_{\infty}$ and $|\xi|^2/H(\xi)\leq1$, we have $\sup_{t\geq0}\|g(t)\|_{H^{N_1+3}}\lesssim\varepsilon_0$. By \eqref{eq:inverse-derivative-profiles} at $t=0$, $|\nabla|^{-1}f_{\infty}\in H^{N_1+3}$. The strong continuity of $e^{-itH}$ on this space therefore implies $g\in C([0,\infty);H^{N_1+3})$.
		
		The linear term in $\sqrt{1+a}\,e^{i\arg\psi}-1$ is $a/2+i\arg\psi$. By the formulas for $a$, $\arg\psi$, and $g$, we have
		\[
		H|\nabla|^{-1}\bigl(a/2-\operatorname{Re}g\bigr) +i|\nabla|\bigl(\arg\psi-\operatorname{Im}g\bigr) =\frac{1}{2}\bigl(z-e^{-itH}f_{\infty}\bigr).
		\]
		Since $(H|\nabla|^{-1})^2=|\nabla|^2+2|\nabla|^{-2}$, Plancherel gives
		\[
		\big\|\nabla(a/2+i\arg\psi-g)\big\|_{H^{N_1+2}}^2+2\big\||\nabla|^{-1}(a/2-\operatorname{Re}g)\big\|_{H^{N_1+2}}^2 =\frac{1}{4}\|z(t)-e^{-itH}f_{\infty}\|_{H^{N_1+2}}^2.
		\]
		By Theorem~\ref{thm:madelung}, both norms on the left-hand side are bounded by $C\varepsilon_0^2\langle t\rangle^{-3/8}$. It remains to estimate the quadratic error $\psi-1-a/2-i\arg\psi$.
		
		We first estimate its real part in $\dot H^{-1}$. By Sobolev embedding and duality, $|\nabla|^{-1}$ maps $L^{6/5}$ to $L^2$. Since $2(\operatorname{Re}\psi-1)-a=-|\psi-1|^2$, we obtain
		\[
		\big\||\nabla|^{-1}(\operatorname{Re}\psi-1-a/2)\big\|_{L^2} =\frac{1}{2}\big\||\nabla|^{-1}(|\psi-1|^2)\big\|_{L^2} \lesssim\big\||\psi-1|^2\big\|_{L^{6/5}} =\|\psi-1\|_{L^{12/5}}^2.
		\]
		It therefore suffices to prove $\|\psi-1\|_{L^{12/5}}\lesssim\varepsilon_0\langle t\rangle^{-3/16}$. We have
		\[
		\|\psi-1\|_{L^{12/5}}\lesssim\|a\|_{L^{12/5}}+\|\arg\psi\|_{L^{12/5}} \lesssim\sum_k2^{-k}\|P_kz(t)\|_{L^{12/5}}.
		\]
		For the second inequality, we used the $L^1$ kernel bounds $\lesssim 2^{-k}$ for $|\xi|/H(\xi)$ and $(2|\xi|)^{-1}$ localized to $|\xi|\approx2^k$. Applying \eqref{eq:profile-Lp} with $p=12/5$ and splitting the sum at $2^k\approx\langle t\rangle^{-1/4}$, we obtain
		\begin{align*}
			\sum_{k\leq k_{\mathrm{lo}}}2^{-k}\|P_kz(t)\|_{L^{12/5}} &\lesssim\varepsilon_0\sum_{k\leq k_{\mathrm{lo}}}2^{3k/4}(1+t2^{4k})^{-1/4}\\
			&\lesssim\varepsilon_0\Bigl(\sum_{2^k\leq\langle t\rangle^{-1/4}}2^{3k/4} +\langle t\rangle^{-1/4}\sum_{2^k>\langle t\rangle^{-1/4}}2^{-k/4}\Bigr) \lesssim\varepsilon_0\langle t\rangle^{-3/16}.
		\end{align*}
		For $k>k_{\mathrm{lo}}$, \eqref{eq:profile-Lp} gives
		\[
		\sum_{k>k_{\mathrm{lo}}}2^{-k}\|P_kz(t)\|_{L^{12/5}} \lesssim\varepsilon_0\Bigl(\langle t\rangle^{-1/4}+ \sum_{k\geq k_{\mathrm{hi}}}2^{-5k/2}(1+t2^{2k})^{-1/4}\Bigr) \lesssim\varepsilon_0\langle t\rangle^{-1/4}.
		\]
		Squaring the resulting bound for $\|\psi-1\|_{L^{12/5}}$, we get
		\[
		\big\||\nabla|^{-1}(\operatorname{Re}\psi-1-a/2)\big\|_{L^2} \lesssim\|\psi-1\|_{L^{12/5}}^2 \lesssim\varepsilon_0^2\langle t\rangle^{-3/8}.
		\]
		We next estimate the quadratic error in $H^{N_1+3}$. We use the uniform $H^{N_1+3}$ bound for $(a,\arg\psi)$ from \eqref{eq:inverse-derivative-profiles} and the decay estimate $\|(a,\arg\psi)(t)\|_{L^\infty}\lesssim\varepsilon_0\langle t\rangle^{-1/2}$. Taylor's formula for $\sqrt{1+a}\,e^{i\arg\psi}$ and the Sobolev product estimate imply
		\[
		\|\psi-1-a/2-i\arg\psi\|_{H^{N_1+3}} \lesssim\|(a,\arg\psi)\|_{L^\infty}\|(a,\arg\psi)\|_{H^{N_1+3}} \lesssim\varepsilon_0^2\langle t\rangle^{-1/2}.
		\]
		Combining the identity for $a/2+i\arg\psi-g$ with the above estimates and Theorem~\ref{thm:madelung}, we obtain
		\begin{align*}
			&\|\nabla(\psi-1-g)\|_{H^{N_1+2}}+\big\||\nabla|^{-1}\operatorname{Re}(\psi-1-g)\big\|_{H^{N_1+2}}\\
			&\quad\lesssim \|z(t)-e^{-itH}f_{\infty}\|_{H^{N_1+2}} +\|\psi-1-a/2-i\arg\psi\|_{H^{N_1+3}} +\big\||\nabla|^{-1}(\operatorname{Re}\psi-1-a/2)\big\|_{L^2}\\
			&\quad\lesssim \varepsilon_0^2\bigl(\langle t\rangle^{-3/8}+\langle t\rangle^{-1/2}+\langle t\rangle^{-3/8}\bigr) \lesssim \varepsilon_0^2\langle t\rangle^{-3/8}.
		\end{align*}
		To estimate $\big\||\nabla|^{-1}(\operatorname{Re}\psi-1-a/2)\big\|_{H^{N_1+2}}$ in the first inequality, we used the $\dot H^{-1}$ bound for $\operatorname{Re}\psi-1-a/2$ on $|\xi|\leq1$ and the $H^{N_1+3}$ bound for $\psi-1-a/2-i\arg\psi$ on $|\xi|>1$.
		
		It remains to estimate $a/2+i\arg\psi-g$ in $H^{N_1+3}$. By Plancherel and the formulas for $a$, $\arg\psi$, and $g$, we obtain
		\begin{align*}
			\|a/2+i\arg\psi-g\|_{H^{N_1+3}} &\lesssim \sum_{2^k\leq\langle t\rangle^{-1/4}}2^{-k}\|P_k(f(t)-f_{\infty})\|_{L^2}+\langle t\rangle^{1/4}\|f(t)-f_{\infty}\|_{H^{N_1+2}}\\
			&\lesssim \varepsilon_0^2\Bigl(\sum_{2^k\leq\langle t\rangle^{-1/4}}2^{k/2}+\langle t\rangle^{1/4-3/8}\Bigr) \lesssim\varepsilon_0^2\langle t\rangle^{-1/8}.
		\end{align*}
		For the first inequality, we use $|\xi|/H(\xi)\leq|\xi|^{-1}$ and $\langle\xi\rangle/|\xi|\lesssim\langle t\rangle^{1/4}$ for $|\xi|\gtrsim\langle t\rangle^{-1/4}$. The second follows from \eqref{eq:dyadic-L2} and Theorem~\ref{thm:madelung}.
		
		Combining the $H^{N_1+3}$ bounds for $a/2+i\arg\psi-g$ and $\psi-1-a/2-i\arg\psi$ proves Theorem~\ref{thm:main}.
	\end{proof}
	
	\subsection*{Acknowledgment}
	The author would like to thank Wilhelm Schlag for many helpful discussions.
	The author would also like to thank the Department of Mathematics at Yale University for its hospitality in 2026.
	The author was supported by the NSF under grant DMS-2350356.
	
	\subsection*{AI disclosure}
	The author used GPT-6.1--6.2 Sol and GPT-6.2--6.3 Astra to help search for relevant literature, review calculations in the proof, proofread the manuscript, and edit the language. The author reviewed all revisions and takes full responsibility for the mathematical content of the manuscript.

\end{document}